\documentclass[12pt,a4paper,reqno]{amsart}
\usepackage[a4paper,margin=35mm]{geometry}
\usepackage[T1]{fontenc}
\usepackage{lmodern,mathtools,amssymb,microtype,xcolor}
\usepackage[colorlinks=true,linkcolor=blue,citecolor=red,urlcolor=blue,
  bookmarksnumbered=true,bookmarksdepth=3]{hyperref}
\hypersetup{pdftitle={Nevanlinna theory for prescribed balls on complex manifolds},
  pdfsubject={First and second main theorems for prescribed exhaustions and distance balls},
  pdfkeywords={Nevanlinna theory, complex Finsler metric, defect relation, five-value theorem}}
\newtheorem{thm}{Theorem}[section]
\newtheorem{prop}[thm]{Proposition}
\newtheorem{lem}[thm]{Lemma}
\newtheorem{cor}[thm]{Corollary}
\newtheorem*{classicaltheorem}{Theorem A}
\theoremstyle{definition}
\newtheorem{exa}[thm]{Example}
\theoremstyle{remark}
\newtheorem{rem}[thm]{Remark}
\numberwithin{equation}{section}

\newcommand{\C}{\mathbb C}
\newcommand{\PP}{\mathbb P}
\newcommand{\cO}{\mathcal O}
\newcommand{\T}{\mathcal T}
\newcommand{\dc}{d^c}
\newcommand{\ddc}{dd^c}
\newcommand{\av}[1]{\langle #1\rangle}
\newcommand{\red}{\mathrm{red}}
\newcommand{\eps}{\varepsilon}
\newcommand{\Ric}{\operatorname{Ric}}

\newcommand{\logplus}{\log^{+}}
\title[Nevanlinna theory for prescribed balls]{Nevanlinna theory for prescribed balls on complex manifolds}
\date{}

\author{Mingjin Li}
     \address{Mingjin Li\newline School of Mathematical Sciences, Guizhou Normal University, Guiyang, 550025, P.R. China. }
     \email{limingjin2019@gznu.edu.cn, limingjin2022@163.com}

\begin{document}
\raggedbottom
\begin{abstract}
We study the dependence of the first and second main theorems on the
balls used to count inverse images. On balls of a complex norm whose
square is \(C^2\) off the origin, we prove a ramified second main theorem
for meromorphic maps of maximal rank with error \(O(\log(2+T_{f,A}))\),
where \(T_{f,A}\) is the characteristic of \(f\) for an ample line bundle \(A\). Truncating multiplicities gives weighted defect
bounds and, for scalar functions, a five-value uniqueness theorem.
For an exhaustion with logarithmic growth along the boundary \(E\)
of a smooth projective compactification \(X\), we identify the
optimal coefficient of \(2\log r\) in the source term with
\((K_X+E)\cdot p^{m-1}\), where \(p\) is the boundary class and
\(m=\dim X\). Its sign characterizes the bounded-error estimate for
extendible maps and the relative estimate for all full-rank holomorphic
maps on balls of a compactifiable finite projection. On open Riemann
surfaces we give an area and fiber criterion for a fixed function to
satisfy the truncated estimate for every complete conformal metric.
For a fixed complete complex Finsler metric and center in higher
dimension, we characterize the relative estimate for nonextendible
equidimensional maps by counts of sections and their first derivatives.
An example on \(\C^m\) shows that even a smooth
plurisubharmonic squared distance can produce a positive limiting discrepancy.
\end{abstract}
\maketitle
\tableofcontents

\section{Introduction and main results}\label{sec:intro}
The characteristic of a map and the number of its intersections with a
divisor both depend on the sets over which they are integrated. We use
the same radius and lower endpoint in the two integrals. This convention
is particularly important when the radius is a length distance.

\subsection{Notation and conventions}\label{sec:notation}
\noindent\textit{Maps, line bundles and divisors.}
We write \(M^m\) and \(V^n\) for complex manifolds of dimensions \(m\)
and \(n\). An equidimensional map has \(m=n\). For a meromorphic map
\(f:M\dashrightarrow V\), its generic rank is the rank of \(df\) on a
dense open subset of its holomorphic locus. When \(m\ge n\), maximal
rank means generic rank \(n\). A scalar meromorphic function is viewed
as a map to the Riemann sphere \(\PP^1\).

Let \(L\) be a holomorphic line bundle on \(V\). Its complete linear
system \(|L|\) consists of the zero divisors of nonzero global
holomorphic sections of \(L\). A prime divisor is an irreducible
analytic hypersurface. An effective divisor \(D=\sum_j a_jD_j\) has
positive integral multiplicities \(a_j\) on its distinct prime
components. Its reduction is \(D_{\red}=\sum_j D_j\). A reduced divisor
has \emph{simple normal crossings} if its prime components are smooth
and near each point of its support it is given, in holomorphic
coordinates, by \(w_1\cdots w_k=0\) for some \(1\le k\le n\).
The empty divisor is allowed. For a divisor \(D\) we denote the
associated line bundle by \(\cO_V(D)\) and write
\[
 K_V=\textstyle\bigwedge^n T^{*1,0}V,\qquad
 K_V(D)=K_V\otimes\cO_V(D).
\]
We also use the additive notation \(K_V+D\) for this tensor product.
On projective space \(\cO(1)\) denotes the hyperplane bundle.
A line bundle is very ample if its sections give a projective
embedding and ample if some positive tensor power is very ample.

\smallskip
\noindent\textit{Curvature and counting functions.}
Our convention is \(d^c=\tfrac{i}{4\pi}(\bar\partial-\partial)\), so
\(dd^c=\tfrac{i}{2\pi}\partial\bar\partial\). For a smooth Hermitian
metric \(h\) on \(L\), the first Chern form in a nonvanishing local
holomorphic frame \(e\) is \(c_1(L,h)=-dd^c\log\|e\|_h^2\).
Its cohomology class is \(c_1(L)\). If \(s_D\) is a section of \(L\)
with zero divisor \(D\), the Poincar\'e--Lelong formula in this
convention is \(dd^c\log\|s_D\|_h^2=[D]-c_1(L,h)\), where \([D]\)
is the current of integration over \(D\) with its multiplicities.
We write \(\omega_{\mathrm{FS}}\)
for the Fubini--Study form representing \(c_1(\cO(1))\), normalized
so that its integral over a projective line is one.

For a chosen squared radius \(G\), set \(B(t)=\{G<t^2\}\). In the
distance and norm formulas, \(\T_H(r)\) denotes the radial integral
of a closed \((1,1)\)-current \(H\) in \eqref{eq:char}, from a fixed
\(r_0>0\) to \(r\). The notation \([Z]\) under such an integral denotes
integration over the regular locus of a prime divisor \(Z\). Suppose
some point of the holomorphic locus of \(f\) maps outside \(D\).
Write \(f^*D=\sum_Z\nu_Z Z\), where the sum runs over its prime
components. Then
\[
\begin{aligned}
 T_{f,L}(r)&=\T_{f^*c_1(L,h)}(r),\\
 N_f(r,D)&=\sum_Z\nu_Z\T_{[Z]}(r),&
 \overline N_f(r,D)&=\sum_Z\T_{[Z]}(r).
\end{aligned}
\]
Here \(\nu_Z\) is the vanishing order of a pulled-back local equation
of \(D\) at a general point of \(Z\). Thus the reduced count includes
each source component once, even if it maps into the intersection of
several target components. For a defining section \(s_D\), the
proximity \(m_f(r,D)\) on norm balls is the boundary mean of
\(-\log\|s_D\circ f\|_h^2\) with the probability measure specified in
Section~\ref{sec:prelims}. With this convention the first main theorem
reads \(N_f(r,D)+m_f(r,D)=T_{f,L}(r)+O(1)\).

For example, take \(f(z)=z^k\) on the plane, \(k\ge1\), \(D=\{0\}\)
on \(\PP^1\), and Euclidean disks centered at zero. Every disk of
positive radius contains one preimage of multiplicity \(k\). With
the weight \(2\,dt/t\) of \eqref{eq:char} in dimension one, this gives
\[
     N_f(r,0)=2k\log(r/r_0),\qquad
     \overline N_f(r,0)=2\log(r/r_0).
\]

\smallskip
\noindent\textit{Error terms and exceptional radii.}
For a positively metrized ample line bundle \(A\) we use \(T_{f,A}\)
as the reference characteristic. The truncated inequality studied
below is
\begin{equation}\label{eq:asked}
 T_{f,K_V(D)}(r)\le \overline N_f(r,D)+S_f(r).
\end{equation}
If the estimate holds outside a set of finite linear measure, there
is a measurable \(E_{\rm exc}\subset[r_0,\infty)\) with
\(\int_{E_{\rm exc}}dr<\infty\). On its complement, \(S_f=O(1)\)
means a bounded error, and \(S_f=o(T_{f,A})\) means
\(S_f(r)/T_{f,A}(r)\to0\) where \(T_{f,A}\) is eventually positive.
Constants and exceptional sets may depend on the fixed data unless
uniformity is stated. We put \(\log^+t=\max\{0,\log t\}\) for \(t>0\)
and \(\log^+0=0\). For positive quantities \(u,v\), the notation
\(u\asymp v\) means \(cv\le u\le Cv\) for constants \(0<c\le C\)
in the range under consideration.

\subsection{From meromorphic functions to equidimensional maps}
For a meromorphic function on \(\C\), Jensen's formula relates the
average of a logarithm on a circle to the zeros inside its disk.
Nevanlinna used these two quantities to measure how often a function
assumes a prescribed value \cite{Nevanlinna1925}. His second main
theorem gives a common constraint on distinct values. In the
normalization \(K_{\PP^1}=\cO(-2)\) its truncated form bounds
\((q-2)T_f\) by the number of distinct preimages of \(q\) points,
up to an error term. This explains the constant two in the
defect relation. Truncation also enters the five-value theorem because
two functions sharing a value have the same reduced fiber even if the
orders of vanishing differ \cite{Nevanlinna1926}. The size of the
error and the exceptional set of radii are separate parts of the
estimate \cite{CherryYe,Hinkkanen1992}.

For a holomorphic curve in \(\PP^n\), linear nondegeneracy means that
its image lies in no hyperplane. Cartan's theorem for such a curve
treats hyperplanes in general position (any \(k\le n+1\) defining
linear forms are linearly independent) and truncates a vanishing
order \(\nu\) to \(\min\{\nu,n\}\) \cite{Cartan1933}. Ru's theorem
treats hypersurfaces in general position for algebraically
nondegenerate curves, whose images are Zariski dense in \(\PP^n\)
\cite{Ru2004}.
When the source has the same dimension as the target, the
Jacobian determinant records the multiplicity lost in passing to
the reduced inverse image of a normal crossing divisor.
For Euclidean balls in \(\C^m\), Carlson and Griffiths constructed a
singular volume form on \(V\setminus D\) and used its pullback to count
ramification. Their principal defect relation gives a convenient point
of comparison. For an ample \(L\) put
\[
 b(V,L)=\inf\{s\in\mathbb R:\ c_1(K_V)+s\,c_1(L)
                       \text{ has a positive definite representative}\}.
\]
\begin{classicaltheorem}[Carlson and Griffiths {\cite[Theorem~5.20]{CG}}]
Let \(f:\C^m\to V^m\) be holomorphic of generic rank \(m\), and let
\(D_1,\ldots,D_q\in |L|\) have reduced simple normal crossing sum.
If \(q>b(V,L)\), then their ordinary defects satisfy
\[
 \sum_{j=1}^{q}\delta_f(D_j)\le b(V,L),\qquad
 \delta_f(D_j)=1-\limsup_{r\to\infty}
                         \frac{N_f(r,D_j)}{T_{f,L}(r)} .
\]
\end{classicaltheorem}
Griffiths and King related the growth of maps on affine algebraic
sources to extension across the boundary of a compactification
\cite{GK}. There is also a differential formulation. The logarithmic
tautological inequality of Gasbarri, Pacienza and Rousseau estimates
the characteristic of the lift of a maximal-rank holomorphic map.
In equal dimensions the determinant of the logarithmic cotangent
bundle is \(K_V(D)\), and their inequality yields a level-one
count with logarithmic error on Euclidean balls
\cite[Theorem~3.3 and Remark~3.4]{GasbarriPacienzaRousseau}.
These results fix both the characteristic and the balls used to
compute it.

\subsection{The exhaustion and the geometry of the source}
An exhaustion \(G:M\to[0,\infty)\) is a continuous function with
compact sublevel sets \(\{G\le c\}\) for all finite \(c\). A function
is plurisubharmonic if it is upper semicontinuous and its restriction
to every holomorphic disk is subharmonic or identically \(-\infty\).
For a \(C^2\) function this is equivalent to semipositivity of its
Levi form, whose matrix in holomorphic coordinates is
\((\partial^2G/\partial z_j\partial\bar z_k)_{j,k}\).
On a parabolic manifold in the sense of Stoll
(Section~\ref{sec:domains}), the logarithm of the exhaustion satisfies the homogeneous complex Monge--Amp\`ere
equation off its zero set \cite{Stoll}. This is the cancellation that
permits a boundary Jensen formula. Demailly's level measures give a
formulation using positive currents which also accommodates nonsmooth
levels \cite{DemJensen}. On a parabolic Riemann surface the second
main theorem of P\u{a}un and Sibony has a term involving the Euler
characteristics of the sublevel sets \cite{PaunSibony}. In higher
dimension the corresponding parabolic estimate of D\'erand contains
the integrated Ricci function of the exhaustion \cite{Derand}.
Thus the classical defect bound can depend on how this source term
compares with the characteristic of the map.

A Hermitian metric is K\"ahler when its associated real \((1,1)\)-form
is closed. A different construction on a complete K\"ahler manifold integrates
against the Dirichlet Green function of a domain and uses harmonic
measure on its boundary. Atsuji used this construction for meromorphic
functions \cite{Atsuji2008}. Dong obtained a Carlson--Griffiths type
theorem for differentiably nondegenerate maps to a projective manifold
and gave a curvature-dependent estimate under nonpositive sectional
curvature \cite{Dong2023}. Even on the same domain the Green
characteristic and the characteristic obtained by integrating
\((dd^cG)^{m-1}\) over the sublevel sets of \(G\) use different
weights. For example, on a rotational surface with metric
\(g=dr^2+J(r)^2d\theta^2\), Green's function
gives the radial weight \(dt/J(t)\). The squared-distance characteristic
uses \(dt/t\) on the same disks (Sections~\ref{sec:rotmodel}
and~\ref{sec:arb-curve-metrics}).

A complex Finsler length function \(F\) assigns to \(v\in T_xM\) a
length \(F(x,v)\), positive for \(v\ne0\), with
\(F(x,\lambda v)=|\lambda|F(x,v)\) for \(\lambda\in\C\)
\cite{AbatePatrizio}. Smoothness of \(F\) means smoothness off the
zero section. The associated length of a piecewise \(C^1\) curve and
the distance between its endpoints are
\[
  \ell_F(\gamma)=\int_0^1 F(\gamma(t),\dot\gamma(t))\,dt,\qquad
  d_F(x,y)=\inf_{\gamma(0)=x,\,\gamma(1)=y}\ell_F(\gamma).
\]
For a fixed center \(o\), the prescribed squared radius is
\(G(x)=d_F(o,x)^2\), and \(B_F(o,r)=\{x:G(x)<r^2\}\).
Thus lengths determine the balls, while the radial Jensen formula
involves the Levi form of \(\log G\). For example, when \(G\)
is the square of a translation-invariant norm, complex homogeneity
forces the radial direction into the kernel of \(dd^c\log G\) away
from \(o\). A general distance has no such homogeneity. A further
distinction arises at infinity: a map extending across a projective
boundary has intersection numbers there, while a nonextendible map can
have infinitely many preimages of a general point. These distinctions
motivate the separate criteria below.

\subsection{Main results}

\smallskip
\noindent\textit{Norm balls and defect relations.}
Let \(G(z)=F_0(z-o)^2\), where \(F_0\) is a complex norm on \(\C^m\).
The radial products and boundary measure in
Section~\ref{sec:prelims} give the first main identity even when the
unit sphere is nonsmooth. Suppose now that \(F_0^2\) is \(C^2\) off the
origin, that \(f:\C^m\dashrightarrow V^n\) has generic rank \(n\),
and that \(D\) is reduced with simple normal crossings. If \(R_f\) is
the common divisorial part of the maximal minors of \(df\),
Theorem~\ref{thm:main} gives
\[
 T_{f,K_V(D)}(r)+N_{R_f}(r)
 \le N_f(r,D)+O\bigl(\log(2+T_{f,A}(r))\bigr)
\]
outside a set of finite linear measure. The local inequality
\([f^*D]-[R_f]\le[(f^*D)_{\red}]\) then gives \eqref{eq:asked}
with the same error. For \(D_j\in|L|\), Corollary~\ref{cor:defect}
bounds the sum of reduced defects by the infimum of \(s\) for which
\([K_V]+s[L]\) is pseudoeffective. Here the brackets denote numerical
divisor classes, and the pseudoeffective cone is the closure of the cone
generated by classes of effective divisors. The reduced defect
\(\bar\delta_f(D_j)\) uses the same quotient as \(\delta_f(D_j)\) in
Theorem~A with \(N_f(r,D_j)\) replaced by \(\overline N_f(r,D_j)\). This also gives Theorem~A on
Euclidean balls. The two thresholds can differ, as shown by
Example~\ref{ex:blowup}. The scalar estimate holds for every complex
norm (Theorem~\ref{thm:scalar-all-norms}). Section~\ref{sec:norm-sharp}
gives the nonsmooth cases for higher-dimensional targets.

\smallskip
\noindent\textit{Five shared values and open curves.}
For two nonconstant meromorphic functions with the same reduced fibers
over five distinct values of \(\PP^1\), the diagonal in
\(\PP^1\times\PP^1\) bounds the number of common preimages. Combining
this count with the scalar estimate proves
Corollary~\ref{cor:five}. Proposition~\ref{prop:disagreement} measures
how much the fibers can differ. On an open Riemann surface the choice
of characteristic matters. For normalized parabolic exhaustions in the sense of
Section~\ref{sec:curve-class}, Theorem~\ref{thm:curve} gives a classification among connected open
surfaces of finite genus or admitting a finite holomorphic projection
to the plane. In this class the universal relative inequality holds
for some such exhaustion precisely on \(\C\) and \(\C^*\).
For actual distance balls we may instead fix the function \(f\) and a set
\(D\) of \(q\ge3\) values, and vary the complete conformal metric.
With spherical area normalized to one, the criterion is
\[
       A_f=\int_M f^*\omega_{\mathrm{FS}}<\infty,\qquad
       \# f^{-1}(D)\ge(q-2)A_f
\]
(Theorem~\ref{thm:arb-fixed-map}). The cardinality counts distinct
points, including when several have the same image.

\smallskip
\noindent\textit{Logarithmic ends and prescribed distance metrics.}
Let \(M=X\setminus E\), where \(X\) is smooth projective,
\(\dim X=m\), and \(E\) is a reduced simple normal crossing divisor.
Under the logarithmic end hypotheses of Section~\ref{sec:coh-intrinsic},
write \(E=\sum_i E_i\). If \(s_i\) is a defining section of \(E_i\)
and \(c_i>0\) is its logarithmic growth coefficient in
\eqref{eq:coh-log-end}, the boundary class is the real cohomology class
\(p=\sum_i c_i\,c_1(\cO_X(E_i))\).
The best signed coefficient of \(2\log r\) in the ramified and truncated
inequalities for the extendible test maps of Theorem~\ref{thm:source-iff} is
\[
       \kappa(X,E;p)=c_1(K_X(E))\cdot p^{m-1}.
\]
Here the dot denotes the cup product evaluated on the fundamental
class of \(X\), with \(p^0=1\) on a curve. The inclusion
\(X\setminus E\hookrightarrow X\), tested against \(E\),
attains this coefficient. For a compactifiable finite projection,
\(\kappa\le0\) also characterizes the relative-error estimate for
all holomorphic maps of generic full rank
(Theorem~\ref{cor:all-holomorphic}). For instance, Corollary~\ref{cor:rankone}
gives the threshold \(d\le m+1\) for the existence of a suitable finite
projection on the complement of a reduced simple normal crossing
hypersurface of degree \(d\) in \(\PP^m\).

Finally fix a smooth complete complex Finsler metric and a center on
an \(m\)-fold, \(m\ge2\). Theorem~\ref{thm:fixed-universal} characterizes
\eqref{eq:asked} with \(S_f=o(T_{f,A})\) for all nonextendible
holomorphic maps of generic rank \(m\) to smooth projective \(m\)-folds,
under its positivity and averaging hypotheses. It uses tuples of
\(2m+2\) sections. One test measures the effect of a change of
projective metric. The other counts reduced zeros of a section and
compares them with hyperplane counts of its tuple of first-order
minors. Relative to a fixed compactification \(M\subset X\), a map
is nonextendible if no meromorphic map on \(X\) agrees with it on a
dense open subset of \(M\). The stronger requirement of nonextension
to every allowed compactification is also considered. In either
formulation, the maps and the section tuples use the same quantifier. For signed radial integrals
the corresponding criterion is Theorem~\ref{thm:fixed-signed}.
The nonextendible example in Theorem~\ref{thm:arb-affine-infinite}
has smooth plurisubharmonic squared distance and a positive limiting
discrepancy in \eqref{eq:asked}.

The paper is organized as follows. Section~\ref{sec:first-group}
develops the radial Jensen formula for norm and distance balls.
Section~\ref{sec:second-group} proves the second main estimates and
their defect consequences. Section~\ref{sec:curve-group} treats sharing
and the choice of exhaustion on open curves. Section~\ref{sec:algebra-group}
computes the boundary intersection and applies it to finite projections.
Section~\ref{sec:fixed-universal} proves the fixed-metric criteria and
constructs metrics for which the relative estimate fails.

\section{The first main theorem on norm balls and distance balls}\label{sec:first-group}

\subsection{Jensen's formula and the first main theorem on norm balls}\label{sec:prelims}

For a meromorphic function on the plane, the first main theorem follows
by applying Jensen's formula to a defining function for a point of
\(\PP^1\) \cite{Nevanlinna1925}. In several variables a divisor gives a
current of bidegree \((1,1)\), so the definition of its counting function
requires a choice of \((m-1,m-1)\)-weight. For the characteristic of a
meromorphic map and its behavior under pullback, see
\cite{NoguchiWinkelmann,StollMeromorphic}. We give the normalization
explicitly because the same weight will be used for both curvature
and counting functions.

Let $F_0$ be a norm on $\C^m$ with $F_0(\lambda v)=|\lambda|F_0(v)$ for $\lambda\in\C$. In the smooth case assume that $F_0^2$ is $C^2$ away from zero. Fix any $b\in\C^m$ and put
\begin{equation}\label{eq:balls}
 G(z)=F_0(z-b)^2,\qquad B(t)=\{G<t^2\},\qquad S(t)=\partial B(t).
\end{equation}
These are the length-distance balls of the translation-invariant norm. With $d^c=\tfrac{i}{4\pi}(\bar\partial-\partial)$, write
\[
 \alpha=dd^cG,\quad \beta=dd^c\log G,\quad
 \eta=d^c\log G\wedge\beta^{m-1},\quad
 \av{u}_r=\int_{S(r)}u\,\eta .
\]
We use the boundary orientation on \(S(t)\). A positive
\((1,1)\)-current acts nonnegatively on compactly supported smooth
strongly positive \((m-1,m-1)\)-forms. At each point these test forms
are sums, with nonnegative coefficients, of exterior products of
\(m-1\) factors \(i\ell_j\wedge\bar\ell_j\), where the \(\ell_j\)
are \((1,0)\)-covectors.
The current is closed when its distributional exterior derivative vanishes.
For a closed positive $(1,1)$-current $H$, or a difference of such currents, set
\begin{equation}\label{eq:char}
 \T_H(r)=2\int_{r_0}^{r}t^{1-2m}\!
                       \int_{B(t)} H\wedge\alpha^{m-1}\,dt .
\end{equation}
Here $r_0>0$ is chosen with finite initial boundary means. All constants may depend on this initial radius. A change of $r_0$ changes the characteristics by additive constants.

For a meromorphic map \(f\), let \(I_f\) be the analytic
indeterminacy set, where \(f\) has no holomorphic representative. It
has codimension at least two on the smooth source. Resolve the closure
of the graph of \(f|_{\C^m\setminus I_f}\). Its projections give a
proper modification \(\pi:Z\to\C^m\) from a smooth manifold and a
holomorphic map \(g:Z\to V\). Here a modification is a proper
bimeromorphic morphism. For a current \(P\) on \(Z\), the
pushforward is defined by
\(\langle\pi_*P,\phi\rangle=\langle P,\pi^*\phi\rangle\) for test
forms \(\phi\) on \(\C^m\). Write
$f^*\theta=\pi_*g^*\theta$ for a smooth closed $(1,1)$-form and $[f^*D]=\pi_*[g^*D]$ for an effective divisor whose support does not contain the image. These definitions are independent of the resolution, by passing to a common resolution. For a smoothly metrized line bundle $L$ put
\[
 T_{f,L}=\T_{f^*c_1(L)},\quad N_f(D)=\T_{[f^*D]},\quad
 \overline N_f(D)=\T_{[(f^*D)_{\red}]}.
\]
We use a positive metric on each ample reference bundle and abbreviate $T_{f,L}$ by $T_L$ when the mapping is fixed. For a defining section $s$ of $D$ set $m_f(r,D)=\av{-\log\|s\circ f\|^2}_r$, with the radial representatives described in Section~\ref{sec:prelims}.

We first describe the angular measure in \eqref{eq:char}. The two
properties we need are positivity and homogeneity. For the former,
duality of complex norms gives
\[
 \log F_0(v)=\sup_{\|\lambda\|_*\le1}\log|\lambda(v)|,
 \qquad v\ne0,
\]
where \(\lambda\) ranges over complex linear forms and
\(\|\lambda\|_*=\sup_{F_0(v)\le1}|\lambda(v)|\) is the dual norm. On each complex line the submean inequality passes to the supremum, and the supremum is continuous off zero. Thus $\log G$ is plurisubharmonic there, and so is $G$. In particular, $\alpha=\ddc G$ and $\beta=\ddc\log G$ are semipositive. The coefficients of $\alpha$ relative to Euclidean coordinates have degree zero in $z-b$. Hence $\alpha$ has a uniform upper bound on the punctured space.

Let $p(z)=[z-b]$ be the projection onto $\PP^{m-1}$. In the local parametrization $z-b=s(1,\zeta)$ we have $G=|s|^2h(\zeta)$ with $h(\zeta)=F_0(1,\zeta)^2$. Thus $\beta=p^*\omega_F$, where $\omega_F=\ddc\log h$ in this chart. The quotient $G/\|z-b\|_2^2$ descends to a positive $C^2$ function on projective space. It follows that $\omega_F$ represents $c_1(\cO(1))$ and that $d\nu=\omega_F^{m-1}$ has total mass one. The restriction of $\dc\log G$ to a circle over a fixed direction is $d\theta/(2\pi)$. Therefore $\eta=\dc\log G\wedge\beta^{m-1}$ induces a probability measure on $S(t)$ and
\begin{equation}\label{eq:angular-measure}
 \av{u}_t=\int_{\PP^{m-1}}\int_0^{2\pi}
 u(b+t e^{i\theta}v_\ell)\frac{d\theta}{2\pi}\,d\nu(\ell),
\end{equation}
where $v_\ell$ is any $F_0$-unit vector in the direction $\ell$. For $m=1$ the direction space consists of one point. In the polar coordinates $z=b+tv$, $v\in S(1)-b$, the form $\eta$ is independent of $t$ and has no radial component. Since $\beta^m=0$ and $\alpha=G\beta+dG\wedge\dc\log G$, we obtain the exact identity
\begin{equation}\label{eq:weighted-polar}
 \alpha^m=2m t^{2m-1}dt\wedge\eta.
\end{equation}
In particular, $\alpha$ is positive definite on a nonempty open cone with vertex $b$. Both $\eta$ and $\alpha^m$ may vanish in other directions.

Before applying Jensen's formula, we record how the center enters the
integral. For a closed positive \((1,1)\)-current \(H\), use
\(\omega_0=dd^c|z|^2\) and take \(H\wedge\omega_0^{m-1}\) as its
Euclidean trace measure. For \(m\ge2\) this measure has no atom at \(b\). Indeed, the Euclidean Lelong monotonicity formula bounds its mass on a Euclidean ball of radius $s$ about $b$ by $O(s^{2m-2})$. Hence the product $H\wedge\alpha^{m-1}$ in \eqref{eq:char}, defined off $b$ by continuous coefficients, extends by zero mass at $b$. When $m=1$ the weight is $\alpha^0=1$ and atoms are counted.

\begin{lem}\label{lem:radial-jensen}
If $u$ is locally a difference of plurisubharmonic functions, then
\begin{equation}\label{eq:jensen}
 \T_{\ddc u}(r)=\av{u}_r-\av{u}_{r_0}.
\end{equation}
The equality holds whenever the spherical means of the local potentials at $r_0$ and $r$ are finite. These radii have full measure. Equivalently, after choosing such an $r_0$, the formula gives the continuous radial representative of the mean.
\end{lem}
\begin{proof}[Proof of Lemma~\ref{lem:radial-jensen}]
For smooth $u$, Stokes' formula and the restriction $\alpha|_{S(t)}=t^2\beta|_{S(t)}$ give
\[
 t^{2-2m}\int_{B(t)}\ddc u\wedge\alpha^{m-1}
 =\int_{S(t)}\dc u\wedge\beta^{m-1}.
\]
One may first remove $B(s)$ and let $s\downarrow0$, since the coefficients of $\dc u\wedge\alpha^{m-1}$ are bounded near $b$. The use of Stokes' formula for $C^2$ potentials is justified on each compact annulus by $C^2$ approximation in local charts. On a circle in direction $\ell$, the restriction of $\dc u$ is
\[
 \frac{t}{4\pi}\frac{\partial}{\partial t}u(b+te^{i\theta}v_\ell)\,d\theta.
\]
Integrating over the directions in \eqref{eq:angular-measure} gives
\[
 \frac{d}{dt}\av{u}_t=2t^{1-2m}\int_{B(t)}\ddc u\wedge\alpha^{m-1}.
\]
Integration in $t$ proves \eqref{eq:jensen} for smooth $u$.

For general $u$, take convolution with a smooth nonnegative radial approximate identity on a slightly larger ball. Locally the two plurisubharmonic terms in $u$ are approximated from above. A partition of unity and monotone convergence therefore give convergence of their boundary integrals at the stated radii. Local integrability and polar coordinates give finiteness for almost every radius, since $\eta$ has bounded density in angular coordinates on any compact annulus. On the left of \eqref{eq:jensen}, interchanging the $t$- and $z$-integrals gives the continuous compactly supported scalar weight
\[
 z\longmapsto 2\int_{r_0}^{r}\mathbf 1_{\{F_0(z-b)<t\}}t^{1-2m}\,dt .
\]
Away from $b$, weak convergence of the currents thus gives convergence after multiplication by $\alpha^{m-1}$. For $m\ge2$ the regularized positive currents have uniformly bounded mass on a fixed neighborhood of $b$. The Euclidean Lelong estimate bounds their masses on the ball of radius $s$ by $Cs^{2m-2}$ uniformly. Letting $s\downarrow0$ handles the center. For $m=1$ weak convergence against the scalar weight suffices, even when $u$ has a logarithmic pole at $b$.
\end{proof}

We now apply Lemma~\ref{lem:radial-jensen} to the logarithm of the
norm of a defining section of \(D\). Its two curvature terms give the
counting function and the characteristic, respectively.

\begin{thm}[First main theorem]\label{thm:first}
Let $f:\C^m\dashrightarrow V$ be meromorphic, with $V$ a smooth projective variety, and let $D\in |L|$ be an effective divisor not containing the image. Then
\[
                  N_f(r,D)+m_f(r,D)=T_{f,L}(r)+O(1).
\]
The dimensions and the generic rank of $f$ are arbitrary.
\end{thm}

\begin{proof}[Proof of Theorem~\ref{thm:first}]
Take a smooth resolution of the graph of the meromorphic mapping $f$, with projections $\pi:Y\to\C^m$ and $g:Y\to V$. Here $\pi$ is a proper modification and $g$ is holomorphic. Let $s$ define $D$, let $h$ be the chosen smooth metric on its line bundle $L$, and put $u=\log\|f^*s\|_h^2$ off the indeterminacy set. On \(Y\), the pullback of \(s\) is a holomorphic section and
\[
 \ddc\log\|g^*s\|_{g^*h}^{2}
       =[g^*D]-g^*c_1(L,h).
\]
Applying the proper pushforward by \(\pi\) gives
\[
 \ddc u=\pi_*[g^*D]-\pi_*g^*c_1(L,h).
\]
Here the pushforward of the locally integrable potential on $Y$ is the locally integrable extension of $u$, since in top degree the change of variables holds on the complement of the exceptional set, which has measure zero. The displayed right side is locally a difference of closed positive currents, as each smooth curvature form on $V$ is a difference of positive closed forms after adding a sufficiently large K\"ahler form. Hence $u$ has local potentials of the type in Lemma~\ref{lem:radial-jensen}, up to a pluriharmonic summand. Divisors contracted by $\pi$ to codimension at least two have zero pushforward as $(1,1)$-currents. Thus the two terms on the right give the usual divisor pullback and the graph pullback used for $T_L$, independently of the resolution. By \eqref{eq:jensen},
\(\av{u}_r-\av{u}_{r_0}=N_f(r,D)-T_L(r)\).
Since the proximity is \(-\av{u}_r\), this yields
\[
 N_f(r,D)+m_f(r,D)=T_L(r)-\av{u}_{r_0}.
\]
Changing $h$ adds to $u$ the pullback of a bounded smooth function on $V$. Formula \eqref{eq:jensen} then changes the characteristic by $O(1)$.
\end{proof}

\begin{prop}\label{prop:fmt-range}
For a holomorphic map, Theorem~\ref{thm:first} holds with any complex manifold as target, any holomorphic line bundle with smooth metric, and any defining section whose pullback is not identically zero. For meromorphic maps it suffices that the target be K\"ahler and that the graph projection be proper over the source. The same assertions hold for the domain formula in Proposition~\ref{prop:green-first}.
\end{prop}
\begin{proof}[Proof of Proposition~\ref{prop:fmt-range}]
For holomorphic $f$, the pullback of a local logarithmic norm is the sum of the logarithm of the squared modulus of a holomorphic function and a smooth function. On each relatively compact source ball the smooth closed form $f^*c_1(L)$ is bounded on both sides by constant multiples of the Euclidean form. Thus the Poincar\'e--Lelong identity has the potentials required by Proposition~\ref{prop:every-norm}. For a meromorphic map, work on the smooth graph as in Theorem~\ref{thm:first}. Over a relatively compact source ball its image in the target lies in a compact set. On this set the two-sided curvature bound holds with a multiple of the target K\"ahler form. Pullback and proper pushforward therefore express the curvature current locally over the ball as a difference of positive closed currents. The proof of the first main theorem now applies. For Proposition~\ref{prop:green-first} the same argument is local on source charts. If $u=\log\|s\circ f\|^2$, the exact radial identity has initial constant $-\av{u}_{r_0}$. A noncompact target need not give a global lower bound for the proximity, so the exact identity here carries no automatic inequality $N_f\le T_{f,L}+O(1)$. If the image lies in the divisor, the defining section pulls back identically to zero and the two separate terms in the stated identity cease to be defined.
\end{proof}

\subsubsection{The swept measure of a nonsmooth norm}\label{sec:swept-norm}

Let $F$ be any complex norm on $\C^m$, $b\in\C^m$, and
$G(z)=F(z-b)^2$. Put $B(t)=\{G<t^2\}$. The dual norm formula used in
Section~\ref{sec:prelims} shows that $G$ is continuous and
plurisubharmonic. For a closed positive $(1,1)$-current $H$ define
$H\wedge\alpha^{m-1}$, $\alpha=\ddc G$, by the Bedford--Taylor
recursion $\ddc G\wedge P=\ddc(GP)$ \cite{BedfordTaylor}. This defines
the same characteristic \eqref{eq:char}, including when $m=1$.
For $s>0$ define the swept measure and the normalized spherical mean by
\[
 \mu_s=(\ddc\max\{G,s\})^m-\mathbf 1_{\{G\ge s\}}\alpha^m,\qquad
 \eta_t=t^{-2m}\mu_{t^2},\qquad
 \av{u}_t=\int u\,d\eta_t .
\]
The positive measure $\mu_s$ is supported on $\{G=s\}$
\cite[Definition~1.6]{DemJensen}.

\begin{prop}\label{prop:every-norm}
The first main theorem holds for every complex norm, with arbitrary
center and the characteristic and boundary measure just defined.
\end{prop}
\begin{proof}[Proof of Proposition~\ref{prop:every-norm}]
Write $\delta_t(z)=b+t(z-b)$. The homogeneity
$\delta_t^*\alpha^m=t^{2m}\alpha^m$ implies that $\alpha^m$ gives
zero mass to $b$ and to each level $\{G=s\}$. Indeed, a positive
level mass would give uncountably many disjoint positive-mass levels
in a compact annulus. We first claim that $\eta_t$ is a probability
measure and that, as measures in polar coordinates,
\begin{equation}\label{eq:rough-polar}
       \eta_t=(\delta_t)_*\eta_1,\qquad
       \alpha^m=2m t^{2m-1}\,dt\,d\eta_t .
\end{equation}
For clarity the last equality means integration first against $\eta_t$
and then against $2mt^{2m-1}dt$. To see it, translate $b$ to $0$ and
average $G(Uz)$ against a smooth approximate identity on $U(m)$, adding
$\varepsilon |z|^2$ and sending $\varepsilon$ to zero. The square roots
are complex norms by the integral triangle inequality. The squared
norms $G_j$ are smooth off zero and converge locally uniformly to $G$.
Their Monge--Amp\`ere measures, and those of $\max(G_j,s)$, converge
weakly by continuity of Bedford--Taylor products under locally uniform
convergence. The restricted measures on $\{G_j\ge s\}$ converge as well,
by squeezing between adjacent sublevels and using the zero level mass.
The smooth formula \eqref{eq:weighted-polar} therefore passes to the
limit against continuous tests of compact support, with dominated
convergence in $t$. It gives \eqref{eq:rough-polar} and total mass one.
For $m=1$ this is normalized angular measure on the circle.

For a plurisubharmonic $u$, let $A(s)=\av{u}_{\sqrt s}$. The
Lelong--Jensen formula \cite[Theorem~1.7]{DemJensen} ensures
integrability and gives
\[
 s^mA(s)-m\int_0^s t^{m-1}A(t)\,dt
      =\int_0^s\!dt\int_{\{G<t\}}\ddc u\wedge\alpha^{m-1}.
\]
The identity also applies on any larger sublevel when $u$ is only
defined there. Its right side is locally absolutely continuous in
$s>0$. Differentiation gives
$s^m A'(s)=\int_{\{G<s\}}\ddc u\wedge\alpha^{m-1}$ almost everywhere.
Integrating between $r_0^2$ and $r^2$ gives \eqref{eq:jensen}.
Subtraction gives the same formula for differences of such potentials.
In particular, the curvature and divisor identities of Theorem~\ref{thm:first}
and \eqref{eq:general-current} have right sides which are differences
of closed positive currents on $\C^m$. On a Euclidean ball containing
the desired sublevel each positive current has a plurisubharmonic
potential. Subtracting these potentials leaves a pluriharmonic
summand. Thus the formula applies to the required locally integrable
representatives also across indeterminacy sets. Poincar\'e--Lelong
now gives Theorem~\ref{thm:first}.
\end{proof}

\subsubsection{The Green characteristic on a relatively compact domain}

Let $M$ be a complex manifold of dimension $m$ with a smooth Hermitian metric $h$ and let $U\Subset M$ be a connected domain with smooth nonempty boundary. Write $\omega$ for its fundamental form, $dV=\omega^m/m!$, and define $L$ by
\[
                 (Lv)dV=\ddc v\wedge\omega^{m-1}/(m-1)! .
\]
This is an elliptic operator with $L1=0$. Fix a smooth nonnegative probability density $\rho\,dV$ compactly supported in $U$. For a continuous boundary function \(\phi\), let \(H_U\phi\)
be its \(L\)-harmonic extension to \(U\), so \(L(H_U\phi)=0\) and
\(H_U\phi=\phi\) on \(\partial U\). The averaged harmonic measure
\(\mu_U\) is the probability measure determined by
\(\int_{\partial U}\phi\,d\mu_U=\int_U(H_U\phi)\rho\,dV\).
The corresponding Green occupation density \(G_U\) is normalized by
\[
        \int_{\partial U}v\,d\mu_U-\int_U v\rho\,dV
                =\int_U G_U(Lv)\,dV
\]
for smooth $v$ on a neighborhood of $\overline U$. To obtain this identity, solve the Dirichlet problems for the harmonic extension of the boundary data and for the inverse of $-L$ with zero boundary values, and average their Green representation against $\rho\,dV$ \cite[Chapters~6 and~8]{GT}. The maximum principle gives $G_U\ge0$ and $\mu_U(\partial U)=1$. Elliptic regularity for the adjoint problem gives $G_U$ smooth up to the boundary with zero trace. In particular the kernel, extended by zero, is continuous and bounded.

\begin{prop}\label{prop:green-first}
Let $f:M\dashrightarrow V$ be meromorphic, with $V$ smooth and projective, and $D\in|L_0|$ effective and not containing the image. Set $u=\log\|s\circ f\|^2$ for a section defining $D$. Define
\[
 \mathcal G_U(H)=\int_U G_U H\wedge\omega^{m-1}/(m-1)!,
 \qquad m_U(D)=-\int_{\partial U}u\,d\mu_U .
\]
Then
\begin{equation}\label{eq:source-green}
  \mathcal G_U([f^*D])+m_U(D)
       =\mathcal G_U(f^*c_1(L_0))-\int_U u\rho\,dV .
\end{equation}
The initial term is constant as $U$ varies with $\rho$ fixed.
\end{prop}
\begin{proof}[Proof of Proposition~\ref{prop:green-first}]
As in the proof of Theorem~\ref{thm:first}, $\ddc u=[f^*D]-f^*c_1(L_0)$, and $u$ is locally a difference of plurisubharmonic functions. The Green identity extends to such potentials as follows. On a coordinate ball take a plurisubharmonic potential $v$ and a nonnegative smooth cutoff $\chi$ supported in the chart. Apply the smooth identity to $\chi v_\varepsilon$, with $v_\varepsilon$ a decreasing convolution regularization. The Hessians converge as measures against the continuous weight $G_U\chi\omega^{m-1}$. The terms differentiating the cutoff converge by local $W^{1,1}$ convergence. Indeed, a plurisubharmonic function has a positive Euclidean Laplacian measure, whose local Newton potential has integrable first derivatives. The harmonic remainder is smooth. Monotone convergence on the boundary identifies the integral of $\chi v$ in its upper semicontinuous representative and shows that it is finite. A partition of unity and subtraction give the Green identity for $u$. Substitution of its current identity proves the formula.
\end{proof}

A smooth complex Finsler norm can supply $h$ through the second moment construction in Corollary~\ref{cor:parallel-source}. Formula~\eqref{eq:source-green} also applies when $U$ is a smoothly bounded distance ball. The same Green identity holds on relatively compact domains with nonempty $C^{1,1}$ boundary. Indeed, the zero-Dirichlet adjoint problem for the smooth uniformly elliptic scalar operator with smooth compactly supported starting density has a solution in $W^{2,p}$ for every finite $p$ by boundary regularity, localization and the Dirichlet estimates \cite[Chapter~9]{GT}. Its zero extension is continuous, which is exactly the property required to test the Hessian measures in the proof. The harmonic exit measure is well defined by the Dirichlet problem and is positive by the maximum principle. The identity for smooth test functions and then for local differences of plurisubharmonic functions follows by the same argument. The averaged initial measure avoids a singularity at any prescribed point. A point mass instead gives the analogous formula wherever the initial logarithmic value and the Green integrals are finite.

\subsection{Jensen's formula and its rigidity on distance balls}\label{sec:source-radial}

For the square of a complex norm the logarithmic radius has vanishing
top Monge--Amp\`ere measure off the center. We now compute the term
which enters Jensen's formula when the radius is a distance function.
Let $X$ be a complex manifold of dimension $m$, fix $b\in X$, and
put $G(x)=d_F(b,x)^2$ for a complex Finsler distance $d_F$. We assume
that $G$ is plurisubharmonic. The calculation below applies more
generally to a continuous plurisubharmonic function $G\ge0$ with
$G^{-1}(0)=\{b\}$. Write $B(t)=\{G<t^2\}$ and $S(t)=\{G=t^2\}$.
Suppose that $\overline{B(t)}$ is compact in the domain of $G$ for
$0<t<R$, and that $G$ is $C^2$ with $dG\ne0$ on $B(R)\setminus\{b\}$.
With the normalization of \eqref{eq:char}, put
\[
 \tau=\log G,\qquad \alpha=dd^cG,\qquad \beta=dd^c\tau,\qquad
 A_u(t)=\int_{S(t)}u\,d^c\tau\wedge\beta^{m-1}.
\]
Spheres carry their boundary orientation. For a difference $H$ of
closed positive $(1,1)$-currents put
\[
 \mathcal T_{s,r}(H)=2\int_s^r t^{1-2m}
             \int_{B(t)}H\wedge\alpha^{m-1}\,dt .
\]
The mixed product at $b$ is defined by successive applications of
$P\mapsto dd^c(GP)$ to each positive current. In dimension one it is
$H$ itself, including any atom at the center.

\begin{thm}\label{thm:intrinsic-radial}
For $u$ smooth on $B(R)$ and $0<s<r<R$ one has
\begin{equation}\label{eq:source-correction}
 A_u(r)-A_u(s)
 =\mathcal T_{s,r}(dd^c u)
   +\int_{\{s^2<G<r^2\}}u\,\beta^m .
\end{equation}
Consequently the identity $A_u(r)-A_u(s)=\mathcal T_{s,r}(dd^c u)$
holds for all such $u,s,r$ if and only if
\[
                 (dd^c\log G)^m=0\quad\hbox{on }B(R)\setminus\{b\}.
\]
If $\log G$ is plurisubharmonic there, the same condition is equivalent
to constancy of $A_1(t)$ on $(0,R)$.
\end{thm}
\begin{proof}[Proof of Theorem~\ref{thm:intrinsic-radial}]
The restriction of $\alpha=G\beta+dG\wedge d^c\tau$ to $S(t)$ equals
$t^2\beta$. Since $\alpha^{m-1}$ is a closed current throughout the
ball and is continuous near its boundary, Stokes' formula gives
\[
 \int_{S(t)}d^c u\wedge\beta^{m-1}
       =t^{2-2m}\int_{B(t)}dd^c u\wedge\alpha^{m-1}.
\]
For instance, apply closedness to smooth cutoffs of $B(t)$ and pass to
the boundary in a collar. This avoids an evaluation at $b$.
For real $u$, the equality
\[
 du\wedge d^c\tau\wedge\beta^{m-1}
       =d\tau\wedge d^c u\wedge\beta^{m-1}
\]
follows by taking the $(m,m)$ part. Integrating
$d(u\,d^c\tau\wedge\beta^{m-1})$ over the annulus and slicing the
first term by $t=\sqrt G$, we obtain
\[
 A_u(r)-A_u(s)
  =\int_s^r\frac{2\,dt}{t}
     \int_{S(t)}d^cu\wedge\beta^{m-1}
    +\int_{\{s^2<G<r^2\}}u\,\beta^m .
\]
Indeed $d\tau=2\,dt/t$ on this annulus. Substituting the preceding
boundary identity proves \eqref{eq:source-correction}. These Stokes identities for $C^2$ data also follow
by $C^2$ approximation on compact collars and annuli. Tests supported
in the open annulus detect $\beta^m$ there. If $\beta\ge0$, the
measure $\beta^m$ is positive, so that the test $u=1$ suffices.
\end{proof}

The correction term only uses an annulus. Thus a logarithmic pole at
$b$ is consistent with exactness. For a Finsler distance continuous
and locally comparable to a Hermitian distance, one has
$\tau=\log|z|^2+O(1)$ in coordinates centered at $b$. When $\tau$ is
plurisubharmonic and $\beta^m=0$ away from $b$, its residual
Monge--Amp\`ere mass equals one by comparison in both directions with
$\log|z|^2$. Stokes' formula for the truncations $\max(\tau,-j)$ then
gives $A_1(t)=1$. We use here the
comparison and boundary measure formulas of Demailly \cite{DemJensen}.
On a distance ball meeting a cut locus, the regularity hypothesis in
Theorem~\ref{thm:intrinsic-radial} requires a separate verification.

\begin{cor}\label{cor:radial-divisor}
Let $f$ be holomorphic from $B(R)$ into a projective manifold. Give a
line bundle $L$ a smooth Hermitian metric $h$ and let $e$ be a section
with effective divisor $D$. Suppose $f(B(R))\not\subset D$. Put
$u=\log\|f^*e\|_h^2$, $m_D(t)=-A_u(t)$,
$N=\mathcal T_{s,r}([f^*D])$ and $T=\mathcal T_{s,r}(f^*c_1(L,h))$.
Then at almost every pair of radii $0<s<r<R$ one has
\[
        N+m_D(r)=T+m_D(s)
               -\int_{\{s^2<G<r^2\}}u\,\beta^m .
\]
In particular the uncorrected first main theorem follows from
$(dd^c\log G)^m=0$ off $b$.
\end{cor}
\begin{proof}
For $\varepsilon>0$ put
\[
                       u_\varepsilon=\log(\|f^*e\|_h^2+\varepsilon).
\]
Apply \eqref{eq:source-correction} to $u_\varepsilon$. These smooth functions decrease to $u$,
which is locally integrable. On any relatively compact coordinate
ball the currents $dd^cu_\varepsilon$ are bounded below by a fixed
negative multiple of $dd^c|z|^2$. Indeed, off the divisor
$u_\varepsilon=\log(e^u+\varepsilon)$, the outer function is convex,
and its derivative lies in $[0,1]$. The bound extends across the
divisor by smoothness. These currents converge weakly to $dd^cu$,
and wedging with $\alpha^{m-1}$ preserves this convergence. To see
this locally, add the fixed positive form, then iterate
$P\mapsto dd^c(GP)$. Positivity gives local mass bounds, and continuity
of $G$ gives weak convergence of $GP$ at each step. The radial integral
tests the resulting measures against the continuous compactly
supported function $2\int_s^rt^{1-2m}{\bf1}_{B(t)}\,dt$.
On the annulus the coefficients of $\beta^m$ are continuous. On a
regular sphere $d^c\tau\wedge\beta^{m-1}$ is nonnegative, by the
restriction of $\alpha$ to the complex tangent space. Slicing and local
integrability give finite boundary means almost everywhere, and
monotone convergence applies there. The asserted sign now follows
from $dd^cu=[f^*D]-f^*c_1(L,h)$.
\end{proof}

\begin{prop}[Continuous distance potentials]\label{prop:source-rough}
Keep the compactness and zero-set hypotheses on $G$. Assume only that
$G$ is continuous and $\log G$ is plurisubharmonic off $b$. Then $G$
is plurisubharmonic by removability at $b$. For $a>0$ take Demailly's
positive measure on the level set,
\[
 \mu_a=(dd^c\max(G,a))^m-{\bf1}_{\{G\ge a\}}\alpha^m,\qquad
 A_u(t)=t^{-2m}\int u\,d\mu_{t^2}.
\]
For every pair of radii, \eqref{eq:source-correction} holds with the
annulus interpreted as $\{s^2\le G<r^2\}$ and with
$\beta^m$ the Bedford--Taylor measure on the punctured ball.
Consequently the distance Jensen formula holds for all smooth tests
and every pair of radii exactly when this measure vanishes off
$b$. The divisor identity in Corollary~\ref{cor:radial-divisor} also
holds with these boundary measures. No smoothness of the distance
spheres is required here.
\end{prop}
\begin{proof}
Write $W(q)=2\int_s^r{\bf1}_{\{q<t^2\}}t^{1-2m}\,dt$. We claim that
the following equality holds in the sense of currents:
\[
 dd^c\!\left(W(G)\alpha^{m-1}\right)=
 r^{-2m}\mu_{r^2}-s^{-2m}\mu_{s^2}
       -{\bf1}_{\{s^2\le G<r^2\}}\beta^m .
\]
For smooth $G$ this holds at each pair of regular levels. Indeed, in
the annulus $W'(q)=-q^{-m}$, so differentiation gives $-\beta^m$.
The jumps of $W'$ at the endpoints supply the two boundary terms,
since at a regular level $\mu_a$ is the restriction of
$d^cG\wedge\alpha^{m-1}$ with the boundary orientation. The
calculation allows critical points inside the annulus.

The assertion is local. Near $b$ both sides vanish because $W(G)$ is
constant and $\alpha^{m-1}$ is closed. On coordinate balls away from
$b$, approximate the continuous plurisubharmonic $\tau=\log G$ locally
uniformly by smooth plurisubharmonic convolutions $\tau_j$ and put
$G_j=\exp(\tau_j)$. Almost every pair of levels is regular for every
$G_j$ in a fixed countable covering. In addition we may choose the
levels so that $\alpha^m$ and $\beta^m$ give them zero mass. The
products for $G_j$, $\tau_j$ and $\max(G_j,a)$ converge weakly by
continuity of mixed products under locally uniform convergence.
Their restrictions in the displayed formula also converge, by
squeezing the moving sublevels between two fixed sublevels and using
the zero masses at the endpoints. Since $W(G_j)$ converges locally
uniformly to $W(G)$, the equality follows at these levels. For
$a_j\uparrow a$ the measures $\mu_{a_j}$ tend weakly to $\mu_a$ by
their definition. The maxima converge locally uniformly and the
indicators decrease to $\mathbf{1}_{\{G\ge a\}}$. Approximating each
endpoint from below by good levels gives the asserted half-open
annulus by dominated convergence. Pair the identity with a
smooth test equal to $u$ on $\overline{B(r)}$. Positivity, or testing
on relatively compact annuli, gives the stated equivalence.

For the divisor formula apply the same equality first to
$\log(\|f^*e\|_h^2+\varepsilon)$. On compact annuli
$\log\|f^*e\|_h^2$ is locally integrable with respect to $\beta^m$ and
$\mu_{t^2}$, by the integrability of plurisubharmonic functions against
products of complex Hessians of locally bounded plurisubharmonic
functions (apply this to $\tau$ and to $\max(G,t^2)$).
For this integrability result see
\cite[Theorem~1.8]{DemPotential}.
The convergence of the bulk current against the continuous weight
$W(G)$ follows as in Corollary~\ref{cor:radial-divisor}, and monotone
convergence handles the other terms.
\end{proof}

\begin{exa}\label{ex:hyp-radius}
Take the unit disk with length element $2|dz|/(1-|z|^2)$ and center
$0$. Its geodesic circle of radius $t$ has Euclidean radius
$a(t)=\tanh(t/2)$ and length $2\pi\sinh t$. Consequently $A_1(t)=
\sinh(t)/t$. Even division by this mass fails to give a first main
theorem with bounded error for the same radial characteristic. To
see this, take $f(z)=[1:z]$, $D=\{[1:0]\}$ and the Fubini--Study
metric of mass one. On the circle the proximity integrand is the
constant $\log((1+a(t)^2)/a(t)^2)$, which tends to $\log 2$. The
counting and characteristic functions with fixed lower radius $s>0$
are
\[
 N=2\log(r/s),\qquad
 T=2\int_s^r \frac{a(t)^2}{1+a(t)^2}\frac{dt}{t}
       =\log r+O(1).
\]
Here the pullback curvature has mass $a^2/(1+a^2)$ on the Euclidean
disk of radius $a$, and $1-a(t)=O(e^{-t})$. Thus with probability
measure on the circles $N+m_D(r)-T=\log r+O(1)$.
\end{exa}

For the occupation measure of a Dirichlet Green kernel, the exact first
main identity on a relatively compact domain is \eqref{eq:source-green}
of Proposition~\ref{prop:green-first}. The domain may be a smooth
distance ball. The term involving $\beta^m$ in
\eqref{eq:source-correction} belongs to the characteristic with radial
weight $2t^{1-2m}\,dt$. The Green identity uses its own occupation measure.

\subsubsection{Euclidean rigidity on a curve}\label{sec:exactcurve}
Let $(M,g)$ be a connected, smooth, complete noncompact complex Finsler curve with its associated Riemannian metric. Fix $b\in M$ and put $\rho(x)=d_g(b,x)$. For almost every $t>0$ put
\[
 M_u(t)=\frac{1}{2\pi t}\int_{\rho=t}u\,d\mathcal H^1_g .
\]
Here $\mathcal H^1_g$ is arclength. Coarea gives this definition without a regularity assumption on the cut locus. On a smooth distance circle $M_u(t)=\int_{\rho=t}u\,d^c\log\rho^2$ with its boundary orientation.

\begin{thm}\label{thm:euclideanrigidity}
The following two assertions are equivalent.
\begin{itemize}
\item[\textup{(i)}] For every real $u\in C^\infty_c(M)$ and almost every pair $0<s<r$,
\begin{equation}\label{eq:exactlength}
 M_u(r)-M_u(s)=2\int_s^r\frac{dt}{t}\int_{\rho<t}dd^cu .
\end{equation}
\item[\textup{(ii)}] The pointed surface $(M,g,b)$ is isometric to the Euclidean plane with its origin.
\end{itemize}
\end{thm}
\begin{proof}[Proof of Theorem~\ref{thm:euclideanrigidity}]
We first prove that \textup{(i)} implies \textup{(ii)}. Take $u$ supported in a compact subset of $M\setminus\{b\}$. We may choose $s$ below the least distance to the support and $r$ above its greatest distance so that \eqref{eq:exactlength} holds. Both boundary terms are zero. Fubini's theorem and $\int_M dd^cu=0$ give
\[
 0=\int_M\log(r/\rho)\,dd^cu=-\int_M\log\rho\,dd^cu .
\]
Thus $\log\rho$ is weakly harmonic away from $b$. In a holomorphic coordinate $dd^cu=(4\pi)^{-1}\Delta_g u\,dA_g$. Weyl's lemma implies that $\rho$ is smooth away from $b$. The distance is $1$-Lipschitz, and through every $x\ne b$ there is a minimizing geodesic from $b$. Its terminal unit velocity realizes the derivative $1$. It follows that $|\nabla\rho|=1$ and
\[
                  \Delta_g\rho=\frac{1}{\rho}\qquad(\rho>0).
\]

We next determine the angular coefficient of the metric in geodesic
polar coordinates. Choose a small geodesic circle in a normal
neighborhood of $b$. Along the flow of $\nabla\rho$ the function $\rho$ increases at unit speed. Hopf--Rinow gives compactness of every closed annulus with positive inner radius, so this flow identifies every positive level with the small circle. Moreover $\nabla_{\nabla\rho}\nabla\rho=0$, since $|\nabla\rho|^2=1$. Extending the ordinary polar angle by this flow gives
\[
 g=dt^2+J(t,\theta)^2d\theta^2,\qquad
 \partial_t\log J=\Delta_g\rho=\frac1t .
\]
For each $\theta$, this equation gives $J(t,\theta)=c(\theta)t$.
The differential of the exponential map at zero is the identity,
so $J(t,\theta)/t\to1$ as $t\downarrow0$ by the polar-coordinate expansion in \cite{PetersenRiem}.
It follows that $c(\theta)=1$. The polar isometry therefore extends
over $b$.

For \textup{(ii)}$\Rightarrow$\textup{(i)}, take Euclidean polar
coordinates and differentiate the circular mean. The divergence
theorem gives $M'_u(t)=(2/t)\int_{\rho<t}dd^cu$. Integration between
$s$ and $r$ gives \eqref{eq:exactlength}.
\end{proof}

\begin{exa}\label{ex:largeonly}
There are complete nonflat metrics for which \eqref{eq:exactlength} holds for every pair of sufficiently large radii and every $u$. On $\C$, choose a nonzero smooth radial perturbation $a(t)-1$ supported in $1<t<2$, of integral zero, with $a>0$. Give $\C$ the metric $a(|z|)^2|dz|^2$. Each path out to coordinate radius $t$ has length at least $\int_0^t a(s)\,ds$, and the radial segment realizes it. For $t\ge2$ this integral is $t$. All these distance balls and their boundary arclengths are Euclidean, and the two-form $dd^cu$ is independent of $a$. This proves the assertion. The curvature $-a^{-2}\Delta_{\rm eucl}\log a$ is nonzero somewhere, since a compactly supported harmonic function on $\C$ is zero. In particular a first main theorem with bounded error at infinity cannot, by itself, imply the rigidity in Theorem~\ref{thm:euclideanrigidity}.
\end{exa}

\subsubsection{The Green characteristic on a rotational surface}\label{sec:rotmodel}
Suppose a smooth complete oriented surface has global geodesic polar coordinates about $b$, and
\[
 g=dr^2+J(r)^2d\theta^2,\qquad 0<r<\infty,\quad \theta\in\mathbb R/(2\pi\mathbb Z).
\]
We assume $J>0$ away from $b$ and that the metric extends smoothly at $b$ with $J'(0)=1$ and $J(0)=0$. We take the complex structure induced by the oriented metric. For $r>r_0>0$ and a meromorphic function $h$, put
\[
 \begin{split}
 T_h^G(r)&=2\int_{r_0}^r\frac{dt}{J(t)}\int_{B_g(b,t)}h^*\omega,\\
 \overline N_h^G(r,a)&=2\int_{r_0}^r\frac{\#(h^{-1}(a)\cap B_g(b,t))}{J(t)}\,dt .
 \end{split}
\]
The ordinary counting function $N_h^G$ counts multiplicities. For $T_h^G\to\infty$ write $\bar\delta^G_h(a)=1-\limsup_{r\to\infty}\overline N_h^G(r,a)/T_h^G(r)$. A sum of defects may be read as the supremum of its finite subsums.

\begin{thm}\label{thm:rotation}
The following properties of this surface are equivalent.
\begin{itemize}
\item[\textup{(a)}] $\displaystyle\int_1^\infty\frac{dt}{J(t)}=\infty$.
\item[\textup{(b)}] For every nonconstant meromorphic $h$ with $T_h^G(r)\to\infty$ and every finite set of distinct values, $\sum_j\bar\delta_h^G(a_j)\le2$.
\item[\textup{(c)}] Two nonconstant meromorphic functions sharing five distinct values ignoring multiplicity are identical.
\item[\textup{(d)}] For every nonconstant meromorphic $h$ with $T_h^G(r)\to\infty$ and each $q\ge3$ distinct sphere values, there exists a sequence $r_k\to\infty$ such that
\[
 (q-2)T_h^G(r_k)\le \sum_{j=1}^q\overline N_h^G(r_k,a_j)+o(T_h^G(r_k)).
\]
\end{itemize}
Under {\textup{(a)}} the truncated second main estimate holds outside a set $E$ satisfying $\int_E s(t)\,dt/J(t)<\infty$, where $s(r)=\exp\int_1^r dt/J(t)$. Its error there is $o(T_h^G(r))$ for every nonconstant $h$.
\end{thm}
\begin{proof}[Proof of Theorem~\ref{thm:rotation}]
We first identify the conformal radius of a ball. Put $s=s(r)$.
Since $ds/s=dr/J(r)$, 
\[
  g=\frac{J(r)^2}{s^2}\big(ds^2+s^2d\theta^2\big).
\]
It follows that $w=s e^{i\theta}$ is a conformal coordinate off $b$. Smoothness at the pole gives $J(r)=r+O(r^3)$, so $s/r$ tends to a positive limit. By removability at the pole, $w$ identifies the whole surface conformally with $|w|<s_\infty$, where $s_\infty=\lim_{r\to\infty}s(r)$. In this coordinate the angular measure is $d\theta/(2\pi)$, and $\log(s(r)/|w|)$ is the positive Dirichlet Green kernel with pole at zero in the ball of radius $r$, with the usual logarithmic
normalization \cite{RansfordPotential}. Substituting $ds/s=dr/J(r)$
in the two radial integrals gives the circular Nevanlinna functions with initial radius $s(r_0)$. In particular the Green first main identity holds for either value of $s_\infty$ by the disk Jensen formula.

If {\textup{(a)}} holds, the coordinate takes values in all of $\C$. The plane second main theorem, its defect relation and the five-value theorem give {\textup{(b)}}, {\textup{(c)}} and {\textup{(d)}}. For the error statement, the classical estimate for a transcendental function has error $O(\log^+ T+\log s)$ off a set of finite length in $s$, and $T/\log s\to\infty$. For rational functions it has error $O(1)$, also obtained by counting the finite ramification divisor. See \cite{NevNotes,Schweizer}. Pulling back the exceptional set gives the asserted integral since $ds=s\,dt/J(t)$.

Suppose next that $s_\infty<\infty$ and rescale the coordinate to the unit disk $\mathbb D$. We construct a counterexample to {\textup{(b)}} and {\textup{(d)}} with unbounded characteristic. Let $p:\mathbb D\to Y=\PP^1\setminus\{0,1,\infty\}$ be the holomorphic universal covering. The uniformization theorem gives this disk covering (the plane is excluded by Picard's theorem). We claim that
\begin{equation}\label{eq:infinitegreen}
                  \int_{\mathbb D}\log(1/|z|)\,p^*\omega=\infty .
\end{equation}
Indeed, if the integral were finite, the change of variables formula would make
\[
 P(y)=\sum_{p(z)=y}\log(1/|z|)
\]
integrable against $\omega$ on $Y$. In an evenly covered coordinate disk missing $p(0)$, partial sums over its inverse branches are positive harmonic functions. They are bounded at some point by integrability. Harnack's convergence theorem then gives a finite harmonic limit throughout the disk. At $p(0)$ one term has a positive logarithmic pole, and the same argument applied to the remaining sum gives a harmonic remainder. Choose a constant $c$ larger than $P$ at some regular point. The function $-\min(P,c)$ is bounded and subharmonic on $Y$, including at $p(0)$, where it is locally constant. It extends subharmonically across the three punctures and must be constant on the sphere. Its values near $p(0)$ and at the chosen regular point contradict this. This proves \eqref{eq:infinitegreen}.

By Tonelli's theorem the full disk characteristic from zero is twice the integral of $\log(s/|z|)\,p^*\omega$ over $|z|<s$ in the rescaled coordinate. Changing the fixed initial radius changes it by a constant. Monotone convergence and \eqref{eq:infinitegreen} give $T_p^G(r)\to\infty$. The three missing values all have defect one, and their counting functions vanish at every radius. This contradicts both {\textup{(b)}} and {\textup{(d)}}.

For \textup{(c)}, take the punctured plane of Example~\ref{ex:attained}.
The two polynomials in that example share five attained simple values
there. The surface has at least three punctures, since the five distinct
polynomial fibers have additional roots outside the marked set.
Uniformization and Picard's theorem give it a surjective disk covering.
Pulling back the two functions gives distinct meromorphic functions on
the disk with the same five nonempty fibers. This disproves \textup{(c)}
and completes the equivalence.

\end{proof}

\begin{cor}\label{cor:simplyconn}
On a simply connected noncompact complex Finsler curve, universal five-value uniqueness holds if and only if the underlying Riemann surface is biholomorphic to $\C$. No hypothesis on the Finsler metric is required.
\end{cor}
\begin{proof}
By uniformization, a simply connected noncompact Riemann surface is
conformally the plane or the disk. This is the classical type
dichotomy discussed in \cite{SarioNakai}. The preceding proof treats both cases using only the complex structure.
\end{proof}

\begin{exa}
Take a smooth positive interpolation from $J(r)=r$ near zero to $J(r)=r(\log r)^\gamma$ near infinity, where $\gamma>0$. Each metric is complete and $\int^\infty dr/J(r)=\infty$ exactly when $\gamma\le1$. Moreover
\[
 K(r)=-J''(r)/J(r)
      =-\frac{\gamma}{r^2\log r}
       -\frac{\gamma(\gamma-1)}{r^2(\log r)^2}
\]
at large radii. For $\gamma=1$ and $\gamma=2$ curvature is negative near infinity and tends to zero with the same order. The first surface satisfies the classical defect bound and five-value uniqueness. The second admits both counterexamples in Theorem~\ref{thm:rotation}.
\end{exa}

\subsection{Norms and complex Finsler distance balls}\label{sec:examples}

Let $F$ be a complex Finsler norm. Its absolute homogeneity gives
$F(z,v)=a(z)|v|$ in a local coordinate on a Riemann surface. In
higher dimensions the dependence on the tangent direction need not
come from a Hermitian form. In complex fiber coordinates \(v=(v^1,\ldots,v^m)\), strong
pseudoconvexity means that
\(\big(\partial^2 F^2/\partial v^i\partial\bar v^j\big)_{i,j}\)
is positive definite at every nonzero \(v\) \cite{AbatePatrizio}.
Strong convexity means that the real fiber Hessian of
\(\tfrac12 F^2\) is positive definite there. Both derivatives are
taken at a fixed base point. A Hermitian norm has
\(F(x,v)^2=\sum h_{i\bar j}(x)v^i\bar v^j\) for a positive
Hermitian matrix \((h_{i\bar j})\). We first give a translation-invariant example
and then determine which deformations of the norm preserve its
distance from a prescribed point.

\begin{exa}\label{ex:minkowski}
For \(n\geq2\) and \(\eps>0\), put
\[
 F_0(v)=\left(\|v\|_2^4+\eps\sum_{j=1}^{n}|v_j|^4\right)^{1/4},
 \qquad v\in\C^n.
\]
The triangle inequality follows by taking the \(\ell^4\)-norm of
\((\|v\|_2,\eps^{1/4}\|v\|_4)\). As \(\eps\) tends to zero,
\(F_0^2\) tends to \(\|\cdot\|_2^2\) in \(C^2\) on a compact annulus
containing the Euclidean unit sphere. Thus for all sufficiently small
\(\eps>0\), the real Hessian of \(F_0^2\) is positive definite off
the origin, and so is its complex Hessian. The two sides of the
parallelogram identity at \(e_1,e_2\) are \(2\sqrt{4+2\eps}\) and
\(4\sqrt{1+\eps}\), respectively. In particular, the metric is
non-Hermitian for every such \(\eps\).
\end{exa}

The distance from a prescribed point may persist under a change of
the metric in directions transverse to the radial segments.

\begin{prop}\label{prop:radial}
Let \(F_0\) be as in Example~\ref{ex:minkowski}, with \(\eps>0\)
sufficiently small, and let \(\chi\geq0\) be a nonzero smooth function of
compact support on \(\C^n\). Then
\begin{equation}\label{eq:radial-metric}
 F(z;v)^2=F_0(v)^2+\chi(z)
 \bigl(\|z\|_2^2\|v\|_2^2-|\langle z,v\rangle|^2\bigr)
\end{equation}
defines a complete, strongly convex complex Finsler metric, and
\(d_F(0,z)=F_0(z)\) for every \(z\in\C^n\).
\end{prop}

\begin{proof}
For each \(z\), the second summand in \eqref{eq:radial-metric} is a
positive semidefinite Hermitian form in \(v\). The square root of the
right-hand side is the \(\ell^2\)-sum of a norm and a seminorm, and
the real Hessian remains positive definite away from \(v=0\).
Compactness of the support of \(\chi\) gives \(F_0\leq F\leq C F_0\)
for some constant \(C\), which proves completeness. Every path from
\(0\) to \(z\) has \(F\)-length at least \(F_0(z)\). On the segment
\(t\mapsto tz\) the additional summand vanishes, giving equality.
\end{proof}

For the metric \eqref{eq:radial-metric}, the exhaustion \(G(z)=d_F(0,z)^2\)
therefore gives exactly the currents and boundary measures used in
Theorems~\ref{thm:first} and~\ref{thm:main}, and in
Corollary~\ref{cor:defect}. Theorem~\ref{thm:scalar} applies at the origin as well.
Corollary~\ref{cor:five} concerns equality of meromorphic functions
and is independent of this choice. Replacing \(z\) by \(z-b\) in the
construction gives the same distance identity about any prescribed
point \(b\).

\begin{exa}\label{ex:degenerate}
For $m\ge2$ take $F_0(v)=(\sum_{j=1}^m|v_j|^4)^{1/4}$. Its square is smooth off zero. At $v=e_1$, its restriction to $e_1+t e_2$ is $(1+|t|^4)^{1/2}$. The Levi form of $F_0^2$ therefore vanishes in direction $e_2$. Theorems~\ref{thm:first} and~\ref{thm:main} apply to these balls. The same argument with exponent $3$ gives a norm whose square is $C^2$ but fails to be $C^3$ at $e_1$.
\end{exa}

Proposition~\ref{prop:radial} has a precise converse in the class of metrics that dominate a strictly convex norm. Let $F_0$ be a strictly convex norm and let $F(x;v)\ge F_0(v)$ be any continuous reversible Finsler norm on $\C^m$. Then
\[
 d_F(0,x)=F_0(x)\ \hbox{for every }x
 \quad\Longleftrightarrow\quad
 F(x;x)=F_0(x)\ \hbox{for every }x.
\]
In the reverse direction integrate along $t\mapsto tx$. In the forward direction closed distance balls are compact. Indeed $d_F\ge d_{F_0}$ and the two distances give the ordinary topology by uniform local comparison. A minimizing rectifiable path thus exists, for instance by Arzel\`a--Ascoli applied to paths parametrized by arc length in a fixed compact ball. Its $F_0$-length must equal $F_0(x)$. Strict convexity forces it to trace the segment $[0,x]$ in order, since equality holds in the triangle inequality at every intermediate point. Consequently the integral of the continuous nonnegative excess $F(tx;x)-F_0(x)$ along the segment is zero. This gives equality also at $t=1$. In particular the compact support of $\chi$ in Proposition~\ref{prop:radial} can be dropped for every smooth nonnegative $\chi$.

\subsubsection{Prescribing the distance at one center}\label{sec:fixedcenter}
Let $P$ be a complex norm on $\C^m$, smooth off zero, and fix $b\in\C^m$. Set $q(z)=P(z-b)$. Suppose $F$ is continuous on $T\C^m$ and each $F_z$ is a complex norm, in particular convex and reversible. Write
\[
 F_z^*(\xi)=\max_{F(z,v)=1}\xi(v)
\]
for the dual norm of a real covector. In smooth Finsler geometry the
eikonal equation describes the differential of the distance wherever
it is smooth \cite{BaoChernShen}. The following criterion uses only
continuity of $F$ and the prescribed smoothness of $q$ away from $b$.

\begin{prop}\label{prop:eikonal}
The length distance satisfies $d_F(b,z)=q(z)$ for all $z$ if and only if
\begin{equation}\label{eq:eikonal}
                   F_z^*(dq_z)=1\qquad(z\ne b).
\end{equation}
Either condition implies completeness.
\end{prop}
\begin{proof}
For necessity, suppose $q=d_F(b,\cdot)$. Local equivalence with the Euclidean norm gives the ordinary topology. All closed distance balls are compact since they lie in compact sublevels of $q$. The length space is therefore complete and any two points are joined by a minimizing curve, by compactness of arclength-parametrized minimizing sequences. Testing straight segments gives $dq_z(v)\le F(z,v)$. For the reverse bound take a unit-speed minimizer $\gamma$ from $b$ to $z$ of length $L>0$. Then $q(z)-q(\gamma(L-h))=h$. Uniform continuity in unit directions bounds $F_z(z-\gamma(L-h))$ by $(1+o(1))h$: indeed in a small neighborhood of $z$ the frozen norm $F_z$ is at most $1+o(1)$ times the moving norm along the terminal arc. This length comparison follows first for paths defining the distance; paths of sufficiently small length stay in the neighborhood by local norm equivalence. Taylor expansion of $q$ now gives $F_z^*(dq_z)\ge1$.

For sufficiency, \eqref{eq:eikonal} gives
$|dq_x(v)|\le F(x,v)$ away from $b$. Integrating on a path from $b$
to $z$ gives $d_F(b,z)\ge q(z)$. To obtain the opposite inequality
we construct a path on which $q$ decreases at unit speed. Fix $\varepsilon>0$ and $0<\delta<q(z)$. At each point $x$ of the compact annulus $\{\delta\le q\le q(z)\}$ choose $v_x$ with $dq_x(v_x)=F_x(v_x)=1$. The local field $v_x/dq(v_x)$ has derivative of $q$ equal to one and $F$-norm at most $1+\varepsilon$ near $x$. A smooth partition of unity and fiber convexity give a smooth field $V$ with the same properties on a neighborhood of the annulus. Follow $-V$ from $z$ to $\{q=\delta\}$. The length is at most $(1+\varepsilon)(q(z)-\delta)$. A straight segment to $b$ then costs at most $C\delta$, with $C$ independent of small $\delta$, by local equivalence of norms. Let $\delta$ and then $\varepsilon$ tend to zero. This proves equality and hence completeness by the compactness argument above.
\end{proof}

For a squared distance $G=d_F(b,\cdot)^2$ put $B(t)=\{G<t^2\}$, $\alpha=dd^cG$ and $\beta=dd^c\log G$. For a closed $(1,1)$-current $H$ for which the integrals exist, the radial characteristic and boundary mean are
\begin{equation}\label{eq:transferT}
 \mathcal T_H(r)=2\int_{r_0}^r t^{1-2m}\int_{B(t)}H\wedge\alpha^{m-1}\,dt,
 \qquad
 \langle u\rangle_t=\int_{\partial B(t)}u\,d^c\log G\wedge\beta^{m-1}.
\end{equation}

\begin{cor}\label{cor:transfer}
Under \eqref{eq:eikonal}, every main theorem or defect bound expressed by \eqref{eq:transferT} for $P$ at $b$ holds for $F$ at $b$, with precisely the same functions of the radius and the same exceptional sets.
\end{cor}
\begin{proof}
Proposition~\ref{prop:eikonal} gives equality of the functions $G=P(\cdot-b)^2$ on the entire source. It therefore gives equality of all the forms, balls and initial values in \eqref{eq:transferT}. Apply this first to $H=f^*c_1(L)$, then to the integration currents of the pullback, its reduced divisor and the ramification divisor. Boundary integrals of the divisor potentials agree as well.
\end{proof}

For a smooth norm $P$ the corollary transfers
Theorems~\ref{thm:first} and~\ref{thm:main}, including the
ramified and support-truncated estimates. In particular the hyperplane
bound on $\PP^m$ at a Euclidean center is
$\sum_j\bar\delta_f(H_j)\le m+1$ for a full-rank map and hyperplanes
in general position. A single prescribed center allows a
nontranslation-invariant metric. If $d_F(b,z)=|z-b|$ for every
pair, taking the metric derivative along straight segments at every
point gives $F(z,v)=|v|$.

\begin{rem}
An intrinsic reduction is available on an abstract source $M^m$. Suppose $G=d_F(b,\cdot)^2$ is a smooth strictly plurisubharmonic proper exhaustion, including at $b$, that $\sup G=\infty$, and that $\log G$ is plurisubharmonic and $(dd^c\log G)^m=0$ off $b$. Stoll's characterization gives a biholomorphism $\Phi:\C^m\to M$ with $G\circ\Phi=|z|^2$ \cite[p.~87]{StollRigidity}. Pulling \eqref{eq:transferT} back by $\Phi$ gives the Euclidean estimates at $b$. Smoothness at the center is significant here. The square of a non-Hermitian Minkowski norm cannot be twice differentiable at zero, since its quadratic Taylor term would recover the entire square by homogeneity.
\end{rem}

\begin{exa}\label{ex:nonhermitian}
Suppose $m\ge2$, and take $b=0$. Let $\chi\ge0$ be smooth, compactly supported and positive at $e_1=(1,0,\ldots,0)$. Set
\[
 F_\varepsilon(z,v)^2=|v|^2+\varepsilon\chi(z)
       \big(|z|^2|v|^2-|\langle z,v\rangle|^2\big)\frac{|v_1|^2}{|v|^2}
       \qquad (v\ne0).
\]
For all sufficiently small $\varepsilon>0$ this is a complex Finsler norm smooth off the zero section. On the unit sphere in the fiber the real fiber Hessian of the perturbation is bounded uniformly in $z$ by compact support. Hence the real fiber Hessian of $F_\varepsilon^2$ is positive definite, which also implies strong pseudoconvexity. It is uniformly equivalent to the Euclidean norm and is complete. At $z=e_1$ the extra term on the first two coordinate directions is a positive constant times $|v_1v_2|^2/(|v_1|^2+|v_2|^2)$. Its values on $e_1,e_2,e_1+e_2,e_1-e_2$ violate the parallelogram identity. Thus $F_\varepsilon$ is non-Hermitian there and is Euclidean outside a compact set. The fiber norm type varies with $z$, so the metric is not locally Minkowski throughout.

The length of any path from zero to $z$ is at least $|z|$ by Cauchy--Schwarz. Along the straight segment the perturbation vanishes identically. Consequently $d_{F_\varepsilon}(0,z)=|z|$, and Corollary~\ref{cor:transfer} applies. Proposition~\ref{prop:radial} gives a related example preserving a prescribed non-Hermitian norm at the center.
\end{exa}

\begin{thm}\label{thm:ballfailure}
For every $m\ge1$ the complete complex hyperbolic ball admits a full-rank holomorphic map to $\PP^m$ for which the distance characteristic \eqref{eq:transferT} tends to infinity and arbitrarily many hyperplanes in general position have defect one. Thus completeness alone admits no finite universal hyperplane defect bound for this characteristic.
\end{thm}
\begin{proof}[Proof of Theorem~\ref{thm:ballfailure}]
On the unit ball take the infinitesimal Kobayashi metric in the
normalization $F(0,v)=|v|$ \cite{KobayashiHyperbolic}. Its formula is
\[
 F(z,v)^2=\frac{(1-|z|^2)|v|^2+|\langle v,z\rangle|^2}{(1-|z|^2)^2}.
\]
Decomposition into the radial complex line and its orthogonal complement shows $F\ge |d|z||/(1-|z|^2)$, with equality on radial segments. Thus $d_F(0,z)=\operatorname{arctanh}|z|$ and the metric is complete. Take $f(z)=[1:z_1:\cdots:z_m]$. With $x=|z|^2$ put $u(x)=\log(1+x)$ and $G(x)=(\operatorname{arctanh}\sqrt x)^2$. Then $f^*\omega_{\rm FS}=dd^cu$, and $dd^cG>0$ by the power series of $G$. For $x=\tanh^2 t$, Stokes' theorem gives
\[
 \int_{B(t)}dd^cu\wedge(dd^cG)^{m-1}
      = x u'(x)\big(xG'(x)\big)^{m-1}.
\]
Indeed, on $|z|^2=x$, $d^cu=xu'(x)d^c\log|z|^2$ and the tangential restriction of $dd^cG$ is $xG'(x)dd^c\log|z|^2$. The integral of $d^c\log|z|^2\wedge(dd^c\log|z|^2)^{m-1}$ on this sphere is one. Now $xu'(x)\to1/2$ and
\[
               xG'(x)=\frac{t\sqrt{x}}{1-x}\sim\frac{t}{4}e^{2t}.
\]
By the definition of the characteristic, the boundary mass just
computed is multiplied by $2t^{1-2m}$ when we differentiate with
respect to $t$. For $m=1$ the derivative of $T_{f,\mathcal O(1)}(t)$ is asymptotic to $1/t$. For $m\ge2$ it is asymptotic to a positive constant times $t^{-m}e^{2(m-1)t}$. Hence the characteristic tends to infinity in every dimension.

Hyperplanes $cZ_0+\sum_j a_jZ_j=0$ with $|c|>(\sum_j|a_j|^2)^{1/2}$ miss the entire image. Their parameters form a nonempty open subset of the dual projective space, so arbitrarily many may be chosen in general position there. Each counting function is identically zero. In particular, for $q\ge m+2$ the truncated second main estimate $(q-m-1)T_{f,\mathcal O(1)}\le\sum_j\overline N_f(H_j)+o(T_{f,\mathcal O(1)})$ fails along every sequence tending to infinity. We use the Fubini--Study representative for each hyperplane class throughout this computation.
\end{proof}

\section{The second main theorem and defect relations}\label{sec:second-group}
We first retain the multiplicities of the pulled-back divisor and the
Jacobian. Truncation then gives the inequalities used to estimate the
individual defects. At the end of the section we compare the error
on norm balls with the curvature term for a parabolic exhaustion.

\subsection{Ramification and truncation on smooth norm balls}\label{sec:smt}

For Euclidean balls and an equidimensional holomorphic map of maximal
rank, the logarithmic tautological inequality of
Gasbarri--Pacienza--Rousseau \cite{GasbarriPacienzaRousseau}
gives a bound for \(T_{f,K_V(D)}\) with the count truncated at one.
In a chart with \(D=\{w_1\cdots w_k=0\}\), the logarithmic
cotangent bundle \(\Omega^1_V(\log D)\) has local frame
\(dw_1/w_1,\ldots,dw_k/w_k,dw_{k+1},\ldots,dw_n\).
Its determinant is \(K_V(D)\). We seek both this estimate and a
full-count estimate which retains the ramification term when the balls
are those of a smooth complex norm.

Suppose now that $f:\C^m\dashrightarrow V^n$ has generic rank $n$, where $m\ge n\ge1$. On the holomorphic locus let $R_f$ denote the common divisorial part of the maximal minors of $df$. At a prime divisor its coefficient is the minimum of their vanishing orders. A change of coordinates preserves the ideal generated by these minors. Taking closures defines $R_f$ on $\C^m$, and $N_{R_f}=\T_{[R_f]}$. This gives the usual ramification divisor if $m=n$. For an effective divisor $D$ we write $K_V(D)=K_V\otimes\cO(D)$.

\begin{thm}[Second main theorem]\label{thm:main}
Let $V$ be smooth and projective, let $A$ be any ample line bundle, and let $D$ be a reduced divisor with simple normal crossings, possibly empty. For each mapping of generic rank $n$ as above and each center $b$, there is a set of radii of finite Lebesgue measure outside which
\begin{align}
 T_{f,K_V(D)}(r)+N_{R_f}(r)&\le N_f(r,D)
                     +O(\log(2+T_{f,A}(r))),\label{eq:smt}\\
 T_{f,K_V(D)}(r)&\le\overline N_f(r,D)
                     +O(\log(2+T_{f,A}(r))).\label{eq:smtred}
\end{align}
The components of $D$ may have different divisor classes.
\end{thm}

Two estimates are needed for the proof. The first supplies a lower
bound for the ample characteristic. The second uses this lower bound
to absorb the radius term in the boundary mean of a Jacobian minor.

\begin{lem}\label{lem:growth}
For a closed positive $(1,1)$-current $H$ on $\C^m$, the function
\[
 Q_H(t)=t^{2-2m}\int_{B(t)}H\wedge\alpha^{m-1}
\]
is nondecreasing. If $A$ is an ample bundle with positive curvature on $V$ and $f:\C^m\dashrightarrow V^n$ has generic rank $n\ge1$, then $T_A(r)\ge c\log r-O(1)$ for some $c>0$.
\end{lem}
\begin{proof}[Proof of Lemma~\ref{lem:growth}]
For $m=1$ monotonicity follows from inclusion of the balls. If $m\ge2$ and $H$ is smooth, Stokes' formula applied first to $H\wedge\dc G\wedge\alpha^{m-2}$ gives
\[
 Q_H(t)=\int_{S(t)} H\wedge\dc\log G\wedge\beta^{m-2}.
\]
The inner boundary at $b$ tends to zero. Applying Stokes' formula on the annulus for $0<s<t$ now gives $Q_H(t)-Q_H(s)=\int_{B(t)\setminus\overline{B(s)}}H\wedge\beta^{m-1}\ge0$. For a positive current, regularize on a larger ball. The masses converge at radii whose boundaries have zero trace mass, by the center estimate above and continuity of the coefficients off $b$. The open balls give left-continuity of $Q_H$, so the monotonicity holds at every radius. Finally, the cone where $\alpha$ is positive definite meets the dense open set where $f$ is holomorphic of rank $n$. Near such a point, $H=f^*c_1(A)$ has positive trace relative to $\alpha$. Thus $Q_H(s)>0$ for some $s\ge r_0$. Integrating $2Q_H(t)/t$ from $s$ to $r$ proves the growth bound.
\end{proof}

\begin{lem}\label{lem:boundary}
Let $f:\C^m\dashrightarrow V^n$ have generic rank $n$, where $1\le n\le m$. On a dense Zariski open subset of $V$ let $\Psi$ be a positive volume form and $\Gamma$ a positive $(1,1)$-form satisfying $\Gamma^n\ge c\Psi$ for some $c>0$. Suppose $f^*\Gamma$ there extends to a closed positive current $H$ on the source with $\T_H\le C(1+T_A)$, where $A$ is ample. Restrict $f^*\Psi$ to any fixed Euclidean orthonormal complex $n$-frame and denote its density relative to the unit volume of that frame by $\xi$. If $\log\xi$ is locally integrable, then outside a set of radii of finite Lebesgue measure,
\[
 \av{\log\xi}_r\le O\bigl(\log(2+T_A(r))\bigr).
\]
The same conclusion holds for a finite sum of such densities whose logarithm is locally integrable.
\end{lem}
\begin{proof}[Proof of Lemma~\ref{lem:boundary}]
Fix a constant Euclidean volume $dV_0$ and write $w=\alpha^m/dV_0$. Set $k=2m-1$. At a regular point put $P=f^*\Gamma$ and let $\omega_0$ denote the fixed Euclidean form. For $0<\tau\le1$, put $a_\tau=\alpha+\tau\omega_0$. The elementary matrix inequality $P\le(\operatorname{tr}_{a_\tau}P)\,a_\tau$ and the determinant inequality on the given $n$-frame show that
\[
 \xi^{1/n}\le C\,\operatorname{tr}_{a_\tau}P .
\]
Indeed, the determinant of $P$ on the frame dominates a constant times $\xi$, and the determinant of $a_\tau$ there is uniformly bounded above. Multiplying by $a_\tau^m$ and using $(\operatorname{tr}_{a_\tau}P)a_\tau^m=mP\wedge a_\tau^{m-1}$, we can let $\tau\downarrow0$ to obtain
\begin{equation}\label{eq:weighted-minor}
 \xi^{1/n}w\,dV_0\le C P\wedge\alpha^{m-1}.
\end{equation}
The estimate holds almost everywhere and its right side is dominated as a measure by $C H\wedge\alpha^{m-1}$ on the whole ball. For finitely many densities use $(\sum_i\xi_i)^{1/n}\le\sum_i\xi_i^{1/n}$.

Define
\[
 M(t)=\int_{B(t)}\xi^{1/n}w\,dV_0,
 \qquad U(r)=\int_{r_0}^r t^{-k}M(t)\,dt .
\]
Then $U\le C\T_H$ by \eqref{eq:weighted-minor}. By \eqref{eq:weighted-polar}, $M$ is locally absolutely continuous and $M'(r)=2mr^k\av{\xi^{1/n}}_r$ almost everywhere. The concavity of the logarithm gives
\[
 \av{\log\xi}_r\le n\log\bigl((2m)^{-1}r^{-k}M'(r)\bigr).
\]
For a nonnegative nondecreasing locally absolutely continuous function $J$, let $h(x)=(e+x)\log^2(e+x)$. Outside a set of length at most $\int_0^\infty dx/h(x)=1$, one has $J'\le h(J)$, by integration of $J'/h(J)$. Apply this to $M$ and $U$. Since $M=r^k U'$ and $h(x)\le(e+x)^3$, for $r\ge\max(1,r_0)$ outside the union of the two exceptional sets we have
\[
 \begin{split}
 r^{-k}M'(r)&\le r^{-k}(e+M(r))\log^2(e+M(r))\\
 &\le C(e+U(r))^3\bigl(1+\log r+\log(e+U(r))\bigr)^2 .
 \end{split}
\]
Taking logarithms gives an upper bound $O(\log(e+U(r))+\log\log(e^e+r))$ for the boundary mean. Since $U\le C(1+T_A)$, Lemma~\ref{lem:growth} absorbs the second term into $O(\log(2+T_A))$. The argument holds at every prescribed center $b$, including points on the ramification or indeterminacy locus, with $r_0>0$ chosen at an integrable radius.
\end{proof}

\begin{proof}[Proof of Theorem~\ref{thm:main}]
Set \(U=K_V\otimes\cO(D)\). We first establish the full-count
estimate when \(U\) is positive, keeping \(D\) fixed. We shall then
remove this assumption by adding a very ample divisor and apply the
local Jacobian estimate to obtain truncation.

Assume that \(U\) is positive.
Write \(D=D^{(1)}+\cdots+D^{(p)}\) as a sum of prime divisors.
Choose defining sections \(s_i\) and smooth metrics, scaling the sections as in the construction below so that
\(\|s_i\|^2<e^{-1}\) on \(V\).
The construction of Carlson and Griffiths
\cite[Proposition~2.1 and formulas~(2.4)--(2.5)]{CG} gives a smooth positive
volume form \(\Omega\) on \(V\) for which
\[
 \Psi=\frac{\Omega}
 {\prod_{i=1}^{p}\|s_i\|^2(-\log\|s_i\|^2)^2}
 \quad\text{on }V\setminus D.
\]
In target coordinates \(w=(w_1,\ldots,w_n)\), write
\(\Psi=\psi\,dV_w\) and set \(\Gamma=\ddc\log\psi\). Then
\(\Gamma>0\) and \(\Gamma^n\ge c\Psi\) for some \(c>0\).
For the metric on \(U\) induced by \(\Omega\) and the chosen divisor
metrics, its curvature \(\theta_U\) satisfies
\begin{equation}\label{eq:general-cusp}
 \Gamma=\theta_U-\ddc B,\qquad
 B=2\sum_{i=1}^p\log(-\log\|s_i\|^2)
 \qquad\text{on }V\setminus D .
\end{equation}

Since \(f\) has generic rank \(n\), we may fix \(n\) distinct constant
coordinate fields \(X_1,\ldots,X_n\) on \(\C^m\) for which
\(J_X=(\bigwedge^n df)(X_1\wedge\cdots\wedge X_n)\) is nonzero somewhere
on the holomorphic locus of \(f\). Write \(j_X\) for its coefficient in
the frame \(\partial_{w_1}\wedge\cdots\wedge\partial_{w_n}\).
The function
\[
                 \xi=(\psi\circ f)|j_X|^2
\]
is independent of the target coordinates, since the two determinants
in a change of coordinates cancel. Denote by \(R_X\) the closure in
\(\C^m\) of the zero divisor of \(J_X\) on the holomorphic locus.

We establish the current identity used to integrate \(\log\xi\).
Take a proper modification \(\pi:Z\to\C^m\) of the graph such that
\(Z\) is smooth, \(g=f\circ\pi\) is holomorphic and the support of
\(g^*D\) has simple normal crossings \cite{Resolve}. On \(Z\) put
\[
                 \widetilde S=g^*\theta_U-\ddc(B\circ g).
\]
Near the support of \(g^*D\) a local equation of \(g^*D^{(i)}\) is a
unit times a monomial \(\prod z_\ell^{a_\ell}\).
The corresponding potential \(-\log(-\log\|s_i\circ g\|^2)\) is
locally integrable and locally the sum of a plurisubharmonic function
and a smooth function. Indeed, away from the divisor its complex Hessian
is bounded below by a smooth form, since \(-\log\|s_i\circ g\|^2>1\).
The potential is locally bounded above and thus extends across the divisor
after addition of a smooth strictly plurisubharmonic function.
Its growth at a generic point of each component is of order
\(\log(-\log|z_\ell|)\), so its divisorial Lelong numbers are zero.
Equivalently, differentiating the monomial expression gives locally
integrable coefficients, with the singular diagonal terms bounded by
\(C/(|z_\ell|^2(\log|z_\ell|)^2)\).
It follows that \(\widetilde S\) is the closed positive extension of
\(g^*\Gamma\) having no mass on \(g^*D\). In fact, locally a potential
of \(\widetilde S\) is plurisubharmonic off the divisor and bounded above,
and its extended Hessian has no divisorial part there.

The lifts of the \(X_i\) by \((d\pi)^{-1}\) are meromorphic vector fields.
Their image under \(\bigwedge^n dg\) defines a meromorphic section
\(\widetilde J_X\) of \(g^*(\bigwedge^n TV)\). It agrees with \(J_X\)
over the locus where \(\pi\) is an isomorphism. The logarithm of the
pulled-back density is locally a sum of the logarithm of the squared
absolute value of a meromorphic coefficient, logarithms of divisor
equations, the cusp potentials above and a smooth function. In particular
it belongs to \(L^1_{\mathrm{loc}}(Z)\). Poincar\'e--Lelong gives
\[
 \ddc\log\widetilde\xi
    =[\operatorname{div}\widetilde J_X]-[g^*D]+\widetilde S .
\]
Here \(\widetilde\xi\) agrees with \(\xi\circ\pi\) off the exceptional
locus. Put \(S=\pi_*\widetilde S\). The pushforward of
\(\log\widetilde\xi\) is represented by a locally integrable function:
on the inverse image of a compact set the pullback of a smooth test
volume is smooth and bounded in finitely many coordinate charts.
Any exceptional divisor of \(\pi\) maps into a set of codimension at
least two, hence its integration current has zero pushforward in
bidegree \((1,1)\). We obtain on \(\C^m\)
\begin{equation}\label{eq:general-current}
       \ddc\log\xi=[R_X]-[f^*D]+S,\qquad
       f^*\theta_U-S=\ddc\bigl(\pi_*(B\circ g)\bigr).
\end{equation}
In the second identity \(f^*\theta_U=\pi_*g^*\theta_U\).
These identities hold across the indeterminacy set. Any singularity
of the pullback current at a base point is included in its characteristic.
Both sides involving a scalar potential admit local potentials that are
differences of plurisubharmonic functions, since their Hessians are
differences of closed positive currents.

We next pass from the current identity to counting functions. Fix the
center \(b\) and apply the radial Jensen formula to
\eqref{eq:general-current}, taking an admissible initial radius \(r_0>0\).
This gives
\begin{align}
 \T_S(r)+N_{R_X}(r)&=N_f(r,D)+\av{\log\xi}_r+O(1),
                  \label{eq:general-ram}\\
 T_{f,U}(r)-\T_S(r)&=\av{B\circ f}_r+O(1).
                  \label{eq:general-compare}
\end{align}
Let \(A\) be the ample reference bundle in the statement. The first
main theorem and the curvature comparison
\(c_1(\cO(D^{(i)}))\le C_i c_1(A)\) for the chosen smooth metrics give
\[
 1\le \av{-\log\|s_i\circ f\|^2}_r
 \le T_{f,\cO(D^{(i)})}(r)+O(1)\le C_i T_{f,A}(r)+O(1).
\]
Concavity of the logarithm therefore bounds the right side of
\eqref{eq:general-compare} by \(O(\log(2+T_{f,A}(r)))\) in absolute
value. In particular, \(0\le\T_S(r)\le C(1+T_{f,A}(r))\).

On the holomorphic locus away from \(f^*D\), evaluation of
\(\Gamma^n\ge c\Psi\) on the chosen coordinate fields bounds \(\xi\) by
a constant times the determinant of the corresponding principal minor of
\(f^*\Gamma\). With \(w\,dV_0=\alpha^m\), the estimate
\eqref{eq:weighted-minor} is precisely
\[
          \xi^{1/n}w\,dV_0\le C S\wedge\alpha^{m-1}.
\]
Lemma~\ref{lem:boundary} now gives
\(\av{\log\xi}_r\le O(\log(2+T_{f,A}(r)))\) outside a set of finite
linear measure.
Combining this estimate with
\eqref{eq:general-ram} and \eqref{eq:general-compare} proves
\begin{equation}\label{eq:general-positive}
 T_{f,U}(r)+N_{R_X}(r)
 \le N_f(r,D)+O(\log(2+T_{f,A}(r)))
\end{equation}
at these radii. At every source prime divisor the order of \(R_f\) is
the minimum of the orders of all \(n\)-row minors, so \(R_f\le R_X\).

For a general reduced simple normal crossing divisor \(D\), choose a
general member \(E\) of a sufficiently high very ample multiple of \(A\).
It is smooth and meets every stratum of \(D\) transversally. In
particular \(D+E\) is reduced with simple normal crossings.
We can choose the multiple so that \(U\otimes\cO(E)\) is positive.
Applying \eqref{eq:general-positive} to \(D+E\) and using
\(R_f\le R_X\), we get
\[
 T_{f,U}+N_{R_f}
 \le N_f(D)+\bigl(N_f(E)-T_{f,\cO(E)}\bigr)
                  +O\bigl(\log(2+T_{f,A})\bigr).
\]
Here we used \(T_{f,U(E)}=T_{f,U}+T_{f,\cO(E)}+O(1)\).
The first main theorem bounds the term in parentheses from above by
a constant. This proves \eqref{eq:smt} for the original divisor \(D\).

It remains to truncate the counting function. At a generic smooth point
of a prime component of \(f^*D\), outside the indeterminacy set, let \(t=0\)
be its local equation. In normal crossing coordinates write
\(w_i\circ f=t^{e_i}u_i\) for the target components through its image,
with \(e_i\ge1\) and \(u_i\) units at the generic point.
In the differential
\[
 d(w_i\circ f)=t^{e_i}du_i+e_i t^{e_i-1}u_i\,dt,
\]
the only term that loses a power of \(t\) contains \(dt\). As
\(dt\wedge dt=0\), at most one such term can contribute to the wedge
of the target coordinate differentials. Hence every maximal minor
vanishes to order at least
\(\sum_i e_i-1\) along that component. Consequently
\(R_f\ge f^*D-(f^*D)_{\mathrm{red}}\), and the ramified inequality
implies the truncated one.
\end{proof}

\subsubsection{Log canonical and rational boundaries}\label{sec:lc}

Let \(V\) be smooth and projective, let \(D\) be a reduced effective
divisor, and choose a projective log resolution \(p:Y\to V\) which is
an isomorphism over \(V\setminus D\) \cite{Resolve}. Put
\[
 B=(p^*D)_{\mathrm{red}},\qquad R_p=\operatorname{div}(\det dp),
 \qquad G=R_p+B-p^*D.
\]
Then \(B\) has simple normal crossings and
\(K_Y(B)=p^*K_V(D)\otimes\cO(G)\). The pair \((V,D)\) is
\emph{log canonical} precisely when \(G\ge0\) on a log resolution.
Indeed, for an exceptional prime over \(D\), its coefficient in \(G\)
is one plus its discrepancy, and the coefficients of the strict
transforms of the components of \(D\) are zero. More explicitly, a
log resolution has smooth source and the union of the exceptional
divisor and the strict transforms of the given components has simple
normal crossings. For a rational boundary \(\Delta=\sum_i c_iD_i\)
and a prime divisor \(E\) on this resolution, put
\[
 a(E;V,\Delta)=\operatorname{ord}_E(R_p)
                       -\operatorname{ord}_E(p^*\Delta).
\]
Here \(\operatorname{ord}_E\) takes the coefficient of \(E\).
The number \(1+a(E;V,\Delta)\) is the log discrepancy. The pair is
log canonical if these numbers are nonnegative on a log resolution,
including on the strict transforms. For an effective divisor \(D\),
its log canonical threshold is
\(\sup\{c\ge0:(V,cD)\text{ is log canonical}\}\).

\begin{prop}\label{prop:lc}
Let \(f:\C^m\dashrightarrow V^n\) be meromorphic of generic rank
\(n\), where \(m\ge n\), and let \(A\) be an ample line bundle on
\(V\). If \((V,D)\) is log canonical, then for any center of the
Finsler balls of Theorem~\ref{thm:main},
\begin{align*}
 T_{f,K_V(D)}(r)+N_{R_f}(r)
   &\le N_f(r,D)+O(\log(2+T_{f,A}(r))),\\
 T_{f,K_V(D)}(r)
   &\le \overline N_f(r,D)+O(\log(2+T_{f,A}(r)))
\end{align*}
outside a set of finite linear measure.
\end{prop}

\begin{proof}[Proof of Proposition~\ref{prop:lc}]
The generic rank assumption gives a meromorphic lift
\(\widetilde f=p^{-1}\circ f:\C^m\dashrightarrow Y\) of generic
rank \(n\). Fix a very ample line bundle \(H\) on \(Y\).
For sufficiently large \(k\), the line bundle \(p^*A^k\otimes H^{-1}\)
has a nonzero section. Indeed, \(p_*H^{-1}\) is a coherent sheaf of
rank one, and \(p_*H^{-1}\otimes A^k\) is generated by global sections
for \(k\) large. The assertion follows by the projection formula.
The image of \(\widetilde f\) contains a nonempty open set, so the
first main theorem applies to the zero divisor of this section and gives
\[
                   T_{\widetilde f,H}(r)\le kT_{f,A}(r)+O(1).
\]
Here and below \(T_{\widetilde f,p^*L}=T_{f,L}+O(1)\). One may use a
common resolution of the source graphs and the pulled-back metric to
see the equality of the corresponding curvature currents.

Away from the two indeterminacy sets the chain rule for exterior powers
gives \(\bigwedge^n df=(\det dp\circ\widetilde f)
\bigwedge^n d\widetilde f\) in local frames. Taking the minimum of the
orders of the maximal minors at each source prime yields
\[
 R_f=R_{\widetilde f}+\widetilde f^*R_p,\qquad
 f^*D=\widetilde f^*(p^*D),\qquad
 (f^*D)_{\mathrm{red}}=(\widetilde f^*B)_{\mathrm{red}} .
\]
These are identities of divisors on \(\C^m\), since the two
indeterminacy sets have codimension at least two.

Apply the ramified inequality of Theorem~\ref{thm:main} to
\((Y,B,\widetilde f)\). Using the bundle and divisor identities gives,
with \(\mathcal E(r)=O(\log(2+T_{f,A}(r)))\) at the admissible radii,
\[
 T_{f,K_V(D)}(r)+N_{R_f}(r)
 \le N_f(r,D)+N_{\widetilde f}(r,G)
                   -T_{\widetilde f,\cO(G)}(r)+\mathcal E(r).
\]
Since \(G\) is effective and the image of \(\widetilde f\) is not
contained in its support, the first main theorem bounds the difference
of the two \(G\)-terms above by \(O(1)\). For the truncated estimate,
apply the truncated inequality on \(Y\). Its right side is
\(\overline N_f(r,D)+\mathcal E(r)\). On its left,
\(T_{\widetilde f,K_Y(B)}=T_{f,K_V(D)}+T_{\widetilde f,\cO(G)}+O(1)\).
The same first main theorem gives \(T_{\widetilde f,\cO(G)}\ge-O(1)\).
This proves the second assertion.
\end{proof}

\begin{exa}
In \(\PP^3\) let \(Q_1\) be the quadric cone \(x_0x_1=x_2^2\), with
vertex \(v=[0:0:0:1]\). Blow up \(v\), with exceptional divisor \(E\).
The strict transform \(Q'_1\) is smooth and meets \(E\simeq\PP^2\)
transversally along a smooth conic. Here
\[
       R_p=2E,\qquad p^*Q_1=Q'_1+2E,\qquad G=E .
\]
For \(q\ge3\), choose further general smooth quadrics
\(Q_2,\ldots,Q_q\) avoiding \(v\), so that their union with \(Q_1\)
has simple normal crossings away from \(v\). The same blowup resolves
\(D=\sum_{j=1}^q Q_j\) and again gives \(G=E\). Since
\(K_{\PP^3}(D)=\cO(2q-4)\), Proposition~\ref{prop:lc} gives
\[
 (2q-4)T_{f,\cO(1)}(r)\le
 \overline N_f(r,D)+O(\log(2+T_{f,\cO(1)}(r)))
\]
for every generic-rank-three meromorphic \(f:\C^m\dashrightarrow\PP^3\),
\(m\ge3\), outside a set of finite linear measure.
\end{exa}

\begin{cor}\label{cor:fractional}
Keep \(V,f,A\) as in Proposition~\ref{prop:lc}. Let
\(\Delta=\sum_i c_iD_i\) be an effective rational divisor with distinct
prime components, \(0<c_i\le1\), and suppose that \((V,\Delta)\) is
log canonical. Put \(D=\operatorname{Supp}\Delta\), with its reduced
structure, and \(N_f(r,\Delta)=\sum_i c_iN_f(r,D_i)\). Then, outside a
set of finite linear measure,
\begin{align*}
 T_{f,K_V+\Delta}(r)+N_{R_f}(r)
   &\le N_f(r,\Delta)+O(\log(2+T_{f,A}(r))),\\
 T_{f,K_V+\Delta}(r)
   &\le \overline N_f(r,D)+O(\log(2+T_{f,A}(r))).
\end{align*}
The characteristic of a rational divisor is defined by clearing its
denominators and dividing by the same integer.
\end{cor}

\begin{proof}[Proof of Corollary~\ref{cor:fractional}]
Resolve \(D\) by \(p:Y\to V\) as in Proposition~\ref{prop:lc} and put
\(B=(p^*D)_{\mathrm{red}}\). Log canonicity gives
\[
 P_\Delta=R_p+B-p^*\Delta\ge0,\qquad
 K_Y+B=p^*(K_V+\Delta)+P_\Delta .
\]
The coefficients of \(P_\Delta\) on the strict transforms are \(1-c_i\);
its exceptional coefficients are one plus the discrepancies. Apply
Theorem~\ref{thm:main} to \(B\) and the lift \(\widetilde f\).
In the ramified inequality, adding \(N_{\widetilde f}(r,R_p)\) and
subtracting \(T_{\widetilde f,P_\Delta}(r)\) produces \(N_f(r,\Delta)\)
on the right together with
\(N_{\widetilde f}(r,P_\Delta)-T_{\widetilde f,P_\Delta}(r)\).
This difference is bounded above by the first main theorem applied to
an effective integral multiple of \(P_\Delta\). The same argument gives
\(T_{\widetilde f,P_\Delta}(r)\ge-O(1)\). The reduced pullback of \(B\)
has the same support in codimension one as \(f^*D\), which proves the
truncated estimate. The comparison of the two reference characteristics
is the one in Proposition~\ref{prop:lc}.
\end{proof}

In fact one can truncate the rational divisor $f^*\Delta$ coefficient by coefficient at one. The normal crossing estimate on $Y$ and the chain rule give
\[
  R_f\ge \widetilde f^*(B+R_p)-(f^*D)_{\red}
       =f^*\Delta+\widetilde f^*P_\Delta-(f^*D)_{\red}.
\]
Thus $f^*\Delta-R_f$ is bounded by both $f^*\Delta$ and $(f^*D)_{\red}$. At a source prime $Z$, write $m_Z=\operatorname{ord}_Z(f^*\Delta)$. The ramified estimate thus assigns the weight $\min(1,m_Z)$ to $Z$.

For an arbitrary reduced divisor \(D\) on \(V\), any positive rational
\(\lambda\le\operatorname{lct}(V;D)\) gives the preceding estimates for
\(\Delta=\lambda D\). Here the log canonical threshold is the largest
coefficient for which the pair remains log canonical. Its positivity follows
from the discrepancy calculation on a log resolution.

For example, let \(C\subset\PP^2\) be a cuspidal cubic and let
\(H_1,\ldots,H_q\) be general lines avoiding its cusp, with \(q\ge1\).
Over the cusp \(y^2=x^3\), three successive point blowups give the pairs
\((\operatorname{ord}_E p^*C,\operatorname{ord}_E R_p)=(2,1),(3,2),(6,4)\).
The last center lies on the two exceptional curves and the strict
transform of \(C\). Thus the largest allowed cusp coefficient is
\(\min\{1,2/2,3/3,5/6\}=5/6\). With
\(\Delta=\tfrac56 C+\sum_jH_j\), the characteristic on the left is
\((q-\tfrac12)T_{f,\cO(1)}+O(1)\). The cubic carries weight \(5/6\)
in the ramified counting function, whereas the truncated estimate counts
the reduced preimage of \(C\cup\bigcup_j H_j\) once. Giving the cubic
weight one makes the coefficient of \(P_\Delta\) on the final exceptional
curve equal to \(-1\), so this argument supplies no such unweighted bound.

\subsubsection{Discrepancies and the image of the map}\label{sec:target-range}

Let \(N^1(V)_{\mathbb R}\) be the space of real divisor
classes modulo numerical equivalence. Two classes are numerically
equivalent if they have the same intersection with every irreducible
curve. A class is \emph{pseudoeffective} if it lies in the closure of
the cone generated by effective divisors. It is \emph{big} if it lies
in the interior of that cone's closure, and \emph{nef} if it has
nonnegative intersection with every irreducible curve. In this
space \([D]\) denotes the numerical class of \(D\). Inside a radial
integral the same brackets denote its integration current.

Hereafter $V$ is smooth and projective and $A$ is ample. Write $T_{f,\gamma}$ for the characteristic of a smooth closed real $(1,1)$-form representing a real numerical divisor class $\gamma$. Such representatives are unique up to $\ddc$ of a bounded smooth potential on $V$, so this notation is well defined up to $O(1)$.
\begin{lem}\label{lem:psef-endpoint}
If $f:\C^m\dashrightarrow V$ has generic rank $\dim V$ and $\gamma$ is pseudoeffective, then $T_{f,\gamma}(r)\ge -O_\gamma(1)$. This holds for every norm of Proposition~\ref{prop:every-norm}.
\end{lem}
\begin{proof}[Proof of Lemma~\ref{lem:psef-endpoint}]
Let $\theta$ represent $\gamma$. There is a positive current $P=\theta+\ddc\varphi$ in this class. Indeed, take effective real divisor classes tending to $\gamma$. The masses of their integration currents against a fixed K\"ahler form are bounded by cohomology. A weak limit has the required class, and the $\ddc$ lemma gives a quasi-plurisubharmonic potential \(\varphi\),
locally a sum of a plurisubharmonic function and a smooth function.
We add a constant to arrange \(\varphi\le0\). On a smooth graph $(\pi,g)$, $g^*\varphi$ is locally integrable since $g$ is dominant, and $g^*\theta+\ddc(\varphi\circ g)$ is positive by pulling back local plurisubharmonic potentials. Push it forward to a positive current $P_f$. Radial Jensen applied on the source gives
\[
       T_{f,\gamma}(r)=\T_{P_f}(r)-\av{\varphi\circ f}_r+O_\gamma(1).
\]
Both variable terms on the right are nonnegative. No effective divisor in the limiting class is required.
\end{proof}

Consequently any big line bundle $B$ can replace the ample reference bundle inside the logarithmic error of the second main theorem. In fact $[B]-\varepsilon[A]$ and $C[A]-[B]$ are pseudoeffective for some $\varepsilon,C>0$. Lemma~\ref{lem:psef-endpoint} compares $T_{f,B}$ from both sides with $T_{f,A}$ up to these factors and additive constants.

\begin{prop}\label{prop:discrepancy-cost}
Let $D=\sum_iD_i$ have distinct prime components, take positive rational weights $c_i$, and put $\Delta=\sum_i c_iD_i$. For a log resolution $p:Y\to V$ as in Subsection~\ref{sec:lc} put $B=(p^*D)_{\red}$ and decompose
\[
              R_p+B-p^*\Delta=P^+-P^-
\]
into effective rational divisors with disjoint prime supports. With the lift $\tilde f$ and $\mathcal E=O(\log(2+T_{f,A}))$, one has at the admissible radii
\begin{align*}
 T_{f,K_V+\Delta}+N_{R_f}
     &\le N_f(\Delta)+m_{\tilde f}(P^-)+\mathcal E,\\
 T_{f,K_V+\Delta}
     &\le \overline N_f(D)+T_{\tilde f,P^-}+\mathcal E .
\end{align*}
In particular, for an individual map it suffices that $T_{\tilde f,P^-}=O(\log(2+T_{f,A}))$ to recover both estimates with the former error.
\end{prop}
\begin{proof}[Proof of Proposition~\ref{prop:discrepancy-cost}]
On $Y$ apply the two estimates for the reduced divisor $B$. Repeat the two identities in the proof of Proposition~\ref{prop:lc} with $P^+-P^-$ in place of its effective discrepancy. In the ramified estimate the resulting extra terms are $N(P^+)-T(P^+)$ and $T(P^-)-N(P^-)$. The first is bounded above and the second is $m_{\tilde f}(P^-)+O(1)$ by the first main theorem. In the truncated estimate the extra term is $T(P^-)-T(P^+)$, and $T(P^+)\ge-O(1)$. Metrics may be scaled to make the proximities nonnegative. This proves both assertions, including the criterion for the given map.
\end{proof}

\begin{cor}\label{cor:lower-rank}
Suppose $f$ has image in a smooth projective subvariety $W\subset V$, and generic rank $\dim W\ge1$. Assume $D|_W$ is a reduced divisor and $(W,D|_W)$ log canonical. Then the truncated estimate holds with $K_W+D|_W$ on the left. It also holds with $(K_V+D)|_W$ on the left if the determinant of the normal bundle $N_{W/V}$ is pseudoeffective.
\end{cor}
\begin{proof}[Proof of Corollary~\ref{cor:lower-rank}]
Apply Proposition~\ref{prop:lc} to $f$ with target $W$ and reference $A|_W$. The counting functions agree, as can be seen outside the indeterminacy set in codimension one. Adjunction gives $K_W=(K_V)|_W\otimes\det N_{W/V}$ and Lemma~\ref{lem:psef-endpoint} bounds the characteristic of the normal determinant below. Example~\ref{ex:rank} explains the need to control the boundary on the actual image.
\end{proof}

\begin{exa}\label{ex:rank}
In $\PP^2$ consider the four lines
\[
       Z_1=0,\quad Z_1+Z_2=0,\quad Z_0=0,\quad Z_0+Z_2=0 .
\]
No three pass through a point. The map $f:\C^2\to\PP^2$ given by $f(z)=[1:e^{z_1}:0]$ has generic rank one and omits all four. If \eqref{eq:smtred} held for this map, it would give $T_{f,\cO(1)}\le O(\log(2+T_{f,\cO(1)}))$, since $K_{\PP^2}(D)=\cO(1)$. The characteristic tends to infinity, as also follows by factoring $f$ through its image line and applying Lemma~\ref{lem:growth}.
\end{exa}

\begin{exa}\label{ex:concurrent}
A reduced divisor can fail the unweighted truncated estimate even for a full-rank polynomial map and Euclidean balls. Let $D$ consist of the four lines $Z_2=a_j Z_1$ in $\PP^2$, with the $a_j$ distinct and finite. They pass through $[1:0:0]$. On $\C^2$ take
\[
                       f(z,w)=[1:z^5:z^5w].
\]
Its affine Jacobian is $5z^9$. Since $K_{\PP^2}(D)=\cO(1)$, the left side of \eqref{eq:smtred} is $T_{f,\cO(1)}$. On the Euclidean sphere of radius $r$ centered at zero, write $(z,w)=r(\zeta_1,\zeta_2)$. The Fubini--Study potential for $f$ is
\[
              \log(1+|z|^{10}+|z^5w|^2).
\]
Its mean is at most $12\log r+O(1)$ and at least $12\log r+\av{\log|\zeta_1^5\zeta_2|^2}_1$ for $r\ge1$. The last boundary mean is finite by integrability of the logarithms of the two coordinate functions on the unit sphere. Thus $T_{f,\cO(1)}=12\log r+O(1)$ by \eqref{eq:jensen}. In contrast, the reduced pullback of $D$ consists of just $z=0$ and the four hyperplanes $w=a_j$. Each has counting function at most $2\log r+O(1)$ by the first main theorem for the corresponding affine linear function. The proposed right side would therefore be at most $10\log r+O(\log\log r)$, which is impossible. Blowing up the common point gives log canonical threshold $1/2$, since the total transform has exceptional multiplicity four and the relative canonical divisor has multiplicity one.
\end{exa}
\begin{exa}\label{ex:nonreduced}
On $\PP^1$ put $D=3[\infty]$. The entire function $e^z$ has generic rank one and omits the support of $D$, whereas $K_{\PP^1}(D)=\cO(1)$. Thus keeping this bundle and counting the reduced support would again give $T_{e^z}\le O(\log(2+T_{e^z}))$. This example shows where arbitrary multiplicities change the statement.
\end{exa}

\subsubsection{The scalar second main theorem on smooth norm balls}

In one variable, curvature proofs of the second main theorem for
holomorphic curves are developed by Cowen and Griffiths
\cite{CowenGriffiths}. For a scalar function on \(\C^m\), the two
numbers in the coefficient \(q-2\) have a direct geometric meaning. Here
\(q\) is the degree of the boundary and \(-2\) is the degree of
\(K_{\PP^1}\).

\begin{thm}\label{thm:scalar}
Let $h$ be a nonconstant meromorphic function on $\C^m$ and let $a_1,\ldots,a_q$ be distinct points of $\PP^1$, $q\ge3$. At any center $b$, outside a set of finite Lebesgue measure,
\[
 (q-2)T_h(r)\le\sum_{j=1}^q\overline N_h(r,a_j)+O(\log(2+T_h(r))),
\]
where $T_h=T_{h,\cO(1)}$. The center may be a critical point or an indeterminacy point.
\end{thm}

\begin{proof}[Proof of Theorem~\ref{thm:scalar}]
Apply Theorem~\ref{thm:main} with target \(\PP^1\),
\(A=\cO(1)\), and \(D=a_1+\cdots+a_q\).
A nonconstant meromorphic function has generic rank one. Since
\(K_{\PP^1}(D)=\cO(q-2)\), its characteristic is
\((q-2)T_h(r)+O(1)\). The reduced preimages of two distinct values
have no common divisorial component. We thus obtain
\[
 (q-2)T_h(r)\le \sum_{j=1}^q\overline N_h(r,a_j)
                    +O(\log(2+T_h(r)))
\]
outside a set of finite linear measure. The center \(b\) was arbitrary
in \eqref{eq:general-ram}. The argument applies also when \(h\) is
critical at \(b\), takes one of the specified values there, or has an
indeterminacy point there.
\end{proof}

\subsubsection{A common exceptional set for line restrictions}

Suppose that the norm square is smooth away from zero and strongly plurisubharmonic there. At a point $b$ with $dh_b\ne0$ and $h(b)$ outside the prescribed values, the one-variable proof yields the same estimate using a common exceptional set. For $F_0(v_\ell)=1$ let $k_\ell(t)=h(b+tv_\ell)$.

After a fixed M\"obius change of coordinate we may suppose that
$a_q=\infty$ and $h(b)\ne0,\infty$. For almost all $\ell$, the line
$b+\C v_\ell$ avoids the indeterminacy set and the singular loci of
the reduced fibers and meets their smooth loci transversely. Indeed,
sets of codimension at least two project to sets of zero measure in
$\PP^{m-1}$. On the smooth locus of a reduced fiber the exceptional directions of tangency
are critical values of the radial projection, to which Sard's theorem
applies. Also $k_\ell'(0)=dh_b(v_\ell)$ is nonzero outside a projective
hyperplane.

For the classical one-variable functions $T_\ell$ and $\overline N_\ell$,
the angular mean of $2T_\ell(r)$ agrees with $T_h(r)$ up to a constant
bounded independently of $r$. The same assertion holds for the truncated
counts. To see this, apply the circle formula \eqref{eq:angular-measure}
and Jensen's formula to a potential of the Fubini--Study current and
to a potential of each reduced fiber. On a transverse line the slice of
a reduced fiber counts each point just once. The factor two comes
from the use of squared norms in \eqref{eq:char}. The difference between
the spherical and the classical one-variable characteristics is bounded
uniformly in $\ell$, since $k_\ell(0)=h(b)$. We may thus use
$H(r)=1+\int T_\ell(r)\,d\nu(\ell)$ in choosing an exceptional set.

Fix such a direction and write $k=k_\ell$. Separation of the finite
values $a_j$ gives
\[
 \sum_{j<q}m\left(r,\frac1{k-a_j}\right)
 \le m(r,1/k')+\sum_{j<q}m\left(r,\frac{k'}{k-a_j}\right)+O(1).
\]
In fact, at a point of the circle at most one $k-a_j$ can have
modulus smaller than half the minimum distance between two finite
values. Jensen's formula for $k'$ gives
\[
 m(r,1/k')=m(r,k')+N(r,k'=\infty)-N(r,k'=0)-\log|k'(0)|.
\]
Every pole of order $d$ of $k$ is a pole of order $d+1$ of $k'$.
A zero of $k-a_j$ of order $d$ gives a zero of $k'$ of order $d-1$.
Using $m(r,k')\le m(r,k)+m(r,k'/k)$ and the first main theorem,
we therefore obtain
\begin{align*}
 (q-2)T_\ell(r) \le {}&
   \sum_{j=1}^{q}\overline N_\ell(r,a_j)
      +m(r,k'/k)+\sum_{j<q}m\left(r,\frac{k'}{k-a_j}\right)\\
  &+\logplus(1/|dh_b(v_\ell)|)+O(1).
\end{align*}
The constant depends on the values $a_j$ and on the common initial
value $h(b)$. The logarithmic singularity of the last directional term
along a projective hyperplane is integrable against the smooth
measure $d\nu$.

For all $0<r<R$ and $w(0)\ne0,\infty$, the two-radius estimate
of Gol'dberg and Grinshtein \cite{GoldbergGrinshtein} gives
\[
 m(r,w'/w)\le \logplus\left(\frac{R(T(R,w)+c_w)}{r(R-r)}\right)+C,
\]
where $c_w$ depends only on $w(0)$. Apply this to $w=k$ and
$w=k-a_j$, and choose the same radius $R=r+1/H(r)$ for every direction.
For $r\ge1$ we have $R/r\le2$. On integrating over $\ell$ and using
the concavity of $\log$, the sum of derivative terms is bounded by
$O(\log(2+H(R))+\log(2+H(r)))$. Borel's growth lemma applied to $H$
gives $H(r+1/H(r))\le 2H(r)$ outside a set of finite measure. Since
$H(r)=T_h(r)/2+O(1)$, this proves the estimate in Theorem~\ref{thm:scalar}.

There is also a direct proof of Corollary~\ref{cor:five}. If $h$ and $k$ differ, choose $b$ where the two values differ and both differentials are nonzero, away from their indeterminacy sets. A general line through $b$ avoids both indeterminacy sets. The two restrictions are nonconstant, share the five values, and so coincide on the line by the one-variable five-value theorem. Their values at $b$ give a contradiction.

\subsubsection{Optimal weights and error terms}\label{sec:sharp-constants}

The dependence of the one-variable second main theorem on its error
term and its exceptional radii is studied in
\cite{CherryYe,Hinkkanen1992}. The next example compares the error
with the ample characteristic in \eqref{eq:smt} and \eqref{eq:smtred}
on Euclidean balls of each source dimension.

\begin{exa}\label{ex:log-error-sharp}
The logarithmic order of the error in Theorem~\ref{thm:main} is necessary, even for Euclidean balls in each allowed dimension. Let $V=(\PP^1)^n$ and, for $m\ge n$, set
\[
 f_1(z)=\exp(\exp z_1),\qquad f_i(z)=\exp z_i\ (2\le i\le n),
 \qquad f=(f_1,\ldots,f_n).
\]
Use the ample bundle $A=\cO(1,\ldots,1)$. Take the boundary $D$ to consist of the two fibers over $0,\infty$ of each factor projection, together with the first factor fiber over $1$. It has simple normal crossings and $K_V(D)=\cO(1,0,\ldots,0)$. All differentials $df_i$ in the chosen coordinate directions are nonzero, so $R_f=0$ and every component of $f_1^*(1)$ has multiplicity one. The map omits all the other boundary components. Thus, up to $O(1)$, the difference between the main terms on the two sides of either estimate is
\[
                  T_{f_1}(r)-N_{f_1}(r,1)=m_{f_1}(r,1)+O(1).
\]
On the Euclidean sphere of radius $r$ about zero, the set $\Re z_1\le-r/2$ has a fixed positive fraction of the angular measure. There $|f_1-1|\le 2e^{-r/2}$ for all large $r$. The chordal proximity to $1$ is nonnegative everywhere. Hence $m_{f_1}(r,1)\ge c_m r-O(1)$ with $c_m>0$. The Fubini--Study potential of the first factor is bounded above by $2e^r+\log2$, and those of all other factors by $2r+\log2$. Integration gives $\log(2+T_{f,A}(r))\le r+O(1)$. Consequently an error $o(\log(2+T_{f,A}))$ would fail at every sufficiently large radius. The case $m=n=1$ gives the same sharpness for Theorem~\ref{thm:scalar} with the three values $0,\infty,1$.
\end{exa}

Some exceptional radii must also be allowed without a growth hypothesis. In Theorem~2 of \cite{Hayman}, take $\Phi_1(r)=\log r$, $\Phi_2(r)=r$ for large $r$, and increasing finite sets containing $0,1$. It gives an entire function $h$ and a sequence $r_j\to\infty$ on which $N_h(r_j,0)+N_h(r_j,1)=O((\log r_j)^2)$ and $T_h(r_j)\ge c r_j$ for some $c>0$, after our change of normalization. Since $h$ has no poles, the reduced count for $0,1,\infty$ is $o(T_h(r_j))$. Thus even an error of order $o(T_h)$ cannot give the three-value estimate at all sufficiently large radii for unrestricted functions.

The coefficient of $N_{R_f}$ in the ramified estimate is also optimal. Let $\pi:\C\to E$ be the universal covering of an elliptic curve and $p:E\to\PP^1$ a degree two map. Put $f=p\circ\pi$ and let $B$ be the ramification divisor of $p$ on $E$. Riemann--Hurwitz gives $\deg B=4$, and the full ramification divisor of $f$ is $\pi^*B$. For an effective divisor $Z$ of degree $d$ on $E$, its preimage on $\C$ is a sum of $d$ translates of a lattice, with repetitions. The number of such points in $|z|<r$ is $d\pi r^2/\mathcal A+O_Z(r+1)$, where $\mathcal A$ is the Euclidean area of a period cell. This follows by comparing the disk with the union of cells centered in it. Radial integration gives $N_\pi(r,Z)=d\pi r^2/\mathcal A+O_Z(r+\log r)$. A translation-invariant representative of $c_1(p^*\cO(1))$ similarly yields $T_f(r)=2\pi r^2/\mathcal A+O(1)$. Taking $D=0$ in the ramified estimate gives $-2T_f+N_{R_f}\le O(\log(2+T_f))$. Any fixed multiplier larger than one on $N_{R_f}$ violates this bound. For the scalar truncated estimate the factor one on the total reduced count is sharp by the exponential count in Section~\ref{sec:scalar}.

\subsubsection{Optimal weights for concurrent lines}
\begin{prop}\label{prop:pencil-sharp}
Let $D$ consist of $q\ge4$ distinct concurrent lines in $\PP^2$. Consider all generic-rank-two meromorphic maps $\C^m\dashrightarrow\PP^2$, $m\ge2$, with the norm balls of Theorem~\ref{thm:main}. In the ramified estimate with left side $T_{f,K_{\PP^2}+cD}+N_{R_f}$ and right side $cN_f(D)+O(\log(2+T_{f,H}))$, the largest uniform coefficient $c$ is $2/q$. In the support-truncated estimate with left side $T_{f,K_{\PP^2}+cD}$ and right side $\overline N_f(D)+O(\log(2+T_{f,H}))$, the largest uniform coefficient is $3/q$.
\end{prop}
\begin{proof}[Proof of Proposition~\ref{prop:pencil-sharp}]
Choose coordinates in which the lines are $X_2=a_jX_1$ for distinct finite $a_j$. Blowing up the common point gives exceptional multiplicity $q$ for $D$ and relative canonical multiplicity one. Thus $c=2/q$ is allowed by Corollary~\ref{cor:fractional}. At $c=3/q$ the bundle on the left of the support-truncated estimate is trivial over the rationals, so this endpoint also holds.

To test larger coefficients, take the Euclidean balls on $\C^2$ and $f_k(z,w)=[z^k:1:w]$, $k\ge1$. Its ramification divisor is $(k-1)[z=0]$ and the pullback of $D$ is the union of the $q$ distinct lines $w=a_j$. The characteristic of a hyperplane satisfies $T_{f_k,H}(r)=2k\log r+O_k(1)$ by Jensen's formula for the Fubini--Study potential. Indeed, on $S(r)$ this potential is at most $2k\log r+O(1)$ and at least $2k\log r+\log|\zeta_1|^{2k}$, whose last term is integrable. The counting function of $z=0$ is $2\log r+O(1)$, and that of each $w=a_j$ is at most $2\log r+O(1)$. Sending $r$ to infinity outside the exceptional set gives the necessary inequalities
\[
 (qc-3)k+(k-1)\le cq \quad\hbox{and}\quad (qc-3)k\le q
\]
for the ramified and support-truncated assertions, respectively. Letting $k\to\infty$ proves the two upper bounds. The second endpoint gives no positive multiple of the hyperplane characteristic.
\end{proof}

\subsection{The second main theorem for nonsmooth norms}\label{sec:norm-sharp}
The first main identity is already available for an arbitrary complex
norm by Proposition~\ref{prop:every-norm}. To prove the second main
theorem we must also bound the boundary mean of the pulled-back cusp
volume. For smooth norms the proof used the upper bound for the Levi
form on the unit sphere. We first replace that bound by a logarithmic
integrability condition. For a scalar target, integration over complex
lines gives a different proof which works for every norm.
Here \(C^{1,1}_{\mathrm{loc}}\) means that the real first
derivatives are locally Lipschitz. A set is pluripolar if locally
it lies in the \(-\infty\) locus of a plurisubharmonic function
which is not identically \(-\infty\).
\begin{prop}\label{prop:rough-smt}
The ramified and truncated second main theorems and their defect
consequences hold under either of the following assumptions on $G$.
\begin{enumerate}
 \item $G$ is locally $C^{1,1}$ off $b$.
 \item $G$ is $C^2$ off a closed pluripolar cone with vertex $b$ and,
 with the Euclidean operator norm,
 \[
     a(z)=1+\|\ddc G(z)\|,\qquad \int\log a\,d\eta_1<\infty .
 \]
\end{enumerate}
In the second condition $a$ can be defined to be one on the cone.
\end{prop}
\begin{proof}[Proof of Proposition~\ref{prop:rough-smt}]
In the first case the Hessian of $G$ exists almost everywhere, is
essentially bounded on the unit annulus, and is homogeneous of degree
zero. Use it to define $a$ almost everywhere. On compact sets off $b$,
ordinary convolution of $G$ has uniformly bounded Hessians converging
to this Hessian at its Lebesgue points. Dominated convergence and the
Bedford--Taylor limit show that $\alpha^m$ is the determinant measure
of its almost everywhere Hessian. The same reasoning applies to
$P\wedge\alpha^{m-1}$ for a smooth form $P$. In the second case
$\alpha^m$ gives zero mass to the pluripolar cone by the Bedford--Taylor
theorem, and has its ordinary density on the complement. The same
zero-mass conclusion holds for $\eta_t$, by its definition as a swept
measure. In both cases $\alpha^m$ is absolutely continuous, and $a$
has degree zero, with finite logarithmic mean on each sphere. In the
first case one takes a homogeneous representative of the Hessian on
its conical set of Lebesgue points. The remaining directions have
$\eta_1$-measure zero by \eqref{eq:rough-polar}.

For any positive closed $H$, the monotonicity in Lemma~\ref{lem:growth}
passes to $G$ by the same homogeneous approximation. Indeed
$H\wedge(\ddc G_j)^{m-1}$ converges to $H\wedge\alpha^{m-1}$. Iterate
integration by parts against smooth tests, using local uniform
convergence and the uniform local mass bounds for the mixed products.
At radii whose boundary has zero mass, squeeze the moving sublevels
between fixed sublevels and then use left continuity in the radius.
Since $\alpha^m(B(1))=1$, the Hessian is positive definite on a set
of positive Lebesgue measure. The exceptional analytic sets of a
generic-full-rank mapping have Lebesgue measure zero. The trace of
$f^*c_1(A)$ against $\alpha^{m-1}$ has positive mass on some ball,
and monotonicity gives $T_{f,A}\ge c\log r-O(1)$ as before.

Use the notation $\xi,P,H$ of Lemma~\ref{lem:boundary}. On the regular
locus put $g=\xi^{1/n}/a$. For $\alpha_\varepsilon=\alpha+\varepsilon
\omega_0$, $0<\varepsilon\le1$, the determinant of
$\alpha_\varepsilon$ on the fixed Euclidean unit frame is at most
$C a^n$. The matrix argument of \eqref{eq:weighted-minor} now gives
\[
              g\,\alpha^m\le C H\wedge\alpha^{m-1}.
\]
This holds as a measure inequality since the discarded locus is
$\alpha^m$-null and the right side is positive. Set $M(t)=\int_{B(t)}
g\,\alpha^m$ and $U(r)=\int_{r_0}^r t^{1-2m}M(t)\,dt$.
Then $U\le C\T_H$ and $M'(r)=2mr^{2m-1}\av{g}_r$ almost everywhere
by \eqref{eq:rough-polar}. Concavity gives
\[
        \av{\log\xi}_r\le n\log\av{g}_r+n\av{\log a}_1.
\]
The two differential estimates for $M,U$ in Lemma~\ref{lem:boundary}
give the same $O(\log(2+T_{f,A}))$ error. Proposition~\ref{prop:every-norm}
supplies all radial current integrations, so the target-side proofs
apply without further restrictions.
\end{proof}

\begin{exa}\label{ex:lpnorms}
Let $F(v)=(\sum_{i=1}^m|v_i|^p)^{1/p}$, $1\le p<\infty$.
For $p\ge2$ its square is $C^2$ off zero. For $1\le p<2$ take the
coordinate hyperplanes as the exceptional cone. In the chart
$[1:w_1:\cdots:w_{m-1}]$, integration of $\eta_1$ over the circle
fibers gives the projective measure
\[
 C_{m,p}\frac{\prod_i |w_i|^{p-2}}{(1+\sum_i|w_i|^p)^m}\,dV_w.
\]
Indeed its potential is $(2/p)\log(1+\sum_i|w_i|^p)$, whose Hessian
is computed off the coordinate hyperplanes by the local holomorphic
change $w_i\mapsto w_i^{p/2}$. The fiber formula there is
\eqref{eq:angular-measure} in local coordinates, and the hyperplanes
carry no swept mass. Choose the first homogeneous coordinate to be
one of largest modulus. On this region direct differentiation gives
$a\le C(1+\sum_i |w_i|^{p-2})$ on the unit sphere. Finiteness of the
logarithmic mean follows from
$\int_0^1t^{p-1}(1+|\log t|)\,dt<\infty$. This includes $p=1$, for
which the norm fails to be differentiable along a coordinate
hyperplane when $m\ge2$.
\end{exa}

The maximum norm in dimension $m\ge2$ illustrates the distinction
between the two arguments. Off the tie set for the largest coordinate,
$G=\max_i |z_i-b_i|^2$ has Hessian of rank one, and that tie set is
Lebesgue-null. Yet $\alpha^m(B(1))=1$. Thus $\alpha^m$ is singular,
and the absolute-continuity step in Proposition~\ref{prop:rough-smt}
does not apply. Proposition~\ref{prop:max-norm} will give the second main theorem for this norm by a different proof. Proposition~\ref{prop:every-norm} gives the
first main theorem. For targets of dimension at least two, extending the same second main estimate to every complex norm requires a further argument.

\subsubsection{The scalar second main theorem for every norm}

\begin{thm}\label{thm:scalar-all-norms}
Let $F$ be any complex norm on $\C^m$. For every nonconstant meromorphic
function $h$, every center $b$, and every set of $q\ge3$ distinct
spherical values, Theorem~\ref{thm:scalar} holds with the characteristic
and swept measures of Proposition~\ref{prop:every-norm}. The ramified estimate \eqref{eq:smt} also holds for every reduced effective divisor on $\PP^1$, including the empty divisor.
\end{thm}

\begin{proof}[Proof of Theorem~\ref{thm:scalar-all-norms}]
Translate \(b\) to zero. We disintegrate the swept measure over the
lines through the origin. The radial derivative of \(h\) determines
which of two arguments applies. If it is generically nonzero, the
curvature estimate can be made on the individual lines. If it
vanishes identically, the map is constant along the generic punctured
line and its homogeneous representation determines the counts. With $p(z)=[z]$, let $\nu=p_*\eta_1$.
The measure $\eta_1$ is invariant under scalar rotations, so integration
against it is integration of the normalized circle mean in direction
$\ell$ against $\nu(\ell)$. Directions in a projective hypersurface
have zero $\nu$-mass, since their cone is pluripolar and $\eta_1$ is
dominated by the Monge--Amp\`ere measure of a locally bounded potential.
Equivalently, in $[1:w]$ coordinates $\nu$ is the Bedford--Taylor
measure $(\ddc\log G(1,w))^{m-1}$. This follows from
\eqref{eq:angular-measure} for the homogeneous approximations in
Proposition~\ref{prop:every-norm}, by locally uniform convergence of
the projective potentials and weak convergence of the swept measures.
For $m=1$ the direction space is a point. Choose an $F$-unit vector
$v_\ell$ in each direction, and put
$E=\sum_i z_i\partial_{z_i}$.

Suppose first that $dh(E)$ is not identically zero. For the cusp volume
$\Psi=\psi\,dV$ on $\PP^1$ punctured at the $q$ values, put
\[
       \xi_E=(\psi\circ h)|dh(E)|^2,\qquad
       g(z)=\xi_E(z)/F(z)^2 .
\]
The expression is read in a target coordinate as in
Section~\ref{sec:smt}. For $z=\lambda v_\ell$ it gives
$g(z)=(\psi\circ h)|dh(v_\ell)|^2$. The log canonical bundle
is $\cO(q-2)>0$. The cusp curvature extends to the positive current
$S$ of \eqref{eq:general-current}, with $\T_S\le C(1+T_h)$ by
Proposition~\ref{prop:every-norm} and \eqref{eq:general-compare}.
Choose a plurisubharmonic potential $\phi$ of $S$ on $\C^m$.
For almost every direction its restriction to the line is
subharmonic and not identically $-\infty$, since by
Proposition~\ref{prop:every-norm} its spherical mean on a fixed
positive sphere is finite. On the regular open set of that line
the measure $\ddc_\lambda\phi(\lambda v_\ell)$ dominates
$c\,g(\lambda v_\ell)\,dA(\lambda)$, by $\Gamma\ge c\Psi$.
The same domination holds as a measure across isolated exceptional
points by positivity. Lines contained in the analytic exceptional
locus have zero directional measure, as follows from the first
nonzero homogeneous term of a local defining function at zero.

Set $M(t)=\int_0^t x\av{g}_x\,dx$. By one-variable Jensen between
two positive radii, the circle-mean difference of $\phi$ is twice
the integral of its disk mass against $dt/t$. This mass includes any atom of $\ddc_\lambda\phi$ at $\lambda=0$, so the identity remains valid when $h$ is indeterminate at the center. Average this formula
against $\nu$ and use the preceding domination and Tonelli's theorem.
Proposition~\ref{prop:every-norm} then gives
\[
      U(r):=\int_{r_0}^r M(t)\,\frac{dt}{t}\le C\T_S(r),\qquad
      M'(r)=r\av{g}_r\quad\hbox{almost everywhere}.
\]
For almost every direction the restriction of $h$ is nonconstant,
since $dh(E)$ is generically nonzero and a line on which it vanishes
identically lies in the zero locus of a nonzero homogeneous Taylor
coefficient at zero. Repeating the slice argument with the positive
Fubini--Study form shows $T_h(r)\ge c\log r-O(1)$ because the mean of the
disk masses is nondecreasing and positive for some radius. Now the two
differential estimates for $U,M$ in Lemma~\ref{lem:boundary}, with
$k=1$, give $\av{\log g}_r\le O(\log(2+T_h(r)))$ outside a set of
finite linear measure.

Let $R_E$ be the zero divisor of $dh(E)$ in the pullback tangent
bundle on the holomorphic locus, extended in codimension one. The
proof of \eqref{eq:general-current} applies to this holomorphic source
field, and $\av{\log\xi_E}_r=2\log r+\av{\log g}_r$. Thus
\[
 (q-2)T_h+N_{R_E}
     \le \sum_j N_h(a_j)+2\log r+O(\log(2+T_h)).
\]
We claim that $\Theta=R_E-R_h$ is effective and has multiplicity
at least one at the origin. Locally write $h=[P:Q]$ with $P,Q$ having
no common prime factor. The holomorphic one-form $Q\,dP-P\,dQ$
represents the differential up to a nonvanishing frame off the common
zero set. Divide its coefficients by their greatest common divisor,
which defines $R_h$ in codimension one. The quotient is a holomorphic
one-form, also at the origin. Its contraction with $E$ vanishes there
and defines $\Theta$ up to a local unit. At a prime factor of order
$e$ of a fiber equation, every coefficient of $Q\,dP-P\,dQ$ is
divisible by its $(e-1)$st power, as is seen after a linear change
of target coordinates. Distinct fibers have no common prime factors.
Hence $R_h\ge\sum_j(h^*a_j-(h^*a_j)_{\red})$.
Choose an entire defining function for $\Theta$, which exists on
$\C^m$ by the second Cousin theorem. Each nonexceptional line meets
its zero divisor at zero with multiplicity at least one. Averaging
one-variable Jensen for its logarithmic squared modulus yields
$N_\Theta(r)\ge 2\log(r/r_0)$ by Proposition~\ref{prop:every-norm}.
This absorbs the displayed $2\log r$ and proves the ramified estimate with $R_h$. The comparison with the excess fiber multiplicities proves the truncated one.

Finally suppose $dh(E)\equiv0$. The map is constant on generic
punctured lines. Taking the leading homogeneous terms of a local
representation $[P:Q]$ at zero shows that $h$ is a quotient of
homogeneous polynomials of the same degree, since unequal orders give
the same constant limit on all generic directions. Cancel their common
factors, and denote the resulting degree by $d\ge1$. Let $d_j$ be the
degree of the square-free part of the fiber polynomial for $a_j$.
Homogeneity and the radial Jensen formula give
\[
         T_h(r)=2d\log(r/r_0),\qquad
         \overline N_h(r,a_j)=2d_j\log(r/r_0)
\]
for the standard Fubini--Study metric. Indeed the relevant potentials
are $\log(|P|^2+|Q|^2)$ and the logarithmic squared modulus of each
reduced homogeneous equation. They have finite boundary means by
Proposition~\ref{prop:every-norm}. The nonzero polynomial one-form
$Q\,dP-P\,dQ$ has coefficients homogeneous of degree $2d-1$.
The same divisibility gives $\sum_j(d-d_j)\le2d-1$, and hence
$\sum_j d_j\ge(q-2)d$. Moreover the greatest common divisor of the coefficients of the one-form
has degree at most $2d-1$, whereas each full fiber has degree $d$.
This gives the ramified inequality as well. When there are fewer
than three points, adjoin further distinct points and cancel their
full counting functions by Proposition~\ref{prop:every-norm}, as in
the auxiliary divisor argument of Theorem~\ref{thm:main}.
\end{proof}
\begin{cor}\label{cor:curve-all-norms}
For any smooth projective target curve and any complex norm on $\C^m$,
both second main estimates hold at every center for nonconstant
meromorphic mappings.
\end{cor}
\begin{proof}[Proof of Corollary~\ref{cor:curve-all-norms}]
It remains to treat positive genus. If the target is an elliptic
curve, pull back a nonzero invariant holomorphic differential on the
holomorphic locus of $h$. The resulting closed holomorphic one-form
extends across the indeterminacy set by Hartogs and is exact on
$\C^m$. Project its primitive to the elliptic curve, written as the
quotient of $\C$ by the period lattice of the chosen differential.
The resulting holomorphic map agrees with $h$ up to translation,
as their differentials agree. Thus $h$ is holomorphic at every
center. In particular $dh(E)$ cannot vanish identically for a
nonconstant map, since constancy on the punctured rays then forces
constancy by continuity at $b$. Apply the directional cusp estimate
in the preceding proof, adding points first to make $K_V(D)$ positive.
In a target coordinate at $h(b)$, division of $dh$ by its common
divisorial factor again gives a holomorphic one-form. Contraction
with $E$ has a zero at $b$, so the same cancellation proves the
ramified inequality. Truncation and removal of the auxiliary points
follow by the same divisor comparison and first main theorem.
If the genus is at least two, take a regular point with $dh\ne0$.
A general affine line through it avoids the indeterminacy set
and has nonzero differential there. Indeed the directions meeting that
set form a measure-zero subset of projective space by the dimension
bound. The restriction would be a nonconstant entire curve into a
compact curve of genus at least two, contrary to uniformization and
Liouville's theorem.
\end{proof}

\subsubsection{Norms invariant under coordinate rotations}
\begin{prop}\label{prop:max-norm}
The ramified and truncated estimates of Theorem~\ref{thm:main},
their log canonical and rational-boundary forms, and the resulting
defect estimates hold for every complex norm invariant under independent rotations of the coordinates, and for its image under any invertible complex linear change of coordinates. This includes $F(z)=\max_i|z_i|$.
\end{prop}

\begin{proof}[Proof of Proposition~\ref{prop:max-norm}]
Translate the center to zero and write $A_r$ for integration against the swept measure $\eta_r$. It is invariant under the compact torus of independent coordinate rotations. Let $\kappa$ be the image of $\eta_1$ under $z\mapsto s=(|z_1|,\ldots,|z_m|)$. By averaging rotations and applying \eqref{eq:rough-polar}, $A_r$ is the $\kappa$-average of normalized product Haar integrals on the tori $|z_i|=rs_i$. Furthermore
\[
                \int \log^- s_i\,d\kappa(s)<\infty
\]
by the integrability of the plurisubharmonic function $\log|z_i|$ in Proposition~\ref{prop:every-norm}, where $\log^- t=\max(0,-\log t)$. In particular $s_i>0$ almost surely. For the maximum norm $\kappa$ is concentrated at $(1,\ldots,1)$. Indeed, at a boundary point where some $|z_j|<r$, both $G$ and $\max(G,r^2)$ are locally independent of $z_j$ and their top Monge--Amp\`ere measures vanish.

The estimate we need is a logarithmic derivative estimate with the
torus averages \(A_r\). For Euclidean spheres in several variables a
logarithmic derivative lemma was proved by Vitter \cite{Vitter1977}.
Here the torus invariance allows us to retain the specified norm by
applying the one-variable estimate in each coordinate. We claim that
for any nonzero meromorphic function $u$ on
$\C^m$, any coordinate $j$, and $1\le r<R$,
\begin{equation}\label{eq:torus-partial}
 A_r\log^+\left|\frac{\partial_j u}{u}\right|
 \le C_u+\log\left(1+\frac{R(1+T_u(R))}{r(R-r)}\right).
\end{equation}
Write $u=P/Q$ with relatively prime entire numerator and denominator
in the divisorial sense. Such a representation exists by the second
Cousin theorem on $\C^m$. Put $\zeta=z_j$ and let $z'$ denote the other
coordinates. Divide out all factors $\zeta$ in $P,Q$ and call the
remaining functions $P_0,Q_0$. Then
$u=\zeta^lP_0/Q_0$ for an integer $l$. The functions
$a(z')=P_0(0,z')$, $b(z')=Q_0(0,z')$ are not identically zero.
For each $s$ with positive coordinates and almost every $z'$ on the torus $|z_i|=rs_i$ ($i\ne j$), both are nonzero, since
a nonzero holomorphic function has integrable logarithm there by
iterated one-variable Jensen (or by Proposition~\ref{prop:every-norm}
in positive dimension $m-1$ with a rescaled maximum norm). When $m=1$, $a,b$ are simply nonzero constants. For such $z'$ form the one-variable slice
\[
       H(\zeta)=\frac{b(z')P_0(\zeta,z')}{a(z')Q_0(\zeta,z')},
       \qquad H(0)=1 .
\]
With the classical one-variable characteristic $T^{(1)}$ the estimate
of Gol'dberg and Grinshtein \cite{GoldbergGrinshtein} gives
\[
 \int_0^{2\pi}\log^+|H'/H|(rs_je^{i\theta})\frac{d\theta}{2\pi}
 \le C+\log\left(1+\frac{R\,T^{(1)}(Rs_j,H)}{rs_j(R-r)}\right).
\]
The constant is absolute, including constant slices. For $m=1$ the
average over $z'$ below is simply evaluation.

Let $B=\log\max(|P_0|,|Q_0|)$, and let $A'_{r,s}$ be the Haar mean
on $|z_i|=rs_i$ for $i\ne j$. Jensen's formula in $\zeta$ gives
\[
 T^{(1)}(Rs_j,H)\le \int_0^{2\pi} B(Rs_je^{i\theta},z')
                  \frac{d\theta}{2\pi}
                 +B(0,z')-\log|a(z')b(z')|.
\]
Indeed before cancellation the two slice coordinates are $bP_0,aQ_0$
and their common value at the origin is $ab$. The Jensen counting
function of any common zeros is nonnegative and is subtracted on
passing to reduced coordinates. The two positive-sign terms, after taking $A'_{r,s}$ and integrating in $\kappa$, are each bounded by $A_RB$ by separate subharmonicity and monotonicity of circle means. Likewise $A'_{r,s}\log|a|\ge A'_{1,s}\log|a|$. The latter has finite $\kappa$-integral because it is the $\eta_1$-mean of the plurisubharmonic function $\log|a(z')|$ on $\C^m$. The same holds for $b$. On the torus $|z_i|=Rs_i$ one has
\[
 B\le \log\max(|P|,|Q|)+|l|\log^- s_j
\]
because $R\ge1$. The first term differs by a bounded amount from $\tfrac12\log(|P|^2+|Q|^2)$, whose $\eta_R$-mean is $\tfrac12T_u(R)+O(1)$ by radial Jensen. It follows that
\[
      \int A'_{r,s}T^{(1)}(Rs_j,H)\,d\kappa(s)\le C_u(1+T_u(R)).
\]
In the one-variable logarithmic derivative bound remove $1/s_j$ from inside $\log(1+x)$ at a cost of at most $\log^-s_j$. Now integrate first in the other angles and then in $\kappa$, and use concavity of $\log(1+x)$. The correction $l/\zeta$ in $\partial_j u/u=H'/H+l/\zeta$ costs at most a constant plus $\log^-s_j$ in logarithmic mean. This proves \eqref{eq:torus-partial}.

We apply this estimate to finitely many rational functions composed
with $f$. For any such nonzero function $u=v\circ f$,
\[
                         T_u(R)\le C_v(1+T_{f,A}(R)).
\]
To see this, embed $V$ by a very ample multiple of $A$. Write $v$
as a quotient of two homogeneous polynomials of equal degree, and
substitute a reduced entire representation of $f$ in this embedding.
The logarithm of the maximum of the two absolute values is bounded
by a constant plus the degree times the logarithm of the norm of
the representation. Cancellation of a common factor subtracts the
mean of its logarithmic modulus, which is bounded below by its mean
at radius one. Jensen's formula gives the claimed characteristic bound.

Set $J(r)=e+T_{f,A}(r)$, taking the initial radius to be at most one
and a positive metric on $A$. Choose $R=r+1/J(r)$. Outside a set of
finite length $J(R)\le4J(r)$. Indeed, for $2^k\le J(r)<2^{k+1}$,
a violation puts $r$ within $2^{-k}$ to the left of the first radius
where $J$ reaches $2^{k+1}$. Summation over $k$ proves the assertion.
Thus \eqref{eq:torus-partial} gives $A_r\log^+|\partial_j u/u|
=O(\log(2+T_{f,A}(r)))$ at these radii.

Suppose first $D$ has simple normal crossings and $K_V(D)$ is positive.
At a point of $V$ choose regular local defining functions
$w_1,\ldots,w_k$ for the components of $D$ through it.
Their differentials are independent. Complete them to a basis of
the cotangent space using regular functions $w_{k+1},\ldots,w_n$.
These germs are restrictions of rational functions and give analytic
coordinates on a neighborhood of the point. Shrink the neighborhood
to avoid all other boundary components and take a relatively compact
subchart on which the coordinates are bounded. Finitely many such
subcharts cover $V$. On each, formula~\eqref{eq:general-cusp} and
the expression for $\Psi$ in Section~\ref{sec:smt} bound its volume
density by $C/\prod_{i\le k}|w_i|^2$. The local defining sections
differ from $w_i$ by units, bounded above and away from zero on
the compact closure, and the logarithmic denominators are bounded
below. Expand the fixed Jacobian minor in these coordinates. After
division by $\prod_{i\le k}w_i\circ f$, each product of entries
is a product of logarithmic partial derivatives of $w_i\circ f$,
multiplied by the bounded factors $w_i\circ f$ for $i>k$. This holds
off their zero and pole sets. These have zero swept measure. Since $f$
has generic full rank none of the coordinate functions is identically
zero after composition. We conclude that $\log^+\xi$ on the regular locus is bounded by a constant plus a constant times the sum of the
$\log^+|\partial_j(w_i\circ f)/(w_i\circ f)|$ for this finite family.
Its mean is $O(\log(2+T_{f,A}))$ at the admissible radii.

This gives precisely the boundary estimate needed in
\eqref{eq:general-ram}. All radial uses of the first main theorem
and Jensen's formula are valid by Proposition~\ref{prop:every-norm}.
The auxiliary divisor, ramification, truncation and log resolution
arguments now apply as before. To divide by the ample characteristic
in the defect arguments, take a nonconstant rational coordinate of
$f$ in a projective embedding. Its characteristic tends to infinity
by the scalar slice argument (with the homogeneous case computed
directly), and is bounded above by $C(1+T_{f,A})$. This proves the
defect statements as well. Linear coordinate changes preserve the
ball construction and the generic rank.
\end{proof}

A further case admits a direct comparison of counts for all complex
norms. If \(f\) is algebraic, its coordinate functions are rational,
and the degrees of the polynomials occurring in a projective
representation determine the leading logarithmic terms.

\begin{prop}\label{prop:algebraic-all-norms}
Let $f:\C^m\dashrightarrow V^n$ be a dominant algebraic map, with
$V$ smooth and projective, and let $(V,D)$ be a reduced log canonical
pair. For every complex norm and every center, both inequalities of
Proposition~\ref{prop:lc} hold for all sufficiently large radii with
error $O(1)$. The same assertion applies to the rational boundaries
of Corollary~\ref{cor:fractional}.
\end{prop}
\begin{proof}[Proof of Proposition~\ref{prop:algebraic-all-norms}]
Translate the center to zero and let $P$ be a nonzero polynomial of
degree $d$, with top homogeneous part $P_d$. At a unit vector $\zeta$
with $P_d(\zeta)\ne0$, one-variable Jensen for a polynomial gives
\[
 \int_0^{2\pi}\log|P(re^{i\theta}\zeta)|^2\,\frac{d\theta}{2\pi}
             \ge 2d\log r+\log|P_d(\zeta)|^2 .
\]
This follows by factoring the polynomial in the line parameter and
using the circle mean $\log\max(r,|a|)$ for each factor $\lambda-a$.
The opposite bound $2d\log r+O(1)$ is uniform for $r\ge1$ and all
unit $\zeta$. The potential $\log|P_d|^2$ is integrable against
$\eta_1$ by Proposition~\ref{prop:every-norm}. Averaging gives
$N_{\operatorname{div}P}(r)=2d\log r+O(1)$.

For a very ample $L$, express the projective map given by $L$ and $f$
as $[P_0:\cdots:P_N]$, by clearing denominators in the rational function field and dividing by the polynomial greatest common divisor. Thus the entries have no common
divisorial factor. The potential $\log\sum_i|P_i|^2$ of the pulled-back
Fubini--Study current has mean $2d\log r+O(1)$, where
$d=\max_i\deg P_i$. Indeed one entry of degree $d$ gives the lower
bound, and the upper bound follows by compactness of the unit sphere.
Both the graph pullback and the Hessian of this potential are closed positive $(1,1)$-currents. They agree outside the common zero set, which has codimension at least two. The support theorem for closed currents of order zero then gives equality on the whole source. Thus every
line-bundle characteristic has the form $c\log r+O(1)$, by writing
its class as the difference of two very ample line bundles. The
coefficient $c$ is independent of the norm. Smooth changes of metric
affect only the bounded term.

The ramification divisor, the full and the reduced pullbacks are
algebraic divisors on affine space. Their counting functions therefore
have the same form, with coefficients independent of the norm.
Apply the corresponding second main theorem for the Euclidean norm
on a sequence of admissible radii tending to infinity. Its error is
$O(\log\log r)$, so division by $\log r$ gives the inequality between
the coefficients. Inserting the bounded remainders for the original
norm proves the assertion at every large radius.
\end{proof}

For every complex norm and every nonconstant projective map the ample characteristic is at least $c\log r-O(1)$. In a very ample embedding choose a ratio of two linear forms which is nonconstant on the image. Its characteristic is bounded by that of the embedding up to $O(1)$ by the homogeneous-coordinate estimate above. Theorem~\ref{thm:scalar-all-norms} and its directional growth argument give the lower bound for the ratio.

\subsection{Defect relations and equality in numerical bounds}\label{sec:defects}

For a meromorphic function on the plane every point divisor has
degree one, and all the deficiencies are measured with one
characteristic \cite{GoldbergOstrovskii}. In projective space,
Cartan's theorem concerns hyperplanes in general position
\cite{Cartan1933}, and Ru obtained a defect relation for algebraically
nondegenerate holomorphic curves intersecting hypersurfaces
\cite{Ru2004}. In the full-rank setting of
Theorem~\ref{thm:main}, the components of the divisor can have
independent numerical classes. We therefore keep the characteristic
of each component as its denominator and use the pseudoeffective
cone to compare these denominators.

Denote by $\overline{\mathrm{Eff}}(V)$ the closed cone of pseudoeffective numerical divisor classes and put

\begin{equation}\label{eq:threshold}
 \tau(V,A)=\inf\{s\in\mathbb R:\ [K_V]+s[A]\in\overline{\mathrm{Eff}}(V)\}.
\end{equation}

Throughout this subsection $f:\C^m\dashrightarrow V^n$ has generic rank $n$, and $A$ is an ample bundle on the smooth projective target, as in Theorem~\ref{thm:main}. We use additive notation for numerical divisor classes. For an effective divisor $D_j$ put
\[
 \lambda_j=\sup\{t\in\mathbb R:\ [D_j]-t[A]\in\overline{\mathrm{Eff}}(V)\},
 \qquad T_j=T_{f,\cO(D_j)} .
\]
The number $\lambda_j$ is finite by intersection with $A^{n-1}$ and is positive when $D_j$ is big. Whenever $T_j(r)\to\infty$, define the defects with the characteristic of the divisor itself by
\[
 \delta_f(D_j)=1-\limsup_{r\to\infty}\frac{N_f(r,D_j)}{T_j(r)},
 \qquad
 \bar\delta_f(D_j)=1-\limsup_{r\to\infty}
                               \frac{\overline N_f(r,D_j)}{T_j(r)} .
\]

Both upper limits range over all sufficiently large radii.
In particular they include the radii excluded from an individual
second main inequality. The ordinary defect uses full pullback
multiplicities, and the reduced defect counts each prime component
once.

\begin{prop}\label{prop:class-defect}
Let $D=\sum_jD_j$ be reduced, with $(V,D)$ log canonical, and suppose that $T_j(r)\to\infty$ for each $j$. Then
\[
                  [K_V]+\sum_j\bar\delta_f(D_j)[D_j]
                         \quad\hbox{is not big}.
\]
\end{prop}

\begin{proof}[Proof of Proposition~\ref{prop:class-defect}]
Suppose, to the contrary, that the displayed class is big. Since the
big cone is open, we can choose rational $a_j<\bar\delta_f(D_j)$ sufficiently close to these defects and a rational $c>0$ such that $K_V+\sum_j a_j D_j-cA$ is still big. A positive integral multiple of this rational divisor admits a nonzero section \cite[Section~2.2]{Lazarsfeld}. Dominance of $f$ and Theorem~\ref{thm:first} give
\[
       T_{f,K_V}+\sum_j a_jT_j\ge cT_{f,A}-O(1).
\]
On the other hand, $\overline N_f(r,D_j)\le(1-a_j)T_j(r)$ eventually, by the definition of the upper limit and the eventual positivity of $T_j$. The reduced counting function of the union is at most the sum of the individual reduced counting functions. Hence Proposition~\ref{prop:lc} gives, at the admissible radii,
\[
       T_{f,K_V}+\sum_j a_jT_j\le O(\log(2+T_{f,A})).
\]
At every sufficiently large admissible radius we would then have
\[
  cT_{f,A}(r)\le O\bigl(\log(2+T_{f,A}(r))\bigr).
\]
Since \(T_{f,A}(r)\to\infty\) by Lemma~\ref{lem:growth}, division by
\(T_{f,A}(r)\) gives the required contradiction.
\end{proof}
For a rational boundary $\Delta=\sum_j c_jD_j$ as in Corollary~\ref{cor:fractional}, the same argument gives
\[
           [K_V]+\sum_j (\bar\delta_f(D_j)+c_j-1)[D_j]
                         \quad\hbox{is not big}
\]
whenever every $T_j$ tends to infinity. Indeed, the truncated estimate now has $T_{f,K_V}+\sum_j c_jT_j$ on the left. For $a_j<\bar\delta_f(D_j)+c_j-1$ its right side is eventually bounded by $\sum_j(c_j-a_j)T_j$ plus the logarithmic error. The preceding contradiction applies verbatim.
\begin{prop}\label{prop:big-defect}
Let $f$, $V$, and $A$ be as in Theorem~\ref{thm:main}. Let $D=\sum_{j=1}^q D_j$ be reduced, with $(V,D)$ log canonical. If each $D_j$ is big, then
\[
 \sum_{j=1}^q\lambda_j\delta_f(D_j)
 \le \sum_{j=1}^q\lambda_j\bar\delta_f(D_j)
 \le \tau(V,A).
\]
The classes of the $D_j$ can be chosen independently.
\end{prop}

\begin{proof}[Proof of Proposition~\ref{prop:big-defect}]
For rational $t<\lambda_j$ the divisor $D_j-tA$ is big, since it is the sum of a pseudoeffective class and a positive multiple of $A$. Choose a positive integral multiple with a nonzero section. The first main theorem applied to its zero divisor gives
\[
                       T_j(r)\ge tT_{f,A}(r)-O_{j,t}(1).
\]
In particular, $\liminf T_j/T_{f,A}\ge\lambda_j>0$ by Lemma~\ref{lem:growth}, and every $T_j$ tends to infinity. The first main theorem gives $0\le\delta_f(D_j)\le\bar\delta_f(D_j)\le1$.

If $\sum_j\lambda_j\bar\delta_f(D_j)>\tau(V,A)$, then $K_V+(\sum_j\lambda_j\bar\delta_f(D_j))A$ is big. Adding the pseudoeffective classes $\bar\delta_f(D_j)([D_j]-\lambda_j[A])$ preserves bigness. The resulting class is $[K_V]+\sum_j\bar\delta_f(D_j)[D_j]$, contrary to Proposition~\ref{prop:class-defect}. This proves the bound.
\end{proof}

\begin{cor}\label{cor:defect}
Suppose $D=\sum_{j=1}^qD_j$ is reduced, $(V,D)$ is log canonical, and
$c_1(\cO(D_j))=d_jc_1(A)$ in real cohomology for $d_j>0$. Then
\begin{equation}\label{eq:defect}
       \sum_{j=1}^q d_j\delta_f(D_j)
       \le \sum_{j=1}^q d_j\bar\delta_f(D_j)
       \le \tau(V,A).
\end{equation}
Here $\delta_f(D_j)=1-\limsup_{r\to\infty}N_f(r,D_j)/(d_jT_{f,A}(r))$,
and $\bar\delta_f$ uses $\overline N_f$ in the same formula.
\end{cor}

\begin{proof}[Proof of Corollary~\ref{cor:defect}]
If $c_1(\cO(D_j))=d_jc_1(A)$ with $d_j>0$, then $\lambda_j=d_j$. Indeed, the positive ray through $[A]$ lies in the ample cone and its negative ray has negative intersection with $A^{n-1}$. The $\ddc$ lemma on $V$ shows that the difference of the two curvature forms is $\ddc$ of a bounded smooth function. Thus $T_j=d_jT_{f,A}+O(1)$ by \eqref{eq:jensen}. The two definitions of the defects agree, and the corollary follows from Proposition~\ref{prop:big-defect}.
\end{proof}

For $V=\PP^n$ and $A=\cO(1)$, the relation $K_V=-(n+1)A$
gives $\tau(V,A)=n+1$. In particular, for distinct hyperplanes
$H_j$ in general position, \eqref{eq:defect} reads
\[
               \sum_j\delta_f(H_j)\le\sum_j\bar\delta_f(H_j)\le n+1.
\]
The pseudoeffective threshold in \eqref{eq:threshold} is at most the
infimum of $s$ for which $K_V+sA$ is ample. The following example
shows that the two thresholds can be different.

\begin{exa}\label{ex:blowup}
Let $p:V\to\PP^2$ be the blowup of a point, let $E$ be the exceptional curve and $H=p^*\cO_{\PP^2}(1)$. Take $A=4H-E$. The blowup is the graph closure of the pencil of lines through the point in $\PP^2\times\PP^1$, so $2H-E$ is the restriction of the very ample class $\cO(1,1)$. Adding the globally generated class $2H$ shows that $A$ is very ample. Here $K_V=-3H+E$, and
\[
             K_V+\tfrac34 A=\tfrac14 E,\qquad
             (K_V+sA)\cdot H=4s-3 .
\]
The first class is effective over the rationals. Since $H$ is nef, the second formula is nonnegative for a pseudoeffective class. Hence $\tau(V,A)=3/4$. In contrast, $(K_V+sA)\cdot E=s-1$ and $K_V+A=H$ is nef, so $K_V+sA$ is ample precisely for $s>1$. Thus the ample threshold is $1$. With general $D_j\in|A|$ the reduced union has simple normal crossings, and Corollary~\ref{cor:defect} bounds the defect sum by $3/4$. Proposition~\ref{prop:attain-three-fourths} gives smooth irreducible curves and a mapping for which this bound is attained.

For a pair of distinct classes on the same surface, choose general smooth $D_1\in|3H-E|$ and $D_2\in|2H-E|$ meeting transversally. Write $u=\bar\delta_f(D_1)$ and $v=\bar\delta_f(D_2)$. The pseudoeffective cone is generated by $H-E$ and $E$. Indeed, a plane curve of degree $a$ and multiplicity $b$ at the center has $a\ge b$ and its strict transform has class $a(H-E)+(a-b)E$. The exceptional curve and the transform of a line through the center span the two rays. Now
\[
 K_V+uD_1+vD_2=(3u+2v-3)(H-E)+(2u+v-2)E .
\]
If $2u+v>2$, both coefficients are positive, since $3u+2v-3=\tfrac32(2u+v-2)+\tfrac12v$. This would give a big class. Proposition~\ref{prop:class-defect} therefore gives $2u+v\le2$. In particular, the two divisors cannot both be omitted.
\end{exa}

\subsubsection{A defect estimate with one fixed denominator}
In Proposition~\ref{prop:class-defect}, the assumptions $T_{f,D_j}\to\infty$ concern the denominators defining the individual defects. For a fixed ample reference define instead
\[
    d_j^A=\liminf_{r\to\infty}
       \frac{T_{f,D_j}(r)-\overline N_f(r,D_j)}{T_{f,A}(r)} .
\]
This number is nonnegative and invariant under changes of smooth metrics. For any reduced log canonical $D=\sum_jD_j$, the classes may be arbitrary and
\begin{equation}\label{eq:fixed-def}
              \sum_j d_j^A \le \tau(V,A).
\end{equation}
Indeed, the truncated estimate bounds the sum of the numerators by $-T_{f,K_V}+O(\log(2+T_{f,A}))$. The endpoint class $[K_V]+\tau(V,A)[A]$ is pseudoeffective, so Lemma~\ref{lem:psef-endpoint} bounds $-T_{f,K_V}$ by $\tau(V,A)T_{f,A}+O(1)$. Division along admissible radii proves \eqref{eq:fixed-def}. For proportional positive classes $[D_j]=a_j[A]$ one has $d_j^A=a_j\bar\delta_f(D_j)$. For independent classes \eqref{eq:fixed-def} supplies a common-denominator formulation even if some $T_{f,D_j}$ stay bounded.

For instance on $V=\PP^1\times\PP^1$ take the two fibers over $0,\infty$ of each projection and use $f(z,w)=(e^z,e^w)$. All four divisors are nef with self-intersection zero. Their individual characteristics tend to infinity, and all four ordinary and truncated defects equal one. The class in Proposition~\ref{prop:class-defect} is exactly zero. Thus big individual divisors are unnecessary for that proposition, and the weighted canonical class can itself be pseudoeffective.

\subsubsection{Attainment on the blown-up plane}
\begin{prop}\label{prop:attain-three-fourths}
On $V=\operatorname{Bl}_p\PP^2$, let $A=4H-E$ as in Example~\ref{ex:blowup}. There are two smooth irreducible transverse members $D_1,D_2\in|A|$ and a holomorphic map $f:\C^2\to V$ of generic rank two such that, for Euclidean balls,
\[
  \delta_f(D_1)=\bar\delta_f(D_1)=\tfrac12,\qquad
  \delta_f(D_2)=\bar\delta_f(D_2)=\tfrac14 .
\]
In particular the constant $3/4$ is attained. The class in Proposition~\ref{prop:class-defect} is then $[K_V]+\tfrac34[A]=[E]/4$, an effective class on the boundary of the big cone.
\end{prop}
\begin{proof}[Proof of Proposition~\ref{prop:attain-three-fourths}]
Write $p=[0:1:1]$, $Q_0=[1:0:0]$ and $Q_1=[0:1:0]$. In plane coordinates $X_0,X_1,X_2$ consider the quartics through $p$ whose coefficients of
\[
              X_0^4,\quad X_0^3X_2,\quad X_1^4,\quad X_1^3X_2
\]
vanish. Their only base points are $Q_0,Q_1,p$. Indeed, $X_0^3X_1$ suffices where $X_0X_1\ne0$. On $X_0=0$ the restrictions form the system $X_2^2(X_2-X_1)$ times all linear forms on that line. On $X_1=0$, $X_0^2X_2^2$ is nonzero where $X_0X_2\ne0$. The monomials $X_0^3X_1$ and $X_1^3X_0$ give a nonzero first derivative at $Q_0$ and $Q_1$, respectively, and the factor $X_2-X_1$ gives a simple zero on the first line at $p$ for a general member. By Bertini a general member $C_1$ is smooth. Choose a general quartic $C_2$ through the same three points. The latter system is free off these points and permits arbitrary first derivatives at each of them, so $C_2$ is smooth and meets $C_1$ transversally everywhere. Both smooth plane curves are irreducible by B\'ezout. Their strict transforms $D_j$ have the asserted properties.

The map $[1:e^{2z^2}:e^{z^2+w}]$ misses $p$ and lifts to $f$. Its affine Jacobian is $4z e^{3z^2+w}$, so $f$ has generic rank two. Write $(z,w)=r(\zeta_1,\zeta_2)$ on the sphere about zero, $t=\Re(\zeta_1^2)$ and $I=\int_{S(1)}\max(t,0)\,\eta>0$. The pencil of lines through $p$ gives the function $[1:e^{2z^2}-e^{z^2+w}]$ and represents $H-E$. On dividing their Fubini--Study potentials by $r^2$, the potentials of both plane map and pencil tend almost everywhere to $4\max(t,0)$. For $t>0$ the first exponential dominates the second, and for $t<0$ both decay. The divided potentials are nonnegative and uniformly bounded for $r\ge1$. Hence
\[
 T_{f,H}(r)\sim T_{f,H-E}(r)\sim4Ir^2,
 \qquad T_{f,A}(r)\sim16Ir^2.
\]

Give $X_0,X_1,X_2$ the weights $0,2,1$. The monomials of $C_1$ have weights in $[2,6]$, and those of $C_2$ in $[1,7]$. If a quartic equation $P$ has weights in $[L,U]$, its pullback has the same zero divisor as
\[
 e^{-Lz^2}P(1,e^{2z^2},e^{z^2+w}).
\]
This is a finite sum of terms $a e^{kz^2+bw}$ with $0\le k\le U-L$ and $0\le b\le4$. The logarithm of its squared absolute value on $S(r)$ is at most $2(U-L)r^2\max(t,0)+8r+O(1)$. Jensen's formula bounds its counting function by $2(U-L)Ir^2+O(r)$. Since $f$ misses $E$, this is also a bound for the pullback of the strict transform. Thus $\delta_f(D_1)\ge1-4/8$ and $\delta_f(D_2)\ge1-6/8$. Corollary~\ref{cor:defect} bounds the sum of the truncated defects by $3/4$. Since each truncated defect dominates its ordinary defect, all these estimates are equalities.
\end{proof}

\subsubsection{Equality for two nonproportional classes}
In the second surface example the two target classes are independent.
The construction uses elliptic uniformization together with a function
omitting \(0\) and \(\infty\). Holomorphic curves in semiabelian
varieties also admit second main theorems with counting functions
truncated at one \cite{NoguchiWinkelmannYamanoi}. Here the source has
dimension two, and the separate growth rates of its elliptic and
exponential coordinates allow us to compute the two defects.

\begin{prop}\label{prop:attain-mixed}
On $V=\operatorname{Bl}_p\PP^2$ there exist smooth irreducible transverse members $D_1\in|3H-E|$ and $D_2\in|2H-E|$, and a generic-rank-two meromorphic mapping for which
\[
 \delta_f(D_1)=\bar\delta_f(D_1)=1,\qquad
 \delta_f(D_2)=\bar\delta_f(D_2)=0.
\]
For the same two divisors, a second mapping attains $(\delta_f(D_1),\delta_f(D_2))=(1/2,1)$, again with equality of ordinary and truncated defects. Both mappings attain the bound in Example~\ref{ex:blowup}.
\end{prop}
\begin{proof}[Proof of Proposition~\ref{prop:attain-mixed}]
Let $C$ be a smooth Weierstrass cubic $Y^2Z=4X^3-g_2XZ^2-g_3Z^3$, and let $p=[0:1:0]$. Set $D_1$ equal to its strict transform and take $D_2$ to be the strict transform of a general conic through $p$. These are smooth and meet transversally. Write $\pi:\C\to C$ for elliptic uniformization with affine coordinates $x(s)=\wp(s)$, $a(s)=\wp'(s)$. In the following formula $x,a$ also denote the corresponding rational functions on $C$. For $h(t)=e^{t^3}$, let $f$ be the meromorphic lift to $V$ of
\[
     [x(s):y(s,t):1],\qquad
     y(s,t)=a(s)\frac{h(t)+1}{h(t)-1}.
\]
The derivatives of $x$ in $s$ and of $y$ in $t$ are both generically nonzero, so $f$ has generic rank two.

To count the pullback, factor $f$ through $(\pi(s),h(t))$ and the rational map $\Phi:C\times\PP^1\dashrightarrow V$ given by the same expression with $h(t)$ replaced by a variable $v$. At a point of $C$ where $x,a$ are finite and $a\ne0$, the pencil line $X=xZ$ has smooth strict transform, and the two points of $D_1$ on it have $Y/Z=\pm a$. The exceptional point on this line does not lie on $D_1$, since the tangent of $C$ at $p$ is $Z=0$. Thus $\Phi^*D_1$ is supported on $v=0,\infty$ together with finitely many vertical fibers. The map $(\pi,h)$ has discrete fibers, so the inverse image of the finite indeterminacy set of $\Phi$ has codimension two. The divisor identity for the composite consequently holds in codimension one. Since $h$ omits $0,\infty$, only the vertical fibers, with fixed multiplicities, can contribute. Their counting functions are $O(r^2)$ because on the elliptic curve the class of a point has a translation-invariant curvature representative, whose pullback by $\pi$ is constant. The characteristic formula on Euclidean balls and the first main theorem give the bound. In particular
\[
                   N_f(r,D_1)=O(r^2),\qquad T_a(r)=O(r^2).
\]

The characteristic of $h$ is comparable to $r^3$, by averaging its Fubini--Study potential on the sphere. Since $h$ is a fixed fractional linear transformation of $y/a$, the product inequality gives $T_h\le T_y+T_a+O(1)$. The projection $[X:Y:Z]\mapsto[Y:Z]$ gives $T_y\le T_{f,H}+O(1)$ because the norm of the two homogeneous coordinates is bounded by the norm of the three, and cancellation of a common divisor can only lower the characteristic up to an initial constant. Finally $D_1-H=2H-E$ is ample, whence $T_{f,D_1}\ge T_{f,H}-O(1)$. These inequalities give $N_f(r,D_1)/T_{f,D_1}(r)\to0$. Now $2\bar\delta_f(D_1)+\bar\delta_f(D_2)\le2$ and nonnegativity of the defects give the assertion for $D_2$.

For the second mapping, let $b$ be the rational function of $x$ giving $Y/Z$ on the conic in a general pencil line. It exists because the cubic meets such a line twice away from $p$, whereas the conic meets it once. Replace $y$ by $(a+bh)/(1+h)$, which varies with $t$ on a general fiber. The omitted values $h=0,\infty$ correspond to $y=a,b$. The conic thus contributes only vertical divisors, giving $N_f(r,D_2)=O(r^2)$. For the cubic the remaining branch $y=-a$ gives the graph $h=-2a/(a+b)$. It has multiplicity one over the general base point. The counting function of this graph is at most $T_h+O(r^2)$ by the first main theorem for the diagonal in $\PP^1\times\PP^1$, since the second function factors through $C$. The finitely many additional vertical components again have counting function $O(r^2)$.

Solving for $h$ gives $(a-y)/(y-b)$, a quotient represented in homogeneous coordinates by forms of multidegree $(1,1,1)$ in $a,y,b$. The bound for their norms gives $T_h\le T_y+T_a+T_b+O(1)\le T_{f,H}+O(r^2)$. The pencil has $T_{f,H-E}=T_x+O(1)=O(r^2)$ and is nef. Consequently $T_{f,D_1}=2T_{f,H}+T_{f,H-E}+O(1)\ge 2T_h-O(r^2)$, and $T_{f,D_2}\ge T_h-O(r^2)$. We get $\delta_f(D_1)\ge1/2$ and $\delta_f(D_2)=1$. The inequality in Example~\ref{ex:blowup} gives the asserted equalities.
\end{proof}

\subsection{The second main theorem on a parabolic source}\label{sec:domains}

Let \(M\) be a connected noncompact complex manifold of dimension \(n\). In the sense of
Stoll \cite{Stoll}, a parabolic exhaustion is a smooth proper function
\(\sigma:M\to[0,\infty)\) whose zero set has measure zero and which
satisfies, on \(\{\sigma>0\}\),
\[
 \ddc\log\sigma\geq0,\qquad
 (\ddc\log\sigma)^n=0,\qquad (\ddc\sigma)^n\not\equiv0 .
\]
We use the characteristic and counting functions associated with
\(\sigma\) in \cite{Derand} and distinguish them by a superscript
\(\sigma\). The Jensen formula for \(\sigma\) and the
Poincar\'e--Lelong formula give the first main theorem.

\begin{cor}\label{cor:stoll-source}
Let $M$ carry a parabolic exhaustion $\sigma$, let $V$ be a smooth
projective $n$-fold, $A$ ample on $V$, and $f:M\dashrightarrow V$ a
meromorphic map of generic rank $n=\dim M$. Let $D$ be reduced, and
suppose $(V,D)$ is log canonical. Outside a set of finite Lebesgue measure,
\begin{equation}\label{eq:parabolic-domain}
 T^\sigma_{f,K_V(D)}(r)
 \leq \overline N^\sigma_f(r,D)-\frac{1}{2\pi}\Ric_\sigma(r)
      +O\bigl(\log(2+T^\sigma_{f,A}(r))+\log r\bigr).
\end{equation}
Suppose $T^\sigma_{f,A}(r)\to\infty$ and that, on a measurable set of
radii of infinite Lebesgue measure,
\[
 \max\{0,-\Ric_\sigma(r)\}+\log r=o\bigl(T^\sigma_{f,A}(r)\bigr).
\]
Then the defect bounds of Section~\ref{sec:defects} hold under their
respective assumptions on the $D_j$ and their characteristics.
\end{cor}

\begin{proof}
First let $D$ have simple normal crossings. Since
$\bigwedge^n\Omega^1_V(\log D)=K_V(D)$ has rank one, its
projectivization is $V$ and its tautological quotient bundle is $K_V(D)$.
The meromorphic formulation in \cite[Theorem~1.4, see also Theorem~6.2]{Derand} therefore applies. We retain the
$O(\log r)$ term appearing in the curvature estimates (14)--(15) and
the preceding display in its proof.
For a log canonical pair take the resolution and lift used in
Proposition~\ref{prop:lc}. The first main theorem for $\sigma$ gives
the same characteristic bound for the lifted map, and the reduced
pullbacks have the same support. The effective discrepancy divisor
has characteristic bounded below. The truncated estimate on the
resolution thus gives \eqref{eq:parabolic-domain}.

There are arbitrarily large radii in the given set outside the
exceptional set. At these radii the total error after division by
$T^\sigma_{f,A}$ tends to zero. The contradiction in the proof of
Proposition~\ref{prop:class-defect} uses only such a sequence, the
first main theorem, and bigness. The other bounds follow as in
Proposition~\ref{prop:big-defect} and Corollary~\ref{cor:defect}.
\end{proof}

Here \(\Ric_\sigma\) is the integrated Ricci function of the
exhaustion in the normalization of \cite[Section~3.4, after Lemma~3.8]{Derand}.
It uses the Ricci form of a smooth positive volume form \(\Omega\)
and the boundary means of the logarithm of the density
\((dd^c\sigma)^n/\Omega\). In particular, for
\(\sigma=\|\pi\|^2\) on a finite branched cover
\(\pi:M\to\C^n\), that convention gives
\(\Ric_\sigma=-2\pi N^\sigma_{R_\pi}\), where \(R_\pi\) is its
Jacobian divisor. The correction in \eqref{eq:parabolic-domain}
therefore contributes the positive branch count in this case. Applying Corollary~\ref{cor:stoll-source} with an
exhaustion prescribed by a Finsler distance requires verification of
both the exhaustion and the growth hypotheses.

The error in Corollary~\ref{cor:stoll-source} allows a weaker sufficient condition for its defect conclusion. Suppose $T=T^\sigma_{f,A}\to\infty$ and that on one measurable set of infinite length, for every $C>0$,
\[
       \big(C\log r-\Ric_\sigma(r)/(2\pi)\big)_+=o(T(r)),
       \qquad x_+=\max(x,0).
\]
After division by $T$ this absorbs the actual constant multiplying $\log r$ in \eqref{eq:parabolic-domain}, and $\log(2+T)/T\to0$. The same contradiction as in Proposition~\ref{prop:class-defect} follows along admissible radii of this set. In particular the positive part of the curvature may offset the radius error. The available estimate does not characterize the exhaustions for which the defect relation holds.

\section{Five-value uniqueness and value distribution on curves}\label{sec:curve-group}
We begin with shared fibers of two functions. For one function on a
punctured curve the degree and ramification of its extension determine
the total defect. We then consider functions with an essential end and
the effect of varying the distance metric.

\subsection{Five-value uniqueness and partial sharing}\label{sec:scalar}
Let \(h,k:M\dashrightarrow\PP^1\) be nonconstant meromorphic
functions. A \emph{spherical value} is a point \(a\in\PP^1=\C\cup\{\infty\}\).
On the common holomorphic locus, \(h\) and \(k\) \emph{share \(a\)
ignoring multiplicities} if \(h^{-1}(a)=k^{-1}(a)\) as sets.
Equivalently, the reduced pullback divisors of the point \([a]\)
agree. Sharing \emph{counting multiplicities} requires equality of the
full divisors. For \(a=\infty\) these are the pole divisors. Two empty
fibers also agree. A connected complex manifold has the \emph{five-value
property} if every such pair sharing five distinct values ignoring
multiplicities is equal. We first treat \(M=\C^m\).

\begin{cor}\label{cor:five}
Two nonconstant meromorphic functions on $\C^m$ sharing five distinct spherical values ignoring multiplicities are identical.
\end{cor}

\begin{proof}
Suppose that \(h\ne k\), put \(H=(h,k)\), and denote the diagonal in
\(\PP^1\times\PP^1\) by \(\Delta\). Its pullback is an effective
divisor. Off the union of the two indeterminacy sets each common
reduced fiber is contained in \(H^*\Delta\), with multiplicity at
least one. This comparison extends to divisors on \(\C^m\), since the
omitted sets have codimension at least two. Fibers of distinct values
have no common prime component. The first main theorem for \(H\)
and the identity
\(\cO(\Delta)=\cO(1,1)=\operatorname{pr}_1^*\cO_{\PP^1}(1)
\otimes\operatorname{pr}_2^*\cO_{\PP^1}(1)\), where
\(\operatorname{pr}_i\) is projection to the \(i\)-th factor, give
\[
 \sum_{j=1}^5\overline N_h(r,a_j)
  \le N_H(r,\Delta)\le T_h(r)+T_k(r)+O(1).
\]
The same sum is obtained for \(k\). Put \(T(r)=T_h(r)+T_k(r)\) and
add the two inequalities of Theorem~\ref{thm:scalar}. Off the union
of the two exceptional sets we get
\[
              3T(r)\le 2T(r)+O(\log(2+T(r))).
\]
The characteristic of a nonconstant map here grows at least as
\(c\log r-O(1)\), so this is impossible. Finally, \(e^{z_1}\) and
\(e^{-z_1}\) share \(0,\infty,1,-1\) and are distinct. Thus four
values do not suffice.
\end{proof}

\subsubsection{Partial sharing and sharpness}\label{sec:sharing-sharp}

To compare unequal fibers we separate their common components from
those on which just one of the two functions takes the given value.
Let $h,k:\C^m\dashrightarrow\PP^1$ be nonconstant, and fix distinct
values $a_1,\ldots,a_q$, $q\ge5$. Write $H_j=(h^*a_j)_{\red}$,
$K_j=(k^*a_j)_{\red}$, and let $I_j$ be their common divisorial part,
with multiplicity one. Put
\[
 M(r)=\sum_{j=1}^q\mathcal T_{[H_j+K_j-2I_j]}(r),
 \qquad S(r)=T_h(r)+T_k(r).
\]
The quantity $M$ counts the components on which only one function
takes the specified value. In particular $M=0$ for shared values.

\begin{prop}\label{prop:disagreement}
If $h\ne k$, then outside a set of finite Lebesgue measure one has
\[
                 (q-4)S(r)\le M(r)+O(\log(2+S(r))).
\]
Consequently $h=k$ if, for some $\varepsilon>0$, the set of radii with
$M(r)\le(q-4-\varepsilon)S(r)$ has infinite Lebesgue measure.
The constant $q-4$ is optimal for this normalized criterion.
\end{prop}
\begin{proof}
For different $h,k$, the effective divisor $(h,k)^*\Delta$ of the
diagonal contains $\sum_j I_j$. Hence the first main theorem gives
$\sum_j\mathcal T_{[I_j]}\le S+O(1)$. Apply the scalar second
main theorem to $h$ and $k$ and add the estimates on the complement
of the union of their exceptional sets. By the definition of $M$,
\[
 (q-2)S\le M+2\sum_j\mathcal T_{[I_j]}+O(\log(2+S))
       \le M+2S+O(\log(2+S)).
\]
Subtracting $2S$ proves the bound. On the set in the statement we
would have $\varepsilon S\le O(\log(2+S))$ at arbitrarily large
admissible radii. Since $S\to\infty$, this implies $h=k$.

For sharpness take $h(z)=e^z$, $k(z)=e^{-z}$, which share
$0,\infty,1,-1$. Add any $q-4$ distinct values in
$\C^*\setminus\{1,-1\}$. For each such $a$, the two fibers are
disjoint and all their points are simple. In our normalization
$T_h(r)=T_k(r)=2r/\pi+O(1)$, by averaging
$\log(1+e^{\pm 2r\cos\theta})$. Each $a$-fiber has
$r/\pi+O(1)$ points in $|z|<r$, as is seen from the spacing
$2\pi$ of its points on a vertical line. Its integrated counting
function is $2r/\pi+O(\log r)$. Thus $M/S\to q-4$ for distinct
functions.
\end{proof}

The number five in Corollary~\ref{cor:five} is optimal even if all
shared values are attained. In Gundersen's example \cite{Gundersen},
write $w=e^z$ and set
\[
            h=\frac{w+1}{(w-1)^2},\qquad
            k=\frac{(w+1)^2}{8(w-1)}.
\]
The points $0,\infty,1,-1/8$ have respective common fibers
$w=-1,1,3,-3$. For example the numerators of $h-1$ and $k-1$ are
$w(3-w)$ and $(w-3)^2$, while those of $h+1/8$ and $k+1/8$ are
$(w+3)^2$ and $w(w+3)$ up to nonzero factors. Each of these four
fibers is nonempty, and the pole orders at $w=1$ are different.

The coefficient $q-2$ is sharp. For $h=e^z$, take $0,\infty$ and $q-2$ further distinct finite nonzero values. The arithmetic-progression count above gives $\overline N_h(r,a)=T_h(r)+O(\log r)$ for each of the latter values. If exactly one of two functions is constant, sharing five values would force the other either to coincide with it or to omit all five. The scalar estimate excludes the latter case. Two different constants can of course omit all five values.

\subsubsection{Five shared values on open curves}

An \emph{open Riemann surface} is a connected noncompact Riemann surface.
We call it \emph{parabolic} in the potential-theoretic sense if every
subharmonic function bounded from above is constant. Fix a smooth proper
exhaustion \(\sigma:Y\to[1,\infty)\) with \(\log\sigma\) harmonic
outside a compact set. Its normalization
\(\int_Y\ddc\log\sigma=1\) means that
\(\int_{\partial Y(t)}\dc\log\sigma=1\) for all sufficiently large
regular \(t\), where \(Y(t)=\{\sigma<t\}\) has the boundary orientation.
The symbol \(\chi(Y(t))\) denotes the topological Euler characteristic,
the alternating sum of the Betti numbers at a regular level \(t\).
Critical levels have measure zero in the integral defining \(X_\sigma\).

For \(a\in\PP^1\), let \(n_h(t,a)\) count the points of
\(h^{-1}(a)\cap Y(t)\) with multiplicity, and let \(\bar n_h(t,a)\)
count distinct points. With \(\int_{\PP^1}\omega_{\rm FS}=1\), we use
the harmonic exhaustion convention of \cite{PaunSibony},
\[
 T_h^\sigma(r)=\int_1^r\!\left(\int_{Y(t)}h^*\omega_{\rm FS}\right)
                      \frac{dt}{t},
 \qquad
 N_h^\sigma(r,a)=\int_1^r n_h(t,a)\frac{dt}{t}.
\]
Replacing \(n_h\) by \(\bar n_h\) gives \(\overline N_h^\sigma\).

\begin{prop}\label{prop:parabolic-five}
Let \(Y\) be an open parabolic Riemann surface, and let
\(\sigma:Y\to[1,\infty)\) be a smooth proper exhaustion such that
\(\int_Y\ddc\log\sigma=1\) and \(\log\sigma\) is harmonic outside a
compact set. For two nonconstant meromorphic functions \(h,k\), put
\[
 X_\sigma(r)=\int_1^r|\chi(\{\sigma<t\})|\,\frac{dt}{t},
 \qquad S(r)=T_h^\sigma(r)+T_k^\sigma(r),
\]
where the characteristics use the normalization of \cite{PaunSibony}.
Suppose there is a measurable set \(A\subset[1,\infty)\) of infinite
Lebesgue measure such that, as \(r\to\infty\) through \(A\),
\[
 \log r=o(S(r)),\qquad
 \limsup_{\substack{r\to\infty\\r\in A}}\frac{X_\sigma(r)}{S(r)}
   <\frac12 .
\]
If \(h,k\) share five distinct values ignoring multiplicities, then
\(h=k\). In particular, \(X_\sigma(r)+\log r=o(S(r))\) for all large
radii suffices.
\end{prop}

\begin{proof}
For the five values \(a_j\), the ramification term of \(h\) counts at
least the excess multiplicities in the fibers over the \(a_j\).
Hence \cite[Theorems~3.4 and~3.8]{PaunSibony} give
\[
 3T_h^\sigma(r)\leq\sum_{j=1}^5\overline N_h^\sigma(r,a_j)
   +X_\sigma(r)+O\bigl(\log r+\log(2+T_h^\sigma(r))\bigr)
\]
outside a set of finite measure. The same holds for \(k\). If
\(h\ne k\), the disjoint shared reduced fibers have sum bounded by
the pullback of the diagonal \(\Delta\subset\PP^1\times\PP^1\).
Since \(\mathcal O(\Delta)=\mathcal O(1,1)\), the first main theorem
bounds their total counting function by \(S(r)+O(1)\). Adding the
two second main estimates gives
\[
 S(r)\leq 2X_\sigma(r)+O\bigl(\log r+\log(2+S(r))\bigr).
\]
Choose arbitrarily large \(r\in A\) outside both exceptional sets.
Division by \(S(r)\) gives a contradiction.
\end{proof}

On the parabolic surface of Proposition~\ref{prop:parabolic-five},
put $S=T_h^\sigma+T_k^\sigma$ and assume five values are shared.
The proof there also applies when, along a set of radii of infinite
Lebesgue measure,
\[
 \frac{3\max(T_h^\sigma(r),T_k^\sigma(r))-S(r)-X_\sigma(r)}
      {\log r+\log(2+S(r))}\longrightarrow+\infty .
\]
Indeed each individual second main theorem bounds $3T$ by
$S+X_\sigma+O(\log r+\log(2+S))$ for distinct functions.
This condition includes the hypotheses of Proposition~\ref{prop:parabolic-five},
since $3\max(T_h^\sigma,T_k^\sigma)-S\ge S/2$. It also retains
information when the two characteristics have different sizes.

\begin{exa}\label{ex:punctures}
Let \(Y=\PP^1\setminus\{0,1,\infty\}\) carry its complete hyperbolic
metric. Then \(Y\) is parabolic in the potential-theoretic sense.
Indeed, a bounded-above subharmonic function extends across the three
punctures and is constant on the sphere. The inclusion \(f:Y\to\PP^1\)
has full rank everywhere and omits three values. The rational function
\(p(z)=z+1/z+1/(z-1)\) has poles at precisely the three punctures and
restricts to a proper finite map \(Y\to\C\). For the exhaustion given
near infinity by \(|p|\), the integral of \(f^*\omega_{\rm FS}\) over
\(\{|p|<t\}\) tends to the positive total area of the sphere. Hence
\(T_f(r)\) grows like a positive multiple of \(\log r\). Each omitted
value has defect one.

On the same surface, \(g(z)=1/(1-z)\) permutes the punctures and has
the two fixed points \((1\pm i\sqrt{3})/2\). Since \(g\) is a
M\"obius transformation, each fixed point is its own unique
preimage. Thus \(f\) and \(g\) share five values and \(f\ne g\).
\end{exa}

\begin{exa}\label{ex:attained}
Choose distinct \(a_1,\ldots,a_5\in\C\) and put
\[
 p_1(z)=z,\qquad p_2(z)=z+\eps\prod_{j=1}^{5}(z-a_j).
\]
Remove the finite set
\(\bigcup_{j=1}^{5}(p_2^{-1}(a_j)\setminus\{a_j\})\) from \(\C\).
On the resulting surface each of the five common inverse images is
the nonempty set \(\{a_j\}\). For sufficiently small \(\eps\ne0\),
all the \(p_2'(a_j)\) are nonzero, so the functions share these
values even counting multiplicities. They are distinct. This
punctured plane is parabolic by the same removability argument and
admits a complete Hermitian metric with a cusp at every puncture,
including infinity.
\end{exa}

\subsubsection{Complete Kähler sources of nonnegative Ricci curvature}

\begin{cor}\label{cor:parallel-source}
Let $(M,J)$ be a connected complex manifold of dimension $n\ge1$
admitting a complete K\"ahler metric of nonnegative real Ricci curvature.
Then two nonconstant meromorphic functions sharing five distinct
spherical values ignoring multiplicities are identical.

In particular, this applies to a complex Finsler manifold $(M,J,F)$
admitting a geodesically complete torsion-free real connection
preserving $F$ and $J$ with nonnegative real Ricci tensor. Completeness
of the length distance of $F$ also suffices in place of geodesic
completeness of the connection.
\end{cor}

\begin{proof}
We first reduce the assertion about a parallel Finsler norm to the
K\"ahler case. Here preserving \(F\) means that parallel transport along every
path preserves the norms on its two endpoint tangent spaces.
The construction is the unit-ball scalar product
underlying the Binet--Legendre metric \cite{MatveevTroyanov}, up to
a dimensional normalization. For real covectors \(\lambda,\mu\in T_x^*M\), define
\[
 g_x^*(\lambda,\mu)=
 \frac{\displaystyle\int_{F_x(v)<1}\lambda(v)\mu(v)\,dv}
      {\displaystyle\int_{F_x(v)<1}dv}.
\]
This positive definite scalar product is independent of the linear
volume \(dv\). Integration in polar coordinates shows that it varies
smoothly with \(x\). The unit balls are invariant under \(J\), and
parallel transport carries one unit ball onto another. Thus the dual
metric \(g\) is Hermitian and \(\nabla g=0\). Torsion-freeness makes
\(\nabla\) its Levi-Civita connection, and \(\nabla J=0\) makes \(g\)
K\"ahler. Its Ricci tensor is the real Ricci trace of \(\nabla\).
Geodesic completeness of \(\nabla\) gives completeness of \(g\).
Alternatively, the comparison constants of \(F\) and the norm of \(g\)
at one point are preserved by parallel transport, so completeness of
the length distance of \(F\) also gives completeness of \(g\).
In real coordinates the \emph{Busemann--Hausdorff density} is
Lebesgue density multiplied by the ratio of the Euclidean unit ball
volume in \(\mathbb R^{2n}\) to the coordinate volume of
\(\{v\in T_xM:F_x(v)<1\}\). Parallel transport preserves both this
density and the Riemannian density of \(g\). Their ratio is constant on
connected $M$. Together with the uniform comparison of the two norms,
this also transfers a maximal volume growth hypothesis from \(F\)
to \(g\). Here maximal volume growth means
\(\liminf_{r\to\infty}r^{-2n}\operatorname{Vol}(B(o,r))>0\) for
the volume and balls of the metric in question.

In either case let \(g\) be the resulting complete K\"ahler metric of nonnegative Ricci curvature. Equip \(P=M\times\C^2\) with the product of \(g\) and the Euclidean
metric. Then \(P\) is a complete noncompact K\"ahler manifold of
nonnegative Ricci curvature. Write \(V_M(r)\) and \(V_P(r)\) for the
volumes of the balls about \(o\) and \((o,0)\), respectively. We have
\[
 B_M(o,r/\sqrt2)\times B_{\C^2}(0,r/\sqrt2)
 \ \subset\ B_P((o,0),r)\
 \subset\ B_M(o,r)\times B_{\C^2}(0,r).
\]
By the Bishop--Gromov volume comparison \cite{PetersenRiem} on \(M\),
\(V_M(r/\sqrt2)\geq 2^{-n} V_M(r)\). Hence
\(V_P(r)\asymp r^4V_M(r)\), including the case in which \(M\) is
compact. Monotonicity of \(V_M\) gives
\[
 \int_r^\infty\frac{t}{V_P(t)}\,dt
 \leq \frac{C}{V_M(r)}\int_r^\infty t^{-3}\,dt
 =\frac{C}{2r^2V_M(r)} .
\]
Integration over \([r,2r]\), together with
\(V_M(2r)\leq2^{2n}V_M(r)\), gives the reverse inequality up to
a positive constant. In particular the integral
$\int_1^\infty t\,dt/V_P(t)$ is finite. On a complete manifold
with nonnegative Ricci curvature this is the volume criterion for
existence of a positive Green function, as follows from the heat
kernel bounds of Li and Yau \cite{LiYauKernel}. For the volume criterion see also
\cite{GrigoryanRecurrence}. Thus $P$ has such a Green function, and
\[
 \frac{V_P(r)}{r^2}\int_r^\infty\frac{t}{V_P(t)}\,dt\asymp1 .
\]
In particular, the logarithm of this expression divided by \(\log r\)
tends to zero, as required in \cite[Theorem~I(a)]{DongLiu}.

Let \(\pi:P\to M\) be the projection. The pullbacks \(h\circ\pi\)
and \(k\circ\pi\) are nonconstant meromorphic functions on \(P\).
Each has generic complex rank one, and their reduced fibers over the
five values are the products of the common reduced fibers on \(M\)
with \(\C^2\). The five-value theorem of Liu and Dong therefore gives
\(h\circ\pi=k\circ\pi\). In the diagonal argument, a
shared omitted value contributes zero to both truncated counting
functions. Since \(\pi\) is surjective, \(h=k\).
\end{proof}

Compact curves of genus two or three also satisfy five-value uniqueness by Schweizer's bound $2+\sqrt{2g+2}<5$ for unequal functions. Gauss--Bonnet excludes nonnegative Ricci curvature on these curves. Four shared values suffice on the sphere \cite[Theorem~A]{Schweizer}.

Let $M$ be connected and let $\Phi:\C^d\to M$ be holomorphic and
submersive at some point. Suppose $h,k$ are nonconstant meromorphic
functions on $M$ and that the inverse image under $\Phi$ of the union
of their indeterminacy sets has codimension at least two (the empty
set is allowed). Then sharing five values on $M$ implies $h=k$.
Indeed the image of $\Phi$ contains an open set, so the pullbacks
are nonconstant meromorphic functions. Outside the specified inverse
image their shared fibers agree pointwise. Every prime divisor meets
its complement. Thus the reduced divisors of shared fibers of the
pullbacks agree, and Proposition~\ref{prop:disagreement} gives
$h\circ\Phi=k\circ\Phi$. Equality descends to an open set and hence
to $M$. For a submersion everywhere the codimension hypothesis holds
for every pair.

\subsubsection{Products and punctured compact curves}\label{sec:product-five}

The five-value property depends only on the complex structure. We
examine first how it behaves under products, then how it changes after
finitely many points are removed from a compact curve.

\begin{prop}\label{prop:v4-products-general}
A finite product of connected Riemann surfaces has the five-value property if and only if each factor has it.
\end{prop}
\begin{proof}
Projection pulls a counterexample on any factor back to the product. Conversely, on a factor with the five-value property every nonconstant meromorphic function omits at most two values. Indeed, a fractional linear transformation cycling three omitted values fixes two further points. Composing the function with that transformation gives an unequal pair sharing all five values. Suppose now that $f$ and $k$ on the product share five values and differ. There is an open set on which both are holomorphic as maps to the sphere, have different values, and $f$ has nonzero differential along one fixed coordinate factor. For almost all choices of the remaining coordinates in the projection of this open set, the corresponding slice avoids the indeterminacy sets of both maps. Indeed those sets have complex dimension at most $m-2$ on a product of $m$ curves, so their projections to the other $m-1$ factors have measure zero. On such a slice $f$ is nonconstant. If $k$ were constant, $f$ would omit at least four of the shared values. Hence both are nonconstant and the property of the factor gives equality on the slice, a contradiction.
\end{proof}

\begin{thm}\label{thm:v4-domain-five}
Let $U_1,\ldots,U_m$ be nonempty connected open subsets of $\mathbb P^1$. Then $U_1\times\cdots\times U_m$ has the five-value property if and only if
\[
                  \#(\mathbb P^1\setminus U_j)\le 2
                  \qquad (1\le j\le m).
\]
This holds for every compatible complex Finsler metric on the product.
\end{thm}
\begin{proof}[Proof of Theorem~\ref{thm:v4-domain-five}]
If three points are missing from $U_j$, apply the three-cycle
construction in the preceding proof to the coordinate function on
$U_j$, then pull the two functions back to the product. This is the
construction of \cite[Examples~4(b)]{Schweizer}, restricted to $U_j$.
On the thrice-punctured sphere it gives the pair in Example~\ref{ex:punctures}.

Conversely every factor is biholomorphic to $\mathbb P^1$, $\mathbb C$ or $\mathbb C^*$. Five-value uniqueness on $\mathbb C$ is Nevanlinna's theorem. On $\mathbb P^1$ it follows by restriction to an affine chart, and on $\mathbb C^*$ by pullback under the exponential covering. The preceding proposition now gives uniqueness on the product.
\end{proof}

For a nonconstant holomorphic map \(u:C\to V\) of compact curves,
its \emph{local degree} \(e_x(u)\) at \(x\) is the vanishing order at
\(x\) of \(w\circ u\), where \(w\) is a local coordinate vanishing at
\(u(x)\). The ramification order is \(e_x(u)-1\), and a point
\(u(x)\) with \(e_x(u)>1\) is a branch value. Every fiber has the
same degree \(\deg u=\sum_{u(x)=a}e_x(u)\). The \emph{gonality} of
\(C\) is the least degree of such a map \(C\to\PP^1\).
For a function on \(C\setminus P\), a puncture \(p\in P\) is an
\emph{essential end} if the function has no meromorphic extension
across \(p\), including as a map with value \(\infty\).

\begin{prop}\label{prop:v4-finite-test}
Let $C$ be a compact connected Riemann surface of genus $g$, let $P\subset C$ have $s$ elements, and put $Y=C\setminus P$. If distinct nonconstant meromorphic functions on $Y$ share five values, they extend to maps $h,k:C\to\mathbb P^1$. After interchanging them, their degrees $d=\deg h\le D=\deg k$ satisfy
\[
                    D\le 2D-d\le 2g-2+s .
\]
In particular, if $2g-2+s$ is less than the gonality of $C$, then $Y$ has the five-value property.
\end{prop}
\begin{proof}
Suppose that one function has an essential singularity at some $p\in P$. By the great Picard theorem at least three of the five shared values are attained along sequences tending to $p$. The other function therefore has an essential singularity there too. Nevanlinna's local five-value theorem \cite[Theorem~B]{Schweizer} gives equality near $p$, hence on $Y$. Thus an unequal pair extends across $P$.

Let $A$ consist of the five shared values. The divisor $(h,k)^*\Delta$ of the diagonal has degree $d+D$. It contains every point of $k^{-1}(A)\setminus P$. Riemann--Hurwitz bounds the sum of the ramification orders of $k$ above $A$ by $2D+2g-2$. Counting distinct preimages first gives
\[
 5D=\# k^{-1}(A)+\sum_{x\in k^{-1}(A)}(e_x(k)-1)
       \le d+D+s+2D+2g-2 .
\]
This proves the assertion. When $s=0$ the resulting bound is precisely
\cite[Theorem~1.2]{DingZieve} for five shared values. For $s>0$,
at most $s$ points of the full reduced fiber can be missing from the
open surface. Retaining the two degrees gives the stated form of
the punctured-curve estimate. Compare \cite[Theorem~5]{Schweizer}.
\end{proof}

For a fixed pointed algebraic curve $(C,P)$ this gives an exact test with finitely many degree pairs. Put $b=2g-2+s$. For each $1\le d\le D$ with $2D-d\le b$, use the parameter spaces of degree $d$ and degree $D$ morphisms from $C$ to $\mathbb P^1$. Take distinct maps and five distinct ordered target values. For each target value $a$ discard the pairs for which there exists $x\in C\setminus P$ with exactly one of $h(x)=a$ and $k(x)=a$. This condition is constructible by projecting the corresponding locally closed incidence sets. By Proposition~\ref{prop:v4-finite-test}, $Y$ has the five-value property exactly when every resulting constructible set is empty. This test also applies to the compact case $P=\varnothing$. For example, a once-punctured torus has $b=1$ and gonality two, so no degree pair occurs.

\begin{cor}\label{cor:v4-elliptic-five}
The five-value property holds on every elliptic curve with at most two punctures. Three is the least number of punctures for which an elliptic example can fail.
\end{cor}
\begin{proof}
Only $s=2$ requires a new argument. An unequal pair would extend to degree-two maps $h,k$ by Proposition~\ref{prop:v4-finite-test}. Every degree-two map on an elliptic curve has fibers $\{x,u-x\}$ for a fixed $u$ in the group law, including the double fibers $2x$ when $2x=u$. Indeed two divisors of the same degree on an elliptic curve are
linearly equivalent exactly when their sums in the group law agree
\cite[Chapter~III]{SilvermanEC}. Applying this to the fibers gives
the element $u$. If the corresponding elements $u$ agree, then $k=T\circ h$ for a fractional linear transformation $T$: both maps identify the quotient by the same involution with the sphere. At most two fixed points of $T$ and at most two values omitted by $h$ can be shared. If the elements $u$ differ, no compact fibers have equal support. In fact an equal two-point support determines the sum $u$, and an equal singleton forces both fibers to be double there. Every shared value must then lie in $h(P)\cup k(P)$, which has at most four elements. Both cases give a contradiction. To realize failure with three punctures, remove three ramification points of a degree-two map on the elliptic curve. Their images are distinct omitted values. Composing with a fractional linear transformation cycling these images gives a distinct function sharing all three values and both fixed points.
\end{proof}

Local curvature data cannot decide five-value uniqueness, even for compact surfaces of constant curvature. Every compact genus-two surface has the five-value property, since the number of shared values of distinct functions is at most $2+\sqrt{6}<5$ by \cite[Theorem~A]{Schweizer}. By \cite[Theorem~1]{Schweizer} there is also a compact surface carrying distinct functions sharing five prescribed values. This latter surface has genus at least two by the compact bounds in the same reference. Uniformization gives both surfaces complete Hermitian metrics of Gaussian curvature $-1$, locally isometric to the same disk. Every shared value in this compact counterexample is attained. Taking the product with the same product of flat elliptic curves in both cases gives compact locally isometric examples with opposite properties in every complex dimension. Indeed each elliptic factor has the five-value property by Corollary~\ref{cor:v4-elliptic-five}, and Proposition~\ref{prop:v4-products-general} applies.

\subsection{Euler characteristic, defects and classification on open curves}\label{sec:open-curves}
\label{sec:source-euler}
For a function on a punctured compact curve, the two sources of a
defect can be read from its fibers. Points at the punctures disappear
from the counting function, and an interior ramification point is
counted only once after truncation. We first compute these
contributions for a function extending across the punctures, and
then consider functions with an essential singularity at an end.

\subsubsection{Riemann--Hurwitz and the distance characteristic}
Let $X$ be a connected compact Riemann surface of genus $g$, let $S$ be a nonempty finite set of $s$ points, and put $M=X\setminus S$. Give $M$ any smooth complex Finsler metric $F$, fix $o\in M$, and write $B_F(t)=\{d_F(o,z)<t\}$. In complex dimension one $F$ is locally a conformal Hermitian norm. For a finite signed measure $\nu$ on $M$ use the normalization
\[
         I_\nu(r)=2\int_1^r \nu(B_F(t))\,\frac{dt}{t}.
\]
These are the actual distance balls of the given metric. No curvature estimate or differentiability of the distance function is needed. A complete metric gives relatively compact balls. The same definition works for an incomplete metric when $\nu$ is finite, since the balls are measurable and increase to $M$.

Let $f:M\to V$ be the restriction of a nonconstant holomorphic map $\widehat f:X\to V$ onto a smooth compact curve of genus $h$. Here compactifiability of \(f\) means extension to this specified \(X\). Write $d=\deg\widehat f$, let $e_x$ be its local degree at $x$, and set $R_f=\sum_{x\in M}(e_x-1)[x]$. Fix a positive smooth area form $\omega$ of total mass one on $V$ and put $T_f=I_{f^*\omega}$. Denote by $N_f(D)$ and $\overline N_f(D)$ the integrals $I_\nu$ of the full and reduced fiber divisors over a reduced divisor $D$ of $q$ points.

\begin{thm}\label{thm:metric-euler}
Put $\gamma=2g-2+s=-\chi(M)$ and $k=2h-2+q$. As $r\to\infty$, the following limits hold for every $F$ and $o$:
\begin{align*}
 \frac{kT_f(r)+N_{R_f}(r)-N_f(r,D)}{2\log r}
   &\longrightarrow\gamma-\sum_{\substack{x\in S\\\widehat f(x)\notin D}}e_x ,\\
 \frac{kT_f(r)-\overline N_f(r,D)}{2\log r}
   &\longrightarrow\gamma-\sum_{\substack{x\in S\\\widehat f(x)\notin D}}e_x
                  -\sum_{\substack{x\in M\\f(x)\notin D}}(e_x-1).
\end{align*}
Write these two limits as $c_1,c_2$. If $k\ge0$, each numerator is at most $2c_i\log r+O(1)$ with its respective $c_i$, for every large $r$. Thus the least signed coefficient valid in either upper estimate, uniformly over the compactifiable maps and reduced boundaries with $k\ge0$, is $\gamma$ in units of $2\log r$. The bounded error may depend on the individual data. The same optimum holds with target fixed to $\PP^1$ and $q$ allowed to range over $q\ge3$.
\end{thm}

\begin{proof}[Proof of Theorem~\ref{thm:metric-euler}]
We first compute the three leading coefficients from masses on $M$.
A finite divisor $Z$ is contained in $B_F(t)$ for all sufficiently
large $t$. Thus $I_{[Z]}(r)=2\deg(Z)\log r+O(1)$. The total mass of
$f^*\omega$ equals $d$, because the removed points have area zero.
By monotone convergence $\int_{B_F(t)}f^*\omega\to d$. Averaging
with $dt/t$ therefore gives
\[
  \lim_{r\to\infty}\frac{T_f(r)}{2\log r}=d,\qquad
  T_f(r)\le 2d\log r\quad(r\ge1).
\]

The full fiber over $D$ has degree $dq$ on $X$. Removing $S$
decreases this degree only at punctures mapping into $D$. By the
Riemann--Hurwitz formula \cite{ForsterRS}, the degree of the
ramification divisor on $X$ equals $2g-2-d(2h-2)$. Consequently
\[
\begin{aligned}
 \deg (f^*D)&=dq-\sum_{\substack{x\in S\\\widehat f(x)\in D}}e_x,\\
 \deg R_f&=2g-2-d(2h-2)-\sum_{x\in S}(e_x-1).
\end{aligned}
\]
Subtracting the first degree from $kd+\deg R_f$ gives the first
limit. Passing to the reduced count removes the ramification over
the points of $D$ in $M$. Thus the second discrepancy differs from
the first by the negative of the ramification over $V\setminus D$
in $M$. For $k\ge0$, substituting the upper bound
$kT_f(r)\le 2kd\log r$ in the same computation gives the two
one-sided estimates with bounded error.

Both sums subtracted from $\gamma$ vanish when $D$ contains $\widehat f(S)$ and all branch values. Such $D$ is finite and may be enlarged to ensure $k\ge0$. In particular a nonconstant meromorphic function on $X$ exists by Riemann--Roch, and for that map to $\PP^1$ one may take $q\ge3$. Thus both normalized discrepancies can equal $\gamma$ in the limit for each fixed source, metric and center. Any smaller uniform coefficient fails.
\end{proof}

\begin{cor}\label{cor:source-euler-iff}
For each fixed $F$ on $M$, the usual scalar ramified and truncated second main inequalities with bounded error at all large radii, simultaneously for all compactifiable nonconstant meromorphic functions on $M$ and all $q\ge3$ distinct values, hold precisely when $\chi(M)\ge0$. Either inequality by itself gives the same equivalence. For $s\ge1$ this amounts to $M$ being the sphere minus one or two points.
\end{cor}
\begin{proof}
If $\gamma\le0$, drop its nonpositive term from Theorem~\ref{thm:metric-euler}. If $\gamma>0$, the choice of values at the end of that proof produces positive normalized discrepancy for both estimates. Even an $o(\log r)$ error fails along every sequence tending to infinity.
\end{proof}

There is also an exact defect calculation for each individual compactifiable scalar function. Define $\delta_f(a)=1-\limsup N_f(r,a)/T_f(r)$ and $\bar\delta_f(a)=1-\limsup\overline N_f(r,a)/T_f(r)$. The limits exist by the preceding degree formulas and
\begin{equation}\label{eq:source-def-exact}
       \sum_{a\in\PP^1}\delta_f(a)
                =\frac1d\sum_{x\in S}e_x,\qquad
       \sum_{a\in\PP^1}\bar\delta_f(a)
                =2+\frac{2g-2+s}{d}.
\end{equation}
Indeed a puncture above $a$ contributes $e_x/d$ to either defect. An interior point over $a$ contributes $(e_x-1)/d$ only to the truncated defect. Riemann--Hurwitz gives the second sum. Both sums have finite support. In particular ordinary and truncated defects can place different restrictions on the same metric surface. For example if $s=1$ the ordinary defect sum is at most one, even when $g\ge1$.

The object $kT_f$ above is the characteristic for the representative $k\omega$ of $c_1(K_V+D)$. If one wants a bounded remainder in the \emph{two-sided} degree asymptotic for every smoothly chosen curvature representative, a natural extra condition is
\[
             \int_M \log^+d_F(o,x)\,\omega_X(x)<\infty
\]
for a smooth positive area form $\omega_X$ on $X$. In fact, for any positive finite measure $\nu$,
\[
 2\nu(M)\log r-I_\nu(r)
    =2\int_M\log\min\{r,\max(1,d_F(o,x))\}\,d\nu(x).
\]
Monotone convergence makes boundedness of this difference equivalent to finiteness of the logarithmic moment for $\nu$. All smooth pulled-back curvature forms from a compactifiable map have total variation bounded by a constant times $\omega_X$, so the moment condition yields the claimed two-sided remainders. The one-sided normalized theorem for $k\ge0$ needs no moment hypothesis. Maps with essential singularities at punctures need a different argument, since their degree on $X$ is unavailable.

\subsubsection{The optimal reduced defect for a harmonic exhaustion}

Let $C$ be a compact connected Riemann surface of genus $g$, let $P$ consist of $s\ge1$ points, and put $Y=C\setminus P$. Fix a normalized parabolic exhaustion \(\sigma\) as in
Proposition~\ref{prop:parabolic-five}. Assume \(\log\sigma\) has a
positive logarithmic pole at each \(p\in P\). In a coordinate \(z\)
centered at \(p\), this means
\(\log\sigma=a_p\log(1/|z|)+v_p(z)\) with \(a_p>0\) and \(v_p\)
harmonic across \(p\). Such exhaustions exist. For example, choose by Riemann--Roch a meromorphic function with poles at every point of $P$ and nowhere else, and use a positive multiple of the logarithm of its modulus near the ends. Smoothly extend across a compact set and normalize the total boundary mass. Write \(\omega=\omega_{\rm FS}\). For this fixed exhaustion we
drop the superscript \(\sigma\) from
\(T_f^\sigma,N_f^\sigma,\overline N_f^\sigma\) as defined before
Proposition~\ref{prop:parabolic-five}. These functions use \(dt/t\)
on the sublevels \(Y(t)\), whereas \(I_\nu\) uses \(2\,dt/t\) on
distance balls. A common factor in a characteristic and its counts
cancels in the defect ratio. For instance, the total reduced defect
means
\[
 \sum_{a\in\PP^1}\bar\delta_f(a)
 =\sup_{\substack{B\subset\PP^1\\ B\ {\rm finite}}}
   \sum_{a\in B}\left(1-\limsup_{R\to\infty}
                    \frac{\overline N_f(R,a)}{T_f(R)}\right).
\]
The ordinary total defect uses \(N_f\) in the same formula.

\begin{thm}\label{thm:v4-finite-harmonic}
Let $\gamma$ be the gonality of $C$, the least degree of a nonconstant meromorphic function on $C$. Over the nonconstant meromorphic functions $f$ on $Y$, the optimal reduced defect bound is
\[
  \sup_f \sum_{a\in\mathbb P^1}\bar\delta_f(a)
     =\max\left\{2,\ 2+\frac{2g-2+s}{\gamma}\right\}.
\]
Consequently the universal reduced defect bound $2$ holds exactly when $\chi(Y)\ge0$. For the ordinary defects the sharp bound is $2$ on every such surface with one or two punctures, in every genus. These assertions hold for every compatible complex Finsler metric when the quantities are taken with the exhaustion specified above.
\end{thm}
\begin{proof}[Proof of Theorem~\ref{thm:v4-finite-harmonic}]
For an extension $h:C\to\PP^1$ of degree $d$, the formulas
\eqref{eq:source-def-exact} hold also for the present exhaustion.
Indeed its sublevels increase to $Y$. The area integral tends to $d$
and the full and reduced finite fiber counts stabilize. Their
logarithmic means have the same limiting ratios as those in the proof
of Theorem~\ref{thm:metric-euler}. In particular the ordinary sum is
$\sum_{p\in P}e_p(h)/d\le s$, and the reduced sum is $2+(2g-2+s)/d$.

Otherwise $f$ has an essential singularity at some end. By the great Picard theorem, all but at most two target values have infinitely many preimages there. The area formula gives $\int_Y f^*\omega=\infty$, whence $T_f(R)/\log R\to\infty$ by monotonicity of the area of $Y(t)$. For large $t$ the level domains have constant Euler characteristic, so the integrated Euler term of \cite[Theorem~3.8]{PaunSibony} is $O(\log R)$. For distinct $a_1,\ldots,a_q$, the excess multiplicities over their reduced fibers are bounded by the ramification divisor. The first main theorem and the ramified estimate of that theorem therefore give
\[
 (q-2)T_f(R)\le\sum_{j=1}^q\overline N_f(R,a_j)
                 +O\bigl(\log R+\log^+ T_f(R)\bigr)
\]
outside a set of finite linear measure. Divide by $T_f(R)$ and take a sequence tending to infinity outside this set. The sum of the unrestricted upper limits of the counting ratios is at least $q-2$. Hence the total reduced defect is at most two.

A map of degree $\gamma$ realizes the asserted upper bound when $2g-2+s\ge0$. For every nonempty $P$, Riemann--Roch supplies a nonconstant meromorphic $H$ with poles only in $P$. The function $\exp H$ on $Y$ has an essential end and omits $0$ and $\infty$. Both its total defects equal two. This also proves attainment when $2g-2+s<0$, and, together with the ordinary defect formula, proves the assertion for $s\le2$.
\end{proof}

\subsubsection{The marked points and the ordinary defect}

Retain the hypotheses and the characteristic of Theorem~\ref{thm:v4-finite-harmonic}. By its proof the universal ordinary defect bound $2$ holds on a fixed $C\setminus P$ precisely when
\[
              \sum_{p\in P} e_p(h)\le 2\deg h
           \qquad\hbox{for every nonconstant }h:C\to\mathbb P^1.
\]
The following result describes exactly how much of this condition can be read from the genus and the number of punctures. A pointed curve here consists of a compact curve \(C\) and its
distinct marked points \(P\). After ordering the \(s\) marks,
\(\mathcal M_{g,s}\) denotes the moduli space of their isomorphism
classes for genus \(g\) in the stable range \(2g-2+s>0\) used in the
dimension argument below. By \emph{very general} we mean outside a
countable union of proper closed algebraic subsets of that space.

\begin{thm}\label{thm:v4-ordinary-ends}
If $s\le2$, every pointed curve of genus $g$ satisfies the universal ordinary defect bound $2$. If $s\ge g+3$, every pointed curve of genus $g$ violates that bound. In the intermediate range $3\le s\le g+2$, a very general pointed curve satisfies the bound and there are pointed curves of the same genus which violate it.
\end{thm}
\begin{proof}[Proof of Theorem~\ref{thm:v4-ordinary-ends}]
The case $s\le2$ follows from Theorem~\ref{thm:v4-finite-harmonic}. Given $s\ge g+3$, choose distinct $p,q\in P$ and an integer $n>g$. Riemann--Roch gives
\[
             \ell\bigl(np-(n-g)q\bigr)\ge1 .
\]
For a divisor \(B\) on \(C\), \(\ell(B)=\dim H^0(C,\cO_C(B))\),
the dimension of the space of meromorphic functions \(h\) satisfying
\(\operatorname{div}(h)+B\ge0\), together with the zero function.
A nonzero member \(h\) of the space just obtained vanishes at \(q\), hence is nonconstant. It has a unique pole at $p$, of order $D=\deg h\le n$, and $e_q(h)\ge n-g$. Consequently
\[
        \sum_{x\in P}e_x(h)\ge D+n-g+s-2>2D .
\]

In the intermediate range $g\ge1$. A double cover of the sphere branched at $2g+2$ distinct points has genus $g$. Mark three of its ramification points and any other $s-3$ distinct points. The three marked ramification indices already sum to six, giving an ordinary defect sum greater than two.

For the very general assertion, suppose that a degree $d$ map $h$ satisfies $\sum_{p\in P}e_p(h)\ge2d+1$. By Riemann--Hurwitz the ramification order outside $P$ is at most $2g+s-3$. The union of the branch values with $h(P)$ thus has at most $2g+2s-3$ elements. It contains at least three points, since two fibers can account for at most $2d-2$ units of ramification. After dividing by fractional linear transformations, configurations of these target points have dimension at most $2g+2s-6$. Over a fixed configuration there are only finitely many degree $d$ covers up to isomorphism, since their monodromies are homomorphisms from a finitely generated group to the finite symmetric group. The marks also have finitely many choices in the specified fibers. For each degree and fixed discrete data these covers form an algebraic Hurwitz family \cite{Hurwitz}, so the closure of its image in $\mathcal M_{g,s}$ has dimension at most $2g+2s-6$. This is strictly smaller than $3g-3+s$ when $s\le g+2$. Taking the countable union over degrees and discrete data proves the assertion.
\end{proof}

One can also give the sharp ordinary constant uniform over \emph{all} curves of a fixed topological type. For $g=0$ it is $\max(2,s)$, by the identity map of the sphere and the exponential example above. For $g\ge1$ it is
\[
        \max\left(2,\ \min\left\{s,\ 2+\frac{2g-2+s}{2}\right\}\right).
\]
Indeed every degree is at least two and the ordinary sum is bounded by both $s$ and the reduced sum for extending functions. To attain the bound for extending functions, use a double cover with $2g+2$ simple branch values and mark as many ramification points as the size of $P$ permits. Any remaining marks can be placed at unramified points. The sum of the marked indices divided by two is then exactly the displayed inner minimum. For functions with an essential end the sharp bound is two.

\subsubsection{A classification for open Riemann surfaces}\label{sec:curve-class}
Let $Y$ be an open connected Riemann surface. We use normalized parabolic exhaustions as defined before
Proposition~\ref{prop:parabolic-five}. The genus of an open surface is
the supremum of the genera of its relatively compact connected
subsurfaces with smooth boundary. Use the harmonic exhaustion characteristic and reduced counting function of Theorem~\ref{thm:v4-finite-harmonic}, with a positive area form $\omega$ of integral one on the target curve $V$. For a line bundle $L$ on $V$, one can choose a metric of curvature $(\deg L)\omega$. Changing the metric alters the characteristic by $O(1)$ by the parabolic Jensen formula. Thus the inequality in question on curves takes the form
\begin{equation}\label{eq:curves-universal}
 (2g(V)-2+\# D)T_f(r)\le\overline N_f(r,D)+o(T_f(r)).
\end{equation}
It is required for all nonconstant holomorphic $f:Y\to V$ and all finite reduced $D\subset V$, outside a set of finite linear measure depending on the data.

\begin{thm}\label{thm:curve}
Suppose that $Y$ has finite genus or admits a finite surjective holomorphic map to $\C$. The following conditions are equivalent.
\begin{itemize}
\item[\textup{(i)}] Some normalized parabolic exhaustion satisfies \eqref{eq:curves-universal} for all the stated data.
\item[\textup{(ii)}] A normalized parabolic exhaustion exists and every such exhaustion satisfies the same assertion.
\item[\textup{(iii)}] $Y$ is biholomorphic to $\C$ or $\C^*$.
\end{itemize}
The same equivalences hold if only the target $\PP^1$ is tested. If $Y=X\setminus E$ with $X$ a compact Riemann surface and $E$ a nonempty finite set, the numerical condition is $\deg K_X(E)=2g(X)-2+\#E\le0$.
\end{thm}
\begin{proof}[Proof of Theorem~\ref{thm:curve}]
We first reduce the target to the sphere. Fix an exhaustion and
suppose that its estimate holds with target $\PP^1$. Choose a finite meromorphic function $h:V\to\PP^1$ of degree $k$. Enlarge the union of its branch values and $h(D)$ to a finite set $B$ with at least three elements. Apply the sphere inequality to $h\circ f$ and $B$. The characteristic of the composite is $kT_f+O(1)$ by Jensen's formula. Each point of $h^{-1}(B)\setminus D$ contributes at most $T_f+O(1)$ by the first main theorem. Since $B$ contains every branch value, Riemann--Hurwitz gives $\#h^{-1}(B)=k(\#B-2)-(2g(V)-2)$. Subtracting the contributions of the extra points gives \eqref{eq:curves-universal}. Here $T_f\to\infty$ because a fixed relatively compact open set already has positive pullback area.

We prove \textup{(i)}$\Rightarrow$\textup{(iii)} for each of the
two source hypotheses. Suppose first that $Y$ has finite genus. By the compact continuation theorem \cite[Lemma~3]{Mori}, $Y$ is a domain in a compact curve $X$ of the same genus. The inclusion $j:Y\hookrightarrow X$ omits $X\setminus Y$. For every finite $D\subset X\setminus Y$, \eqref{eq:curves-universal} gives $2g(X)-2+\#D\le0$. The complement is nonempty. Thus $g(X)=0$ and the complement consists of one or two points. This proves \textup{(iii)}.

Alternatively suppose $Y$ admits a finite surjective holomorphic map $\pi:Y\to\C$ of degree $k$, allowing infinitely many branch values. With $f=\pi$ viewed as a map to $\PP^1$, the total spherical area is $k$. Monotone convergence gives $T_\pi(r)/\log r\to k$ for the chosen exhaustion. For each finite set $S\subset\C$, write $b(S)=\sum_{\pi(y)\in S}(e_y-1)$, where $e_y$ is the local degree. The reduced inverse image of $S\cup\{\infty\}$ has $k\#S-b(S)$ points. By \eqref{eq:curves-universal} we have $b(S)\le k$. In particular the total affine ramification $b$ is finite and $b\le k$. Over a punctured neighborhood of infinity the cover is now unbranched. Each component there is a punctured disk with covering map of the form $u\mapsto u^e$ in a coordinate at infinity. Filling those punctures produces a compact curve $X$, a set $E=X\setminus Y$ and an extension $X\to\PP^1$ of degree $k$. Its ramification over infinity is $k-\#E$. Riemann--Hurwitz gives $2g(X)-2+\#E=b-k\le0$, again proving \textup{(iii)}.

To prove \textup{(iii)}$\Rightarrow$\textup{(ii)}, suppose that
\textup{(iii)} holds. Write $Y=\PP^1\setminus E$,
where $1\le\#E\le2$. Choosing $\log\sigma$ to be a positive multiple
of $\log(1/|u|)$ near each puncture, and smoothing in a compact set,
gives a normalized parabolic exhaustion. Let $\sigma$ now be any such
exhaustion. The positive harmonic function $\log\sigma$ on a punctured
disk is $a\log(1/|u|)$ plus a harmonic function on the whole disk.
Properness gives $a>0$. In particular, the exhaustion has the ends
used in Theorem~\ref{thm:v4-finite-harmonic}.

For a nonconstant $f:Y\to\PP^1$ with an essential end, the estimate
in the proof of that theorem has error $O(\log r+\log^+T_f)$, and
$T_f/\log r\to\infty$. This proves \eqref{eq:curves-universal} for $f$.
If $f$ extends with degree $d$, let $q\ge3$ and count its distinct
preimages of the $q$ prescribed values. Riemann--Hurwitz and removal
of the punctures give at least $dq-(2d-2)-\#E\ge d(q-2)$ points in $Y$.
All these points lie in $Y(t)$ for large $t$, whereas $T_f(r)\le d\log r+O(1)$.
This proves the desired inequality with bounded error. For $q\le2$ it follows
directly from $\overline N_f\ge0$. The reduction to the sphere at the
beginning of the proof now proves \textup{(ii)}, and \textup{(ii)}
implies \textup{(i)}.
\end{proof}

\subsubsection{Unbounded defect sums for complete metrics on the plane}
\label{sec:spiked-plane}
On a curve write $B_F(t)=\{z:d_F(0,z)<t\}$. Let $n_a(t)$ count the preimages of $a$ in $B_F(t)$ with multiplicities. For the unit-mass Fubini--Study form $\omega$ on $\PP^1$, take
\[
 T_f(r)=2\int_1^r\left(\int_{B_F(t)}f^*\omega\right)\frac{dt}{t},
 \qquad
 N_f(r,a)=2\int_1^r n_a(t)\frac{dt}{t}.
\]
The following example uses the prescribed radial weight \(dt/t\)
on the distance balls. For a conformal norm \(F(z,v)=\lambda(z)|v|\)
in a coordinate \(z=x+iy\), \(\operatorname{Area}_F\) is the measure
\(\lambda^2\,dx\,dy\) and \(K_F=-\lambda^{-2}
(\partial_x^2+\partial_y^2)\log\lambda\) is the Gaussian curvature.
The measure \(f^*\omega\) in \(T_f\) is the pullback area of the target.

\begin{thm}\label{thm:spiked-plane}
For each integer $p\ge1$ there is a smooth complete complex Finsler metric $F$ on $\mathbb C$, with $|K_F|\le1$ and
\[
             c t^2\le \operatorname{Area}_F(B_F(t))\le C t^2
             \qquad(t\ \hbox{large}),
\]
such that $f(z)=e^z$ has ordinary and truncated defect one at $0$, $\infty$, and every $p$-th root of unity. Consequently there is no finite bound for the defect sum over this class of metrics. The corresponding uncorrected truncated second main inequality fails already for the three values $0,1,\infty$, even with an $o(T_f)$ error outside an exceptional set of radii of finite measure.
\end{thm}

\begin{proof}[Proof of Theorem~\ref{thm:spiked-plane}]
The points above the $p$-th roots of unity lie on the imaginary
axis. We increase the distance to these points and retain a strip
of Euclidean metric on which the spherical area grows linearly.
Center disks at $a_n=2\pi i n/p$, where $n$ runs through the nonzero integers. Choose their common radius $b>0$ smaller than both $1/8$ and $\pi/(4p)$. The disks $U_n=\{|z-a_n|<b\}$ are disjoint and miss $0$. Outside their union take the Euclidean norm. In $U_n$ put $\rho=|z-a_n|$, $F(z,v)=\lambda_n(\rho)|v|$, and choose
\[
       \epsilon_n=\frac b4\exp\big(-(e^{|n|}+1)/b\big).
\]
For $2\epsilon_n\le\rho\le b/2$ take $\lambda_n=b/\rho$. For $\rho\le2\epsilon_n$ take
$\lambda_n=(b/\epsilon_n)h(\rho/\epsilon_n)$, where $h$ is smooth and positive on $[0,2]$, constant near zero, at least $1/2$, and equal to $1/u$ near $u=2$. On $b/2\le\rho\le b$ use a fixed smooth factor at least one, equal to $b/\rho$ near $b/2$ and equal to one near $b$. This defines a smooth norm on $\mathbb C$ since the disks are locally finite. It dominates the Euclidean norm. Every closed metric ball is therefore bounded in the Euclidean metric and closed in the common topology, hence compact. In particular $F$ is complete.

On the middle annulus the change of radius $s=b\log((b/2)/\rho)$ gives the Riemannian metric $ds^2+b^2d\theta^2$. Its length in the $s$ direction is
\[
            b\log\frac{b}{4\epsilon_n}=e^{|n|}+1 .
\]
Every curve from $0$ to $a_n$ crosses the whole annulus, so $d_F(0,a_n)\ge e^{|n|}$. For every $p$-th root $\zeta$ of unity the simple $\zeta$-points of $f$ lie among these $a_n$ and $0$. Thus their number in $B_F(t)$ is at most $1+2\log t$ for $t\ge1$, and $N_f(r,\zeta)=O((\log r)^2)$.

Write $z=x+iy$. For $1\le x\le2$, the horizontal segment from $0$ to $x$ and the vertical segment from $x$ to $x+iy$ both avoid all the disks. Hence the part of this strip with $|y|<t-2$ lies in $B_F(t)$. There
\[
       f^*\omega=
       \frac{e^{2x}}{\pi(1+e^{2x})^2}\,dx\,dy
\]
has density bounded below on the strip. The integral over $B_F(t)$ is at least $c_1t$ for large $t$, so $T_f(r)\ge c_2r$ for large $r$. Since $f$ omits $0$ and $\infty$, these estimates give the stated defects. For $D=\{0,1,\infty\}$ the quotient $\overline N_f(r,D)/T_f(r)$ tends to zero as $r\to\infty$.

It remains to check the geometry of $F$. Its Gaussian curvature is zero on every middle annulus. The outer collars are isometric. On the inner cap the coordinates $u=(z-a_n)/\epsilon_n$ give the single fixed smooth metric $b^2h(|u|)^2|du|^2$ on $|u|\le2$. Thus $|K_F|$ is bounded independently of $n$. To estimate area, $B_F(t)$ is contained in the Euclidean disk of radius $t$, and so meets only $O(1+t)$ of the $U_n$. Its portion of any middle annulus lies at $s<t$, since every path from $0$ first crosses the outer circle of that annulus before reaching depth $s$. This portion has area at most $2\pi b t$. Each cap and each outer collar has uniformly bounded area. Adding the Euclidean area outside the disks proves the required upper bound. For the lower bound the rectangle $2\le x\le t/4$, $|y|\le t/4$ lies inside $B_F(t)$ by the same two-segment path and has Euclidean metric there.

Finally replace the norm $F$ by $A F$ with a constant $A\ge1$ large enough that $A^{-2}\sup|K_F|\le1$. The new ball of radius $t$ is the old ball of radius $t/A$, and its area is $A^2$ times its old area. The two area estimates persist. The counting and characteristic integrals at radius $r$ become the old ones at $r/A$ up to additive constants from the lower endpoint. This preserves every defect above. Changing to another fixed center shifts the ball inclusions by at most its distance from zero, so the same counting and area estimates give the same full defects there.
\end{proof}

\subsection{A fixed meromorphic function and variable distance balls}
\label{sec:arb-all}

Fix the center \(o\). On a Riemann surface the factor
\((dd^cG)^{m-1}\) in \eqref{eq:char} equals one. Hence the integral
uses the area or the number of preimages in \(B_F(o,t)\), averaged
against \(2\,dt/t\), even when \(d_F(o,\cdot)\) has a cut locus.
We first fix a meromorphic function and allow every smooth complete
conformal metric. We then restrict the metrics on the plane to those
invariant under rotations and determine what this restriction does to
the reduced defect.

\subsubsection{Total area and the number of distinct preimages}
\label{sec:arb-curve-metrics}
Let $Y$ be a connected open Riemann surface, fix $o\in Y$ and let
$f:Y\to\PP^1$ be nonconstant and meromorphic. Fix the Fubini--Study
area form $\omega$ of total mass one. For a smooth complete conformal
metric $F$ write $B_F(t)=\{y:d_F(o,y)<t\}$. For a finite set
$D\subset\PP^1$ of $q\ge3$ distinct points put
\[
 T_f^F(r)=2\int_1^r\!\left(\int_{B_F(t)} f^*\omega\right)\frac{dt}{t},
 \qquad
 \overline N_f^F(r,D)
     =2\int_1^r\#\bigl(f^{-1}(D)\cap B_F(t)\bigr)\frac{dt}{t}.
\]
We keep the area form fixed as $F$ varies. The two quantities
\[
        A_f=\int_Y f^*\omega,\qquad L_f(D)=\#f^{-1}(D)
\]
may be infinite. The count in $L_f(D)$ uses distinct points.

\begin{thm}\label{thm:arb-fixed-map}
For the fixed $Y,o,f,D$ the following conditions are equivalent.
\begin{enumerate}
\item[\textup{(i)}] For every smooth complete conformal metric $F$,
\[
 (q-2)T_f^F(r)\le \overline N_f^F(r,D)+o(T_f^F(r))
\]
outside a set of radii of finite linear measure.
\item[\textup{(ii)}] For every such $F$ there is a constant $C$ such that
$(q-2)T_f^F(r)\le\overline N_f^F(r,D)+C$ for all sufficiently large $r$.
\item[\textup{(iii)}] $A_f<\infty$ and $L_f(D)\ge(q-2)A_f$.
\end{enumerate}
The exceptional set and the constant may depend on the data. If
$A_f=\infty$, one can choose $F$ so that even
$N_f^F(r,D)/T_f^F(r)\to0$ along all radii for every center in $Y$
with this same metric. Here $N_f^F$ counts each preimage with its
local multiplicity.
\end{thm}
\begin{proof}[Proof of Theorem~\ref{thm:arb-fixed-map}]
We first compute the limits used in both implications. The balls
\(B_F(t)\) increase to \(Y\), so their pullback areas increase to
\(A_f\) and their reduced counts increase to \(L_f(D)\). If
\(u(t)\) increases to \(a\in[0,\infty]\), its average
\((\log r)^{-1}\int_1^r u(t)\,dt/t\) tends to \(a\): for a fixed
\(s>1\) the contribution from \([1,s]\) tends to zero, while on
\([s,r]\) one has \(u(t)\ge u(s)\). The upper bound is immediate
when \(a\) is finite. Applying this to the two functions gives
\begin{equation}\label{eq:arb-limits}
 \frac{T_f^F(r)}{2\log r}\longrightarrow A_f,\qquad
 \frac{\overline N_f^F(r,D)}{2\log r}\longrightarrow L_f(D).
\end{equation}
Since \(f\) is nonconstant, \(A_f>0\) and \(T_f^F\to\infty\).

\smallskip\noindent\emph{The finite-area case.}
Suppose first \(A_f<\infty\).
Then $T_f^F(r)\le2A_f\log r$. If $L_f(D)$ is finite, the whole fiber
set eventually lies in $B_F(t)$, giving
$\overline N_f^F(r,D)=2L_f(D)\log r+O(1)$. This proves
\textup{(ii)} when $L_f(D)\ge(q-2)A_f$, including equality. If
$L_f(D)=\infty$, \eqref{eq:arb-limits} gives \textup{(ii)} as well.
When $L_f(D)<(q-2)A_f$, the discrepancy divided by $T_f^F$ tends to
the positive number $q-2-L_f(D)/A_f$ for each $F$.

\smallskip\noindent\emph{The infinite-area case.}
We construct a complete metric for which (i) fails. If \(f^{-1}(D)\)
is finite, its total
multiplicity is finite. Thus $N_f^F(r,D)=O(\log r)$, and
\eqref{eq:arb-limits} gives the last assertion for every $F$.
Otherwise enumerate $f^{-1}(D)\setminus\{o\}=\{y_1,y_2,\ldots\}$.
This set is closed and discrete away from $o$ and has no accumulation
at $o$. Choose a smooth complete conformal metric $F_0$ on $Y$.
Such a metric can be obtained by multiplying a smooth Hermitian norm by
a smooth factor at least one which also bounds the dual norm of the
differential of a smooth proper exhaustion. Escape to infinity then
has infinite length.

Choose disjoint coordinate disks $U_j\ni y_j$ with disjoint compact
closures missing $o$, such that the family is locally finite and
$\int_{U_j}f^*\omega<2^{-j}$. This is possible by discreteness and
smoothness of the pullback area form. We may take each disk inside the
$F_0$-ball of radius one about $y_j$ to ensure local finiteness.
The complement of the closed disks is connected. Indeed, a path
joining two exterior points meets only finitely many disks, and
each can be bypassed in a thin exterior collar disjoint from the
others. This open complement has infinite pullback area, since
the disks have total pullback area at most one and their circles
have zero area. Let $m_j$ be the multiplicity at $y_j$ and let $m_o$
be the multiplicity at $o$ if $f(o)\in D$, with $m_o=0$ otherwise.
Put $b_n=m_o+\sum_{j=1}^n m_j$. For each $n$ choose a compact subset
$K_n$ of the complement with $\int_{K_n}f^*\omega\ge n^2(1+b_n)$.
All of $K_n$ can be reached from $o$ within some finite $F_0$-length
while remaining in the complement. In fact its intrinsic path distance
from $o$ is locally bounded and $K_n$ is compact. Choose
$R_n\uparrow\infty$ so that the bound for $K_n$ is less than $R_n/2$.

Multiply $F_0$ in each $U_j$ by a smooth factor at least one, equal
to one near its boundary, so that any path from outside $U_j$ to
$y_j$ has length at least $2R_j$. To do so take a smaller closed
coordinate disk about $y_j$ in $U_j$. Its boundary has positive
$F_0$-distance from $y_j$. A sufficiently large constant factor
on this smaller disk gives the required lower bound on the last
part of each path. Local finiteness gives a smooth metric $F$ on $Y$,
and $F\ge F_0$ preserves completeness. The exterior paths to $K_n$
retain their lengths. For another center $p$ put $c_p=d_F(o,p)$.
For large $n$ we have $R_n>2c_p$. If $R_n\le t<R_{n+1}$, the ball
$B_F(p,t)$ contains $K_n$, since $c_p+R_n/2<t$. It misses every
$y_j$ with $j>n$, since $2R_j-c_p>R_{n+1}$. It follows that
\[
     \int_{B_F(p,t)} f^*\omega\ge n^2(1+b_n),\qquad
     \sum_{y\in f^{-1}(D)\cap B_F(p,t)}\operatorname{mult}_y(f^*D)\le b_n .
\]
In particular, on \(R_n\le t<R_{n+1}\) the full count divided
by the area is at most \(n^{-2}\). Given \(\epsilon>0\), take \(n_0\)
such that this ratio is at most \(\epsilon\) on \(t\ge R_{n_0}\).
The part of the integrated count up to \(R_{n_0}\) is fixed. On
the remaining interval it is bounded by \(\epsilon T_f^F(r)\).
Division by \(T_f^F(r)\) and passage to the limit give
\(N_f^F(r,D)/T_f^F(r)\to0\). The reduced count is bounded by the full count.
Thus \textup{(i)} fails when $A_f=\infty$. Finally
\textup{(ii)} implies \textup{(i)} because $T_f^F\to\infty$.
\end{proof}

\begin{cor}\label{cor:arb-all-values}
For a fixed $f$ the assertions of Theorem~\ref{thm:arb-fixed-map}
hold for every finite $D$ with $\#D\ge3$ precisely when $A_f<\infty$ and
\[
   \sum_{a\in\PP^1}
     \left(1-\frac{\# f^{-1}(a)}{A_f}\right)_+\le2 .
\]
Here $x_+=\max(x,0)$, an infinite fiber contributes zero, and
the sum means the supremum over finite subsums. The condition applies
at every center.
\end{cor}
\begin{proof}[Proof of Corollary~\ref{cor:arb-all-values}]
For finite $A_f$, condition \textup{(iii)} of
Theorem~\ref{thm:arb-fixed-map} says that the sum of
$1-\#f^{-1}(a)/A_f$ over $D$ is at most two, with the bound automatic
if one fiber is infinite. Take finite subsets of the values with
positive summands. Subsets of cardinality at most two already satisfy
the bound since each summand is at most one. This proves the equivalence.
Both the area and the cardinalities are independent of $o$.
\end{proof}

\begin{cor}\label{cor:arb-punctures}
Let $Y=X\setminus S$, where $X$ is a compact connected Riemann surface
of genus $g$ and $S$ consists of $s\ge1$ points. For a fixed nonconstant
meromorphic $f:Y\to\PP^1$, the truncated second main inequality
holds for every smooth complete conformal metric and every finite $D$
with $\#D\ge3$ if and only if $f$ extends meromorphically to $X$ and
$2g-2+s\le0$. In particular, if $f$ has an essential singularity at a
puncture, every prescribed such $D$ admits a complete metric for which
$N_f^F(r,D)/T_f^F(r)\to0$.
\end{cor}
\begin{proof}[Proof of Corollary~\ref{cor:arb-punctures}]
At an essential singularity all but at most two values have infinitely
many preimages by the great Picard theorem. The area formula, which
integrates the multiplicity of $f$ against $\omega$, gives
$A_f=\infty$. Otherwise the extension $\widehat f$ has degree $d$ and
$A_f=d$. For each value $a$, the number
$d-\#f^{-1}(a)$ equals the total ramification over $a$ on $X$ plus
the number of punctures over $a$. Riemann--Hurwitz therefore gives
\[
     \sum_a\left(1-\frac{\#f^{-1}(a)}d\right)_+
           =\frac{2d+2g-2+s}{d}.
\]
Apply Corollary~\ref{cor:arb-all-values}.
\end{proof}

\begin{cor}\label{cor:arb-no-universal-surface}
On every connected open Riemann surface $Y$ there exists a holomorphic
function $f:Y\to\C$ which admits no meromorphic extension to any
compact Riemann surface containing $Y$ as a domain. For this same $f$,
each finite set $D$ of $q\ge3$ distinct spherical values admits a
smooth complete conformal metric $F$ with $N_f^F(r,D)/T_f^F(r)\to0$
along all radii for every center. Consequently no such
surface satisfies the uncorrected distance-ball second main theorem
simultaneously for every complete conformal metric and every
nonextendible meromorphic function.
\end{cor}
\begin{proof}[Proof of Corollary~\ref{cor:arb-no-universal-surface}]
We construct $f$ whose fiber over each $a$ with $|a|<1$ is infinite.
A compact subset of $Y$ is called Runge if its complement has no
relatively compact component. Fix an exhaustion of $Y$ by nested
Runge compact sets with interiors covering $Y$. Such an exhaustion
is obtained from relatively compact smoothly bounded domains by
filling in their relatively compact complementary components.
Choose one of these compact sets as $H_1$. Having chosen $H_j$, take
a small closed coordinate disk $P_j$ in $Y\setminus H_j$, and let
$\zeta_j$ be a coordinate identifying it with $\{|\zeta_j|\le1\}$.
The union $H_j\cup P_j$ is Runge. Removing the disk from its ambient
complementary component leaves that component connected, by detouring
paths around the disk in an exterior collar, and leaves points escaping
every compact subset of $Y$. Choose $H_{j+1}$ farther along the
exhaustion with $H_j\cup P_j\subset\operatorname{int}H_{j+1}$.
The disks are pairwise disjoint.

Set $f_0=0$ and take positive $\varepsilon_j$ with
$\sum_j\varepsilon_j<1/2$. Apply the Behnke--Stein Runge theorem
\cite{RungeOpenRS} to the function equal to $f_{j-1}$ near $H_j$
and to $2\zeta_j$ near $P_j$. It gives a holomorphic function
$f_j$ on $Y$ whose uniform errors on these two sets are both less
than $\varepsilon_j$. On each fixed $H_k$ the successive corrections
are summable, so $f_j$ converges locally uniformly to a holomorphic
function $f$ on $Y$. On $P_j$ it satisfies
$|f-2\zeta_j|\le\sum_{l\ge j}\varepsilon_l<1/2$.
For $|a|<1$ one has $|2\zeta_j-a|>1$ on $\partial P_j$.
Rouch\'e's theorem gives a preimage of $a$ inside every $P_j$.
In particular $f$ is nonconstant. A nonconstant meromorphic
function on a compact Riemann surface has finite fibers, which
excludes every asserted compact extension. The area formula gives
$A_f=\infty$ by integration of the multiplicity over the unit disk.
The last assertion of Theorem~\ref{thm:arb-fixed-map} now applies
to this function for each prescribed $D$, simultaneously for all centers.
\end{proof}

\begin{exa}\label{exa:arb-annulus}
One complete metric on $\C$ gives the same infinite-area obstruction
for a whole annulus of values. Choose a smooth $0\le\chi\le1$ on
$\mathbb R$ equal to one for $|x|\le1$ and zero for $|x|\ge2$, and set
\[
 F(x+iy,v)=\bigl(1+\chi(x)\exp\sqrt{1+y^2}\bigr)|v|,
 \qquad f(z)=e^z,\qquad o=0.
\]
This smooth metric dominates the Euclidean norm and is complete.
For $|x|\le1/2$ and $|y|\ge1$, any path from $0$ to $x+iy$ must
traverse Euclidean length at least $1/4$ after its last entrance into
the disk of radius $1/4$ about the endpoint. There the conformal
factor is at least $e^{|y|-1/4}$. Thus $d_F(0,x+iy)\ge c e^{|y|}$.
For each $e^{-1/2}\le |a|\le e^{1/2}$ the simple $a$-points have
real part $\log|a|$ and imaginary parts spaced by $2\pi$. Their number
in $B_F(t)$ is $O(1+\log t)$ and $N_f^F(r,a)=O((\log r)^2)$.
In the strip $3\le x\le4$ the metric is Euclidean. Reach $x$ along the
real axis at a uniformly bounded cost and then reach $x+iy$ at
additional cost $|y|$. The pullback spherical area has density
$e^{2x}/(\pi(1+e^{2x})^2)$ there, bounded below by a positive constant.
Hence $T_f^F(r)\ge c' r$ for all large $r$. Every value of the stated
annulus has both ordinary and truncated defect one, as do the two
omitted values $0$ and $\infty$.
\end{exa}

\begin{exa}\label{exa:arb-natural-boundary}
There is also a counterexample which is singular at every boundary
point in the original coordinate. On the unit disk $\mathbb D$ let
\[
                 g(z)=\sum_{n=1}^{\infty}2^{-n}z^{4^n}.
\]
It is holomorphic and $|g|<1$. If $\zeta$ is a root of unity of order
a power of two, then $\zeta^{4^n}=1$ for all sufficiently large $n$.
Consequently $\operatorname{Re}(\zeta g'(t\zeta))\to+\infty$ as
$t\uparrow1$. Indeed the corresponding tail is the positive sum
$\sum 2^n t^{4^n-1}$ and its limit is infinite. No holomorphic
extension exists at $\zeta$, and boundedness excludes a pole.
Such $\zeta$ are dense on the unit circle. Meromorphic continuation
through any boundary arc would therefore give a contradiction.

Orthogonality of the monomials gives
\[
 \int_{\mathbb D}|g'(z)|^2\,dx\,dy
                =\pi\sum_{n\ge1}4^n\,2^{-2n}=\infty.
\]
Since $|g|<1$, the spherical area is infinite as well. On a compact
Riemann surface the total spherical area of a meromorphic function is
its finite degree. Hence $g$ cannot extend meromorphically to any
compact Riemann surface containing $\mathbb D$ as a domain, even
if a different embedding is allowed. For $D=\{2,3,\infty\}$, on
every complete conformal metric the counting function vanishes and
$T_g^F(r)/\log r\to\infty$ by \eqref{eq:arb-limits}. Here a single
map defeats every metric.

The same example distinguishes the five-value question. The functions
$g$ and $-g$ have the same nonempty zero set and both omit $2,3,4$
and $\infty$. They are distinct and neither extends across any
boundary arc. On a compact curve with finitely many punctures,
Proposition~\ref{prop:v4-finite-test} proves equality for any pair
sharing five values when at least one member has an essential
singularity at a puncture. These sharing statements use only the
reduced fibers.
\end{exa}

\subsubsection{Changing the rotational metric on the plane}
Let $f:\mathbb C\to\mathbb P^1$ be meromorphic. Write $A(s)$ for the
Fubini--Study area of $|z|<s$ counted by $f$, with total area of the
sphere equal to one. Write $n_a(s)$ and $\bar n_a(s)$ for the number
of preimages of $a$ in this open disk with and without multiplicities,
respectively. In this subsection suppose $A(s)\to\infty$.

Let $F=\lambda(|z|)|dz|$ be a smooth complete rotational metric on
$\mathbb C$, centered at zero. The distance from zero to $|z|=s$ is
$R(s)=\int_0^s\lambda(t)\,dt$, by radial projection and the radial
segment. Put $w(s)=R'(s)/R(s)$ for $s\ge1$. At distance radius $R(s)$,
the original radial characteristic and counts with weight $dr/r$ are,
up to a common factor and choice of lower endpoint,
\[
 T_w(s)=\int_1^s A(t)w(t)\,dt,\qquad
 \overline N_{w,a}(s)=\int_1^s\bar n_a(t)w(t)\,dt .
\]
The expression \(N_{w,a}\) uses \(n_a\). Here the weight arises
from the substitution \(dr/r=R'(s)\,ds/R(s)\). Every smooth positive tail weight
with $\int^\infty w=\infty$ occurs in this way. Indeed one may take
$R(s)=s$ near zero, interpolate $w$ positively with $1/s$, and solve
$R'=wR$ thereafter. The resulting smooth conformal metric has
$\lambda=R'$ and is complete because $R(s)\to\infty$.

\begin{thm}\label{arb-rad-criterion}
Fix $q\ge3$ distinct points $a_1,\dots,a_q$ of the sphere and a
meromorphic $f$ with infinite spherical area. The following assertions
are equivalent.
\begin{enumerate}
\item For every smooth complete rotational metric the truncated
inequality holds with error $o(T_w)$ at all sufficiently large
distance radii.
\item For every smooth complete rotational metric there is a sequence
$s_k\to\infty$ along which
$(q-2)T_w(s_k)\le\sum_j\overline N_{w,a_j}(s_k)+o(T_w(s_k))$.
\item For every such metric the reduced defects at these values have
sum at most two, where
$\bar\delta_{w}(a)=1-\limsup_{s\to\infty}\overline N_{w,a}(s)/T_w(s)$.
\item The ordinary coordinate disks satisfy
\[
       \liminf_{s\to\infty}\frac{\sum_{j=1}^{q}\bar n_{a_j}(s)}{A(s)}
                   \ \ge\ q-2 .
\]
\end{enumerate}
The same equivalence holds if a set of finite linear measure in the
distance variable is discarded in the first assertion, and also if
fibers are counted with multiplicity throughout.
\end{thm}
\begin{proof}[Proof of Theorem~\ref{arb-rad-criterion}]
Since $\int^\infty w=\infty$ and $A(s)\to\infty$, also $T_w(s)\to\infty$.
If the pointwise lower bound in the last assertion holds, for each $\varepsilon>0$ the numerator
is at least $(q-2-\varepsilon)A(s)$ at all sufficiently large $s$.
Positive integration gives
$\liminf_s\sum_j\overline N_{w,a_j}(s)/T_w(s)\ge q-2$ for every $w$.
The first assertion follows, and it gives the sequence in the second
even if a set of finite linear measure in the distance variable is
first discarded. Taking upper limits of the individual counting ratios
along the sequence gives the third assertion.

For the converse, we construct one weight that violates the third
assertion. If the last assertion fails, some sequence $t_k\to\infty$ has the
sum of the nonnegative ratios uniformly below $q-2$. Taking a
subsequence, each $\bar n_{a_j}(t_k)/A(t_k)$ tends to a number $c_j$,
with $\sum c_j<q-2$. Choose disjoint intervals immediately to the
left of $t_k$ on which every ratio differs from $c_j$ by a quantity
tending uniformly to zero as $k\to\infty$. The counts on open disks
are locally constant from the left, and $A$ is continuous. Choose a
smooth positive density $w_0$ whose integral against
$1+A+\sum_j\bar n_{a_j}$ on $[1,\infty)$ is finite. Such a density
is obtained by taking sufficiently small positive coefficients in a
smooth partition of unity subordinate to bounded intervals. Add to
$w_0$ a nonnegative smooth bump of integral one in each selected
interval. The resulting tail weight $w$ has divergent integral.
Its baseline contributions to all the integrals are bounded. On the
bumps the cumulative area integral diverges, and the integrand
$\bar n_{a_j}-c_j A$ is $o(A)$ on the tail of their union. Consequently
$\overline N_{w,a_j}/T_w\to c_j$ at all radii, including radii inside
a bump. This contradicts the defect bound. The same proof works
for the full counts.
\end{proof}

\begin{exa}\label{arb-rad-exp}
For $f(z)=e^z$ and each $a\in\mathbb C^*$, one has
$n_a(s)=\bar n_a(s)=s/\pi+O_a(1)$ by counting the logarithms of $a$.
Also $A(s)=s/\pi+O(1)$. In fact its density in $z=x+iy$ is
$p(x)=e^{2x}/(\pi(1+e^{2x})^2)$, whose integral on the real axis is
$1/(2\pi)$. Integrating against $2\sqrt{s^2-x^2}$ for $|x|<s$
gives the asserted estimate since $p$ decays exponentially and
$0\le s-\sqrt{s^2-x^2}\le |x|$. Thus every rotational metric above
gives defect zero for these values and defect one at $0,\infty$.
\end{exa}

\begin{thm}\label{arb-rad-packets}
There exist a transcendental meromorphic function on \(\C\) and a
smooth complete rotational metric on \(\C\) such that
every $a\in\mathbb P^1\setminus\{1/2\}$ has ordinary and reduced
defect one for the centered distance balls with weight $dr/r$.
\end{thm}
\begin{proof}[Proof of Theorem~\ref{arb-rad-packets}]
Set $c_j=1/(32j)$ and choose positive integers $k_j\ge4$ such that
\[
        \frac{1+\sum_{i<j} k_i}{c_j^2 k_j}\longrightarrow0 .
\]
We construct increasing radii $R_j$ and rational functions
\[
 h_j(z)=\frac{c_j(z/R_j)^{k_j}}{1+(z/(2R_j))^{2k_j}},
 \qquad f_j=\tfrac12+\sum_{i=1}^j h_i .
\]
Take $R_1>10$. At step $j\ge2$ choose $R_j>10R_{j-1}$ so large that
on $R_j/2\le|z|\le2R_j$,
\[
 |f_{j-1}(z)-\tfrac12|+R_j|f_{j-1}'(z)|<c_j/100,
\]
and on $|z|\le2R_{j-1}$ one has $|h_j(z)|\le2^{-j-10}c_{j-1}$.
These choices are possible since the previous summands are rational
and vanish at infinity, and each new summand tends uniformly to zero
on the specified compact disk as $R_j\to\infty$. The series defines a
meromorphic $f$. Its poles at $|z|=2R_i$ are distinct and simple, and
there are $2k_i$ of them there. Hence $f$ is transcendental. The tail
after $h_j$ is bounded by $c_j/100$ on $|z|\le2R_j$. By Cauchy's
estimate its derivative is bounded by $c_j/(100R_j)$ on $|z|\le R_j$.

Consider the annulus
\[
  1-\frac1{k_j}\ \le\ |z|/R_j\ \le\ 1-\frac1{2k_j}.
\]
There $|f(z)|\le1$. With $y=z/R_j$ and $v=(y/2)^{2k_j}$ one has
\[
  h'_j(z)=\frac{c_j k_j}{R_j}\,
                y^{k_j-1}\frac{1-v}{(1+v)^2}.
\]
Since $|y|^{k_j-1}\ge1/4$ and $|v|\le 4^{-k_j}$, the preceding
derivative bounds give $|f'|\ge c_jk_j/(10R_j)$ there. Its Euclidean
area is at least a positive constant times $R_j^2/k_j$. Integrating
$|f'|^2/(\pi(1+|f|^2)^2)$ yields, with an absolute constant $C>0$,
\[
 A(s)\ge C c_j^2 k_j
 \qquad\left(s\in I_j=\bigl(R_j(1-1/(4k_j)),R_j\bigr)\right).
\]
For each $s\in I_j$ the circle $|z|=s$ maps into
$|w-1/2|<2c_j$. For a finite $a$ outside this last disk the winding
number of $f-a$ around zero is zero. The argument principle then gives
\[
        n_a(s)=n_\infty(s)=2\sum_{i<j}k_i .
\]
For every fixed $a\ne1/2$ this applies on all sufficiently late intervals,
so $n_a(s)/A(s)\to0$ uniformly on their union at infinity.

To obtain one metric for all these values, let
$V(s)=\sup_{a\in\mathbb P^1}n_a(s)$. This is finite on each bounded
interval. A finite cover of a compact disk by neighborhoods on which
$f$ has finite local degree bounds every such fiber count by the sum
of the local degrees. Choose a smooth positive baseline $w_0$ with
$\int_1^\infty(1+A+V)w_0<\infty$, and add one smooth nonnegative
bump of integral one in each $I_j$. For this single weight $T_w\to
\infty$. Positive integration, exactly as in the preceding proof,
gives $N_{w,a}/T_w\to0$ for each fixed $a\ne1/2$. The realized
rotational metric proves the assertion.
\end{proof}

\section{Logarithmic boundary classes and finite projections}\label{sec:algebra-group}
The level integrals can be computed by intersection theory when the
radius has logarithmic growth along the boundary. Finite projections
give a family of such exhaustions for which the contribution of the
interior branch locus can also be computed on the affine base.

\subsection{The logarithmic boundary class and the second main theorem}
\label{sec:coh-intrinsic}
For maps which extend across a compactifying divisor, the counting
functions can be computed on the compactification. The point is to
identify the class against which a given distance averages the divisors.
We first compute this class for a logarithmic end. We then apply the
calculation to the full and reduced pullbacks of a target divisor.

Let $X$ be a connected smooth projective manifold of complex dimension $m$,
let $E=\sum_{i=1}^s E_i$ be a nonempty reduced simple normal crossing
divisor, and put $M=X\setminus E$. Choose positive real numbers $c_i$,
put $P=\sum_i c_i E_i$, and denote its real cohomology class by
$p=\sum_i c_i c_1(\mathcal O_X(E_i))$. Give each $\mathcal O_X(E_i)$ a
smooth Hermitian metric and let $s_i$ be its canonical section, with
$\operatorname{div}(s_i)=E_i$. The pair $(X,E)$ is a smooth
projective compactification with simple normal crossing boundary.
The coefficients $c_i$ record the logarithmic growth of the chosen
squared radius along the individual boundary components.

We consider a continuous, nonnegative, plurisubharmonic exhaustion $G$
of $M$, with compact sublevels. The case of interest is
$G(x)=d_F(b,x)^2$ for the prescribed complex Finsler length distance.
We assume that, on a neighborhood of $E$ in $X$,
\begin{equation}\label{eq:coh-log-end}
       \log G+\sum_{i=1}^s c_i\log\|s_i\|^2
       \quad\hbox{extends to a smooth real function.}
\end{equation}
This condition is independent of the smooth Hermitian metrics chosen
on the boundary line bundles. In particular $G$ is smooth sufficiently
near infinity. The hypotheses allow nonsmooth distance spheres in the
interior. We use the normalization $\ddc\log|z|^2=[0]$ on $\C$.

Write $B(t)=\{G<t^2\}$ and $\alpha=\ddc G$, and use
$T_H=\T_H$ from \eqref{eq:char}.
Here $H$ is the restriction to $M$ of either a smooth closed real
$(1,1)$-form on $X$, or the integration current of a prime divisor
$Z\subset X$ not contained in $E$. We use the same notation for the
object on $X$ and its restriction. Powers of $\alpha$ on compact subsets
are defined by the Bedford--Taylor recursion
$S\mapsto\ddc(GS)$, starting from a closed positive current.
A smooth closed real $(1,1)$-form is locally a difference of smooth closed positive forms.

In the intersection formula, $[H]$ denotes the real cohomology
class of the form or current on $X$. For the integration current
of a divisor $Z$ this class is $c_1(\cO_X(Z))$. For a real
$(1,1)$-class $\xi$, write
\[
 \deg_p\xi=\langle \xi\smile p^{m-1},[X]\rangle.
\]
Here $\smile$ is the cup product and pairing with the fundamental
class $[X]$ means integration in top degree. Thus if $\theta$ and
$\beta$ are smooth closed representatives of $\xi$ and $p$,
respectively, then $\deg_p\xi=\int_X\theta\wedge\beta^{m-1}$.
For a line bundle or divisor, $\deg_p$ is applied to its first Chern class.

\begin{thm}\label{thm:intrinsic-asym}
For either choice of $H$ there are a real number $C_H$ and a number
$\eta_H>0$ such that
\begin{equation}\label{eq:coh-asym}
 T_H(r)=2\big\langle[H]\smile p^{m-1},[X]\big\rangle\log r
                            +C_H+O(r^{-\eta_H}) .
\end{equation}
The estimate holds at every sufficiently large radius, with $p^0=1$ when $m=1$.
Moreover, $\langle[Z]\smile p^{m-1},[X]\rangle\ge0$ for every prime
divisor $Z$ on $X$, including the components of $E$.
\end{thm}
\begin{proof}[Proof of Theorem~\ref{thm:intrinsic-asym}]
We first express the normalized mass of $B(t)$ by means of a smooth
representative of $p$. Choose a smooth function $u$ on $M$ equal to
$\log G$ on all sufficiently
large levels and in their exterior. Then
$\psi=u+\sum_i c_i\log\|s_i\|^2$ extends smoothly to $X$. It follows that
$\beta=\ddc u$ on $M$ extends as the smooth closed form
\[
    \beta=\ddc\psi+\sum_i c_i\,c_1(\mathcal O_X(E_i),\|\cdot\|).
\]
In particular $[\beta]=p$. We first prove that for almost every sufficiently
large $t$,
\begin{equation}\label{eq:coh-stokes}
    t^{2-2m}\int_{B(t)} H\wedge\alpha^{m-1}
                  =\int_{B(t)} H\wedge\beta^{m-1}.
\end{equation}
The case $m=1$ is immediate. For $m\ge2$ and smooth $H$, apply Stokes'
formula at a regular level. On its real tangent bundle the restrictions
of $\alpha$ and $t^2\beta$ agree, and $\dc G=t^2\dc u$. Hence
\[
 \begin{aligned}
 t^{2-2m}\int_{B(t)} H\wedge\alpha^{m-1}
  &=t^{2-2m}\int_{\partial B(t)}
               H\wedge\dc G\wedge\alpha^{m-2}\\
  &=\int_{\partial B(t)} H\wedge\dc u\wedge\beta^{m-2}
   =\int_{B(t)}H\wedge\beta^{m-1}.
 \end{aligned}
\]
For continuous $G$ in the interior, the first application of Stokes'
formula follows by writing
$H\wedge\alpha^{m-1}=\ddc(G H\wedge\alpha^{m-2})$ and using smooth
cutoffs of $B(t)$ whose derivatives are supported in a smooth collar of
the level. Thus no boundary term arises at the center.

For $H=[Z]$, take a resolution $\pi:\widetilde Z\to Z\subset X$ and
pull $G$ and $u$ back to $\pi^{-1}(M)$. Products with $[Z]$ are the
pushforwards of the corresponding products on $\widetilde Z$.
Indeed $\pi_*[\widetilde Z]=[Z]$, and at each step multiplication by
the continuous $G$ commutes with pushforward, as does $\ddc$.
The same Stokes calculation on the resolved divisor proves
\eqref{eq:coh-stokes} at regular values of the pulled-back exhaustion.
Sard's theorem suffices since only smooth outer levels enter this argument.

Put $\nu=H\wedge\beta^{m-1}$ on $X$. For $H=[Z]$ this is the
pushforward of the smooth signed top-degree form $(\pi^*\beta)^{m-1}$.
In either case $E$ has zero $|\nu|$-mass and
$\nu(M)=\langle[H]\smile p^{m-1},[X]\rangle$. We claim that
$\int_M G^\epsilon\,d|\nu|<\infty$ for some $\epsilon>0$.
For smooth $H$ this follows at once in normal crossing coordinates
from \eqref{eq:coh-log-end}. For $[Z]$ take the resolution also to
resolve $\pi^{-1}(E)$. No $s_i\circ\pi$ is identically zero as a
pulled-back section. In finitely many coordinate charts at infinity,
$G\circ\pi$ is a bounded smooth positive factor times a product
$\prod_j|w_j|^{-2a_j}$ with $a_j\ge0$. Choose $\epsilon$ with
$\epsilon a_j<1$ for every positive exponent occurring in the charts.
Local integrability in each complex variable proves the claim. For a
zero-dimensional $Z$ the measure has finite support in $M$.

It follows that $|\nu|(M\setminus B(t))=O(t^{-2\epsilon})$.
Use \eqref{eq:coh-stokes} in \eqref{eq:char} above a fixed
large level. The integral of $(\nu(B(t))-\nu(M))/t$ has a finite limit,
with tail $O(r^{-2\epsilon})$. This proves \eqref{eq:coh-asym}.

For $Z\not\subset E$, positivity of $[Z]\wedge\alpha^{m-1}$ and
\eqref{eq:coh-asym} give the asserted nonnegative intersection.
For $Z=E_i$ this is immediate in dimension one. In higher dimensions
take a point of $E_i$ away from all other boundary components and use
coordinates with $E_i=\{w_1=0\}$. Write $u=-c_i\log|w_1|^2+v$
near the point, with $v$ smooth. Given a tangential $(1,0)$-vector
$V$ at the point, extend it locally with zero $w_1$-component. Along
the punctured normal direction subtract from this extension the vector
\[
     \frac{\partial u(V)}{\partial u/\partial w_1}\,
                                  \frac{\partial}{\partial w_1}.
\]
The correction tends to zero, and the corrected vector is annihilated
by $\partial u$. On these complex tangent directions the Levi form of
$u$ equals $G^{-1}$ times that of $G$, hence is nonnegative. Passing
to the limit shows that $\beta|_{E_i}$ is semipositive off the other
boundary components, and then everywhere by continuity. Its top power
has nonnegative integral on $E_i$, as required.
\end{proof}

\begin{rem}
If $\log G$ is plurisubharmonic near $E$, then $p$ itself admits a
smooth semipositive representative and in particular is nef. Indeed
one may take $u=\chi(\log G)$, with $\chi$ smooth, convex and nondecreasing,
constant below a large level, and equal to the identity above a still
larger level. Set $u$ equal to the same constant wherever $G=0$.
Its Hessian is smooth and semipositive on $M$ and extends smoothly
across $E$ by \eqref{eq:coh-log-end}, preserving semipositivity by
continuity. The divisor intersection conclusion of
Theorem~\ref{thm:intrinsic-asym} already follows from plurisubharmonicity of $G$.
\end{rem}

\subsubsection{A bounded logarithmic error at infinity}
There is a second version of Theorem~\ref{thm:intrinsic-asym} in which
the distance may be nonsmooth near the boundary. Keep $X,E,P,p$ and
the continuous plurisubharmonic exhaustion $G$. In place of
\eqref{eq:coh-log-end}, suppose that $\tau=\log G$ is plurisubharmonic
outside a compact subset and that
\begin{equation}\label{eq:coh-bounded-ends}
            \log G+\sum_i c_i\log\|s_i\|^2=O(1)
                  \qquad\hbox{near }E .
\end{equation}
The bound is two-sided. We use the same balls and the same
characteristic \eqref{eq:char}.

\begin{prop}\label{prop:coh-rough}
Under \eqref{eq:coh-bounded-ends} and the preceding hypotheses, for
each $H$ in Theorem~\ref{thm:intrinsic-asym} one has at all large radii
\[
 T_H(r)=2\big\langle[H]\smile p^{m-1},[X]\big\rangle\log r
                       +C_H+o(1).
\]
The class $p^{m-1}$ again has nonnegative intersection with every
prime divisor on $X$.
\end{prop}
\begin{proof}[Proof of Proposition~\ref{prop:coh-rough}]
Choose $u=\chi(\tau)$ as in the preceding discussion, with a constant
value on the compact interior, so that $u$ is plurisubharmonic on $M$
and equals $\tau$ near infinity. Locally near $E$, let $g_i$ be
holomorphic defining equations. The function
$u+\sum_i c_i\log|g_i|^2$ is plurisubharmonic on the complement and
bounded on a neighborhood of each boundary point. The removable singularity theorem for plurisubharmonic
functions across analytic sets therefore gives a bounded plurisubharmonic
extension \cite{Klimek1991}. The resulting extension of
$\ddc u$ is a positive closed current $\beta$ in $p$, with bounded
local potentials. The mixed products of bounded local potentials are well defined
\cite{BedfordTaylor,GuedjZeriahi2017}. To see that the resulting powers
represent $p^k$, subtract a smooth representative
$\theta$ of $p$ and write $\beta=\theta+\ddc v$ for the global bounded
potential obtained using the boundary metrics. The identity
\[
 \beta^k-\theta^k=\ddc\!\left(
        v\sum_{j=0}^{k-1}\beta^j\wedge\theta^{k-1-j}\right)
\]
follows from the defining recursion. The same argument applies to the
restriction of the bounded potentials to the resolution of any prime
divisor, including a component of $E$. Positivity on that resolution
proves the asserted intersection inequality.

It suffices to treat positive smooth $H$ and resolutions of the
divisors away from $E$ as in the previous proof. A general smooth
closed real form is the difference of two such positive forms, by
adding a sufficiently large multiple of a Kähler form on $X$.
For $a$ large define
\[
 G_a=\begin{cases}G,&G\le a,\\
                 a(1+\log(G/a)),&G>a.\end{cases}
\]
Across the joining level this is a convex nondecreasing function of
$\tau$. The difference $G-G_a$ is also a convex nondecreasing function
of $\tau$ there, and is zero in the interior. Thus
$0\le\ddc G_a\le\alpha$ on $M$. The current $\ddc G_a$ extends over $X$
with bounded local potentials in the class $a p$, since near the ends
$G_a=a u+\mathrm{constant}$. Its powers consequently have the same
total $H$-integrals on $X$ as $a^{m-1}\beta^{m-1}$ in degree $m-1$.
The measures in these integrals give zero mass to $E$ by the
Bedford--Taylor theorem that products of locally bounded potentials
do not charge pluripolar sets. On a resolved divisor the same
statement applies to the inverse image of $E$.

On $\{G<a\}$ one has $\ddc G_a=\alpha$, and on $\{G>a\}$ one has
$\ddc G_a=a\beta$. At almost every $a$, the measures
$H\wedge\alpha^{m-1}$ and $H\wedge\beta^{m-1}$ give zero mass to
$\{G=a\}$. The corresponding measure for $G_a$ also gives it zero
mass, since positivity of mixed products and $\ddc G_a\le\alpha$
bound this measure by $H\wedge\alpha^{m-1}$ on $M$. Subtracting the
equal exterior contributions from the equal total masses proves
\eqref{eq:coh-stokes} with $a=t^2$.

Finally put $\nu=H\wedge\beta^{m-1}$. For each $g_i$ the function
$\log|g_i|$ is locally integrable against $|\nu|$, by the weighted
Chern--Levine--Nirenberg inequality for bounded plurisubharmonic
potentials \cite{Demailly}. On the resolved divisor use the pulled-back
defining equations, which are not identically zero. By
\eqref{eq:coh-bounded-ends}, $\int_M\log^+G\,d|\nu|<\infty$.
Consequently, for $t_0>1$ sufficiently large, Tonelli's theorem gives
\[
 \int_{t_0}^\infty |\nu|(M\setminus B(t))\,\frac{dt}{t}
 =\frac12\int_M\log^+(G/t_0^2)\,d|\nu|<\infty .
\]
Integrating \eqref{eq:coh-stokes} as before gives the asserted
constant remainder and $o(1)$ tail.
\end{proof}

\subsubsection{The universal condition for extendible maps}\label{sec:source-criterion}
Let $F:X\to V$ be a generically finite holomorphic map to a
smooth projective $m$-fold, and set $f=F|_M$. Here generically finite
means that $F$ is dominant with finite fibers over a nonempty Zariski
open subset of $V$. Fix a reduced simple normal crossing divisor $D$ on $V$, possibly empty. The logarithmic canonical bundle on the compactification is
$K_X(E)=\bigwedge^m\Omega_X^1(\log E)$, as in the logarithmic treatment of
open varieties in \cite{Iitaka1976}. On the compactified
source, $\det\Omega_X^1(\log E)=K_X\otimes\cO_X(E)$ by the same
local frame computation as on the target. Let $U=F^*D$ and let $R$ denote the
ordinary Jacobian divisor of $F$. For a divisor $J$ on $X$, write $J_\partial$ for its part supported in $E$ and $J^\circ=J-J_\partial$. Put $B=(U^\circ)_{\mathrm{red}}$. The symbols $N_f(D),\overline N_f(D),N_{R_f}$ use the restrictions of $U^\circ,B,R^\circ$ respectively in \eqref{eq:char}. Use any smooth Hermitian representative for $T_{f,L}=T_{F^*c_1(L)}$.

\begin{lem}\label{thm:log-effective}
The following two divisors are effective:
\[
 L_{\mathrm{ram}}=E+R_\partial-U_\partial,\qquad
 L_{\mathrm{tr}}=E+B+R-U.
\]
Moreover $L_{\mathrm{tr}}-L_{\mathrm{ram}}$ is effective, and in divisor classes
\begin{align}
 F^*(K_V+D)+R^\circ-U^\circ&=K_X+E-L_{\mathrm{ram}},\label{eq:ramclass}\\
 F^*(K_V+D)-B&=K_X+E-L_{\mathrm{tr}}.\label{eq:trclass}
\end{align}
\end{lem}
\begin{proof}[Proof of Lemma~\ref{thm:log-effective}]
The determinant of $dF$ gives $K_X=F^*K_V+R$. At a general point of a prime divisor with equation $t=0$, take coordinates $w_1,\ldots,w_m$ on the target such that $D$ is given by $w_1\cdots w_k=0$. If $w_i\circ F=t^{a_i}u_i$ with $u_i$ a unit at the general point, then
\[
        F^*(dw_i/w_i)=a_i\,dt/t+du_i/u_i .
\]
The pullback of the logarithmic volume form has at most a simple pole, since two copies of $dt/t$ wedge to zero. At a prime appearing in $U$ this says $\operatorname{ord}R\ge\operatorname{ord}U-1$. At the other primes $R\ge0$. Thus $1+\operatorname{ord}R-\operatorname{ord}U\ge0$ on $E$, and $R^\circ-(U^\circ-B)\ge0$ off $E$. This proves effectivity and both identities.
\end{proof}

\begin{thm}\label{thm:source-iff}
Let $G$ satisfy the hypotheses of Theorem~\ref{thm:intrinsic-asym} or Proposition~\ref{prop:coh-rough}. For each fixed $F,D$ as above one has, for every sufficiently large $r$,
\begin{align}
 T_{f,K_V(D)}+N_{R_f}-N_f(D)
    &=2\deg_p(K_X+E-L_{\mathrm{ram}})\log r+O(1),\label{eq:ramgrowth}\\
 T_{f,K_V(D)}-\overline N_f(D)
    &=2\deg_p(K_X+E-L_{\mathrm{tr}})\log r+O(1).\label{eq:trgrowth}
\end{align}
For that pair, either inequality with bounded error holds if and only if its displayed coefficient is nonpositive.

For the given source and exhaustion, each of the following is equivalent to the others:
\begin{itemize}
\item[\textup{(i)}] $\deg_p(K_X+E)\le0$.
\item[\textup{(ii)}] The truncated second main inequality \eqref{eq:asked} holds with $S_f=O(1)$ for every $F,V,D$ above, at all large radii.
\item[\textup{(iii)}] The ramified inequality $T_{f,K_V(D)}+N_{R_f}\le N_f(D)+O(1)$ holds for every such $F,V,D$, at all large radii.
\end{itemize}
The best universal signed coefficient multiplying $2\log r$ on the right of either inequality with an additional $O(1)$ term is $\deg_p(K_X+E)$. The bounded terms may depend on the map and the divisor.
\end{thm}
\begin{proof}[Proof of Theorem~\ref{thm:source-iff}]
Fix $F$ and $D$. The counting functions on $M$ involve precisely the
components of the pullback and ramification divisors which meet $M$.
Applying \eqref{eq:coh-asym}, or its bounded-potential version, to
the two divisor identities \eqref{eq:ramclass} and \eqref{eq:trclass}
therefore gives \eqref{eq:ramgrowth} and \eqref{eq:trgrowth}. For each
identity a positive coefficient forces divergence to $+\infty$. A
nonpositive coefficient gives an upper bound for all sufficiently
large radii.

\smallskip\noindent\emph{Sufficiency.}
By Lemma~\ref{thm:log-effective}, $L_{\mathrm{ram}}$ and
$L_{\mathrm{tr}}$ are effective. The nonnegativity of their $p$-degrees
shows that each coefficient, in units of $2\log r$, is bounded above by
$\deg_p(K_X+E)$. If \textup{(i)} holds, this proves both \textup{(ii)}
and \textup{(iii)}.

\smallskip\noindent\emph{Necessity and the best coefficient.}
Take $V=X$, $F=\mathrm{id}_X$ and $D=E$. The map on $M$ omits $D$
and is unramified. Both counting functions vanish, and
$L_{\mathrm{ram}}=L_{\mathrm{tr}}=0$. Thus this choice attains the
coefficient $\deg_p(K_X+E)$ in both formulas. If it is positive,
neither inequality can have bounded error along any sequence tending
to infinity.
\end{proof}

\begin{cor}\label{cor:resolution}
The equivalences in Theorem~\ref{thm:source-iff} still hold when the tests include all generically full-rank holomorphic $f:M\to V$ extending meromorphically to $X$.
\end{cor}
\begin{proof}[Proof of Corollary~\ref{cor:resolution}]
Resolve the graph to obtain a modification $\mu:X'\to X$ which is an isomorphism over $M$, a morphism $F':X'\to V$ and a reduced simple normal crossing boundary $E'=X'\setminus M$. One may resolve with centers above $E$ since the original map is holomorphic on $M$. The exhaustion and all its integrals on $M$ agree on the two models. The polar divisor on $X'$ is $\mu^*P$ with positive coefficients on every component of $E'$. Both logarithmic end hypotheses are preserved by pullback. The class $K_{X'}+E'-\mu^*(K_X+E)$ is represented by an exceptional divisor, as the two coincide over the generic points of all divisors of $X$. For an exceptional prime $J$, the image $\mu(J)$ has codimension
at least two, so $\mu_*[J]=0$ as a divisor cycle. The projection
formula \cite{Fulton1998} gives $J\cdot(\mu^*p)^{m-1}=0$. Applying the theorem on $X'$ proves sufficiency. The inclusion still proves necessity.
\end{proof}

For the extendible class, the same equivalence holds for the often used error $O(\log(2+T_{f,A}))$ with $A$ ample and positively metrized. Indeed the degree formula on the resolved graph gives $T_{f,A}=O(\log r)$, whereas a positive value of $\deg_p(K_X+E)$ gives a positive multiple of $\log r$ for the test inclusion. In the nonextendible case considered below, the asserted error is $o(T_{f,A})$ outside an exceptional set. Its proof does not give a characterization for the sharper logarithmic error.

For punctured compact curves one can drop both boundary regularity
hypotheses if the maps extend and one uses the scalar unit-area
characteristic. Theorem~\ref{thm:metric-euler} gives the sharp coefficient
for arbitrary distance balls, including the contributions from individual
punctures and branch points.

\subsection{Finite projections and dependence on the choice of balls}\label{sec:coh-trans}

For a fixed compactifiable finite projection, the degree of the
affine branch cycle determines when the relative second main
inequality holds for all full-rank holomorphic maps. Rational and nonrational maps require
different growth estimates. We specify the compactification used in
making this distinction.

Here a finite projection is a proper surjective holomorphic map
$\pi:M\to\C^m$ with finite fibers. Its degree $\deg\pi$ is the number
of sheets over a regular value, equivalently the sum of the local
degrees in a fiber. We say that
$\pi$ is compactifiable if $M$ admits a smooth projective compactification
on which $\pi$ extends meromorphically to $\PP^m$. For this projection use
\eqref{eq:char} with $G=\|\pi\|^2$, with unnormalized sums over the sheets.
By resolving the compactified graph with centers over the boundary
\cite{Resolve,Kollar2007}, we obtain a morphism $\bar\pi:X\to\PP^m$
with reduced simple normal crossing boundary $E$. Every point of $E$
maps to infinity. Indeed, a sequence converging to a boundary point with
bounded image would contradict properness on $M$. The morphism of projective manifolds $\bar\pi$ is algebraic
by projective analytic--algebraic comparison \cite{Serre1956}.
Over the affine chart its restriction is proper with finite fibers,
and hence finite \cite{Hartshorne1977}. This identifies $M$ with a smooth affine variety and $\pi$ with
a finite algebraic projection. Rationality on $M$ below is taken
with respect to this algebraic structure. For a projective target it
amounts to having rational coordinate ratios in a projective embedding. Conversely, given a finite algebraic
projection, normalize $\PP^m$ in the function field of $M$ and resolve
the boundary. This produces precisely such a compactification.

Put $p=c_1(\bar\pi^*\cO(1))$ and let $H_\infty$ be the hyperplane at
infinity. If $s_\infty$ is its section in the Fubini--Study metric, then
\[
 G=\|\bar\pi^*s_\infty\|^{-2}-1,\qquad
 \log G+\log\|\bar\pi^*s_\infty\|^2
              =\log(1-\|\bar\pi^*s_\infty\|^2)
\]
near $E$. Thus Theorem~\ref{thm:intrinsic-asym} applies with
$P=\bar\pi^*H_\infty$. For such a projection
the following growth estimate allows us to absorb an $O(\log r)$
contribution from the affine branch divisor.

\begin{lem}\label{lem:coh-growth}
Let $V$ be a smooth projective variety, let $A$ be ample and let $f:M\to V$ be holomorphic. If $f$ is not rational on $M$, then
\[
                  \lim_{r\to\infty}\frac{T_{f,A}(r)}{\log r}=\infty .
\]
\end{lem}
\begin{proof}[Proof of Lemma~\ref{lem:coh-growth}]
We first pass to a single map on the Euclidean base. Replacing
$A$ by a positive power, we may embed $V$ in $\mathbb P^N$ and use the induced Fubini--Study metric. The characteristic of any two smooth metrics on $A$ differs by $O(1)$ by Jensen's formula. Write $k=\deg\pi$. Over the unbranched locus send $y\in\mathbb C^m$ to the symmetric product of the $k$ projective vectors $f(x)$ for $\pi(x)=y$. In homogeneous coordinates this map is
\[
       \Phi(y)=[v_1\cdots v_k]\ \in\
       \mathbb P\big(\operatorname{Sym}^k\mathbb C^{N+1}\big).
\]
Here the product is taken in the symmetric algebra and does not vanish. Near any fiber of $\pi$ choose local holomorphic lifts around its finitely many points and shrink the base so that the full inverse image lies in their disjoint neighborhoods. The product is symmetric in the inverse branches and has locally bounded holomorphic coefficients. It extends through the branch set, where its value is the product with local degrees as multiplicities. This gives a holomorphic $\Phi$ on $\mathbb C^m$.

For compatible Hermitian norms the function
\[
       u=\log\frac{\|v_1\cdots v_k\|^2}{\prod_{j=1}^k\|v_j\|^2}
\]
is bounded, since this ratio is a positive continuous function on the compact product $(\mathbb P^N)^k$. It is symmetric and descends to a bounded continuous function along the fibers of $\pi$. Local potentials, traced over these fibers, give
\[
               \Phi^*\omega_{\mathrm{FS}}=\pi_*(f^*\omega_{\mathrm{FS}})+dd^cu
\]
as currents. Indeed, pushforward under the proper finite map commutes with $dd^c$, and the trace of the local potential is the sum of the logarithms of the squared norms of the lifts. The Euclidean Jensen formula now gives $T_\Phi(r)=T_{f,A}(r)+O(1)$, with unnormalized sheet sums on $M$.

We claim that logarithmic growth forces $f$ to be rational.
In fact, if $T_{f,A}(r)=O(\log r)$, the Euclidean algebraicity criterion of Griffiths and King \cite[Proposition~5.9]{GK} implies that $\Phi$ is rational. Unique factorization in the symmetric algebra shows that its value determines the unordered tuple of points, with multiplicities. More explicitly, multiplication gives a projective morphism from the symmetric power of $V$ to its image which is finite and bijective, and hence birational in characteristic zero. Even on a locus of coincident points the universal incidence of individual factors is algebraic and finite over this image: it is the closed condition that a linear factor divide the product, with at most $k$ possibilities in each fiber. Pull this incidence back by $\Phi$ and then by $\pi$ on a dense Zariski open set. Its reduced space is finite over that open set in $M$. After further shrinking, its components dominating $M$ form a finite \'etale cover. The graph of $f$ gives a holomorphic section. Its image is a connected component of the analytic covering, and the connected components of a smooth complex algebraic variety are the same in the analytic and algebraic topologies. Thus $f$ is rational.

Finally $U=\pi_*(f^*\omega_{\mathrm{FS}})$ is a closed positive $(1,1)$-current on $\mathbb C^m$. Its normalized mass
\[
        v(t)=t^{2-2m}\int_{|y|<t}U\wedge(dd^c|y|^2)^{m-1}
\]
is nondecreasing by the Lelong--Jensen formula. For the Fubini--Study representative we have
\[
                T_{f,A}(r)=2\int_{r_0}^r v(t)\,\frac{dt}{t},
\]
where $A$ now denotes the very ample bundle used for the embedding. If $v$ is bounded, the characteristic grows at most logarithmically and the preceding argument applies. Otherwise $v(t)$ tends to infinity. Its logarithmic average tends to infinity as well, proving the lemma.
\end{proof}

\begin{thm}[A fixed finite projection]\label{cor:all-holomorphic}
Choose a smooth projective compactification $X$ with reduced normal crossing boundary $E$ on which $\pi$ extends to a morphism $\bar\pi:X\to\PP^m$ with $E=(\bar\pi^*H_\infty)_{\mathrm{red}}$. Put $p=c_1(\bar\pi^*\mathcal O(1))$. The numerical condition $\deg_p(K_X+E)\le0$ is necessary and sufficient for the following assertion. For every smooth projective $V$ of dimension $m$, every reduced simple normal crossing divisor $D$ on $V$, every ample $A$ and every holomorphic map $f:M\to V$ of generic rank $m$, one has
\[
       T_{f,K_V(D)}(r)\le \overline N_f(r,D)+o(T_{f,A}(r))
\]
outside a set of radii of finite linear measure. The exceptional set and error may depend on the data.
\end{thm}
\begin{proof}[Proof of Theorem~\ref{cor:all-holomorphic}]
\emph{The nonrational case.}
Let $R_\pi$ and $R_f$ be the ordinary Jacobian divisors. We estimate
the error produced by ramification of the projection before dividing
by the ample characteristic. Yamanoi's theorem \cite[Theorem~4.1.3]{Yamanoi2004} and the first main theorem give the weaker form sufficient here,
\[
 T_{f,K_V(D)}+N_{R_f}
 \le N_f(D)+2N_{R_\pi}
            +O\big(\log r+\log(2+T_{f,A})\big)
\]
off a set of finite linear measure. To check the ramification conventions, the Jacobian measured in the coordinates of the projection has divisor $R_f-R_\pi$. The zero divisor counted in that theorem is its positive part, and $R_f\le(R_f-R_\pi)^++R_\pi$. The sheet and logarithm normalizations used there multiply all main terms by the same constant. At a prime divisor over $D$, pullback of a local logarithmic volume form has at most a simple pole. Hence $f^*D-(f^*D)_{\mathrm{red}}\le R_f$. This gives the truncated inequality with the same error and source term.

The pushforward $\pi_*R_\pi$ is an algebraic effective divisor on $\mathbb C^m$ (possibly zero). Its Euclidean counting function is $O(\log r)$, for instance by Jensen's formula applied to its defining polynomial. The projection formula gives $N_{R_\pi}(r)=O(\log r)$. Lemma~\ref{lem:coh-growth} now absorbs both the source term and the logarithmic error into $o(T_{f,A})$ for every nonrational $f$.

\smallskip\noindent\emph{The rational case and necessity.}
For rational $f$ take a resolution of its extension at infinity.
Theorem~\ref{thm:source-iff} and Corollary~\ref{cor:resolution} give a
bounded error under the numerical hypothesis. Since $f$ and $\pi$
have full rank on a common nonempty open set, the normalized mass
$v(t)$ used in Lemma~\ref{lem:coh-growth} is positive at some radius.
Its monotonicity gives $T_{f,A}(r)\ge c\log r-O(1)$ for some $c>0$.
The bounded error is therefore $o(T_{f,A})$.

For necessity take the inclusion $M\hookrightarrow X$ and the target
divisor $E$. Its reduced count is zero. The log canonical characteristic
has leading coefficient $2\deg_p(K_X+E)$ in front of $\log r$ by
Theorem~\ref{thm:source-iff}, whereas the ample characteristic is
asymptotic to a positive multiple of $\log r$. A positive $p$-degree
therefore violates the relative estimate even upon removing an
exceptional set of finite length.
\end{proof}

\subsubsection{Branch degree and the choice of projection}
The following corollary expresses the sign in Theorem~\ref{cor:all-holomorphic} from the affine branch cycle. For $R_\pi$ we take the zero divisor of the ordinary Jacobian
determinant. If $R_\pi=\sum_\nu a_\nu Z_\nu$ is its decomposition
into prime divisors, the branch cycle on the base is
\[
   \pi_*R_\pi=\sum_\nu a_\nu\deg(Z_\nu\to\pi(Z_\nu))\,[\pi(Z_\nu)] .
\]
In particular, components with the same image contribute to the same
coefficient.

\begin{cor}\label{cor:branch-degree}
With these projection balls, the universal assertion of Theorem~\ref{cor:all-holomorphic} is equivalent to
\begin{equation}\label{eq:branch-cutoff}
                        \deg(\pi_*R_\pi)\le m\deg\pi .
\end{equation}
Here degree means projective degree of the closure of the affine branch cycle, including the Jacobian multiplicities and the degrees of the maps of the ramification components.
\end{cor}
\begin{proof}[Proof of Corollary~\ref{cor:branch-degree}]
Put $H_\infty=\PP^m\setminus\C^m$. The ordinary Jacobian formula yields
\[
 K_X+E=\bar\pi^*(K_{\PP^m}+H_\infty)
             +R_{\bar\pi}+E-\bar\pi^*H_\infty .
\]
At a boundary prime dominating $H_\infty$, write $e$ for the vanishing order of its pulled-back local equation. At a general point the restriction to the prime is unramified in the tangential directions, since it is generically finite in characteristic zero. In a transverse local variable the normal coordinate is a unit times its $e$-th power. The Jacobian order is therefore $e-1$ and the boundary coefficient on the right cancels. The remaining boundary primes map into codimension at least two, and have zero $p$-degree. Projecting the interior ramification cycle to $\C^m$ and using $K_{\PP^m}+H_\infty=-mH_\infty$ gives
\[
             \deg_p(K_X+E)=-mk+\deg(\pi_*R_\pi).
\]
This proves the corollary.
\end{proof}

\begin{exa}
Fix integers $m\ge2$ and $k\ge2$, and let $h(z)$ have degree $d\ge1$ and define a smooth irreducible affine hypersurface in $\C^m$. Take the cyclic cover $w^k=h(z)$ and project to $z$. The source is smooth and the cover has degree $k$, since a simple zero of $h$ precludes a nontrivial power in the function field. In a normal coordinate along $h=0$ the ramification order is $k-1$, and every point over this hypersurface has $w=0$. The branch cycle is therefore $(k-1)[h=0]$. For the resulting balls the second main theorem with the error of Theorem~\ref{cor:all-holomorphic} holds for all the stated maps and divisors exactly when $(k-1)d\le mk$. On a double cover of $\C^2$ the threshold is $d=4$, including equality.
\end{exa}

\begin{rem}
A projection of degree greater than one cannot, on all of $M$, give the point distance of a smooth nondegenerate complex Finsler metric via $d_F(o,x)=|\pi(x)-\pi(o)|$. In fact the fiber over $\pi(o)$ would consist just of $o$. Local comparison with a smooth Euclidean norm forces $d\pi_o$ to be injective, by testing a tangent line in the kernel. The local degree is then one and equals the total degree. This explains why the metrics in Subsection~\ref{sec:coh-metrics} are constructed directly from their prescribed radius functions.
\end{rem}

\subsubsection{Existence on the open manifold}
In the next two statements a projection satisfies the second main
theorem if \eqref{eq:asked} holds with $S_f=o(T_{f,A})$, with all the
targets, divisors, ample line bundles and generically full-rank
holomorphic maps quantified as in Theorem~\ref{cor:all-holomorphic}.
Each choice of data has its own exceptional set of finite linear measure.
\begin{thm}\label{thm:some}
There exists a compactifiable finite projection satisfying the second main theorem if and only if the following two conditions hold.
\begin{itemize}
\item[\textup{(a)}] $M$ contains no compact analytic subvariety of positive dimension.
\item[\textup{(b)}] Some smooth projective compactification $X$ has reduced simple normal crossing boundary $E$ supporting an effective integral divisor $P$ with $\operatorname{Supp}P=E$, $\cO_X(P)$ big and semiample, and
\[
                      c_1(K_X(E))\cdot c_1(\cO_X(P))^{m-1}\le0.
\]
\end{itemize}
Here semiample means that a positive multiple is generated by global sections. For a smooth affine $M$ condition \textup{(a)} is automatic.
\end{thm}
\begin{proof}[Proof of Theorem~\ref{thm:some}]
For necessity, observe that a finite projection contracts every
compact irreducible analytic subvariety to a point by the maximum principle, and so such a subvariety is a point. On the boundary resolution take $P=\bar\pi^*H_\infty$. This divisor is big and semiample by dominance and generic finiteness. Its support is precisely $E$, and Theorem~\ref{cor:all-holomorphic} proves the sign condition.

For sufficiency, choose $j>0$ so that $jP$ is generated by global
sections. Let $s_0$ be its section with divisor $jP$. Choose $m$ sections $s_1,\ldots,s_m$ having no common zero on $E$. This is possible since a general linear subspace of codimension $m$ misses the image of $E$ under the complete linear series, whose dimension is at most $m-1$. Equivalently one can choose the sections successively to cut down the common zero set on $E$. Then $[s_0:\cdots:s_m]$ is a morphism $X\to\PP^m$ pulling back $\cO(1)$ to $\cO_X(jP)$. It is dominant since $(jP)^m>0$ for a big semiample divisor. Over $\C^m$ each fiber is compact and lies in $M$ by construction. By \textup{(a)} those fibers are finite, so its restriction is a finite surjective holomorphic map. The polar class in Theorem~\ref{cor:all-holomorphic} is $j c_1(\cO_X(P))$, which has the required sign.
\end{proof}

The Picard number $\rho(X)$ is the dimension of the real vector
space of divisor classes modulo numerical equivalence. Two divisors
are numerically equivalent when they have the same intersection
number with every irreducible curve in $X$.

\begin{cor}\label{cor:rankone}
Let $X$ be a smooth connected projective $m$-fold of Picard number one, let $E$ be a nonempty reduced simple normal crossing divisor, and put $M=X\setminus E$. There exists a finite surjective holomorphic map $\pi:M\to\C^m$ satisfying the second main theorem if and only if
\[
                          (K_X+E)\cdot E^{m-1}\le0 .
\]
All finite holomorphic projections are allowed in this existence statement, including those with no assumed extension at infinity. In particular, if $X=\PP^m$ and $E$ has total degree $b$, the condition is precisely $b\le m+1$.
\end{cor}
\begin{proof}[Proof of Corollary~\ref{cor:rankone}]
Fix an ample class on $X$. Since the real numerical divisor space is one-dimensional and $E$ is effective and nonzero, $E$ is numerically a positive multiple of the ample class. Thus $E$ is ample and its complement contains no positive-dimensional compact analytic subvariety. Theorem~\ref{thm:some} with $P=E$ proves sufficiency.

If the displayed intersection is positive, the same rank-one argument gives that $K_X(E)$ is ample. For any proposed projection take $f:M\hookrightarrow X$, the target divisor $D=E$ and $A=K_X(E)$ with the same positive metric on both sides. Here $\overline N_f(E)=0$, whereas $T_{f,A}$ is positive at all large radii. Inequality \eqref{eq:asked} with $S_f=o(T_{f,A})$ would give $1\le o(1)$ after division by $T_{f,A}$. This rules out every projection. Finally in projective space the intersection is $(b-m-1)b^{m-1}$. In particular, the complement of a smooth plane cubic realizes the equality case, while the complement of a smooth plane quartic fails for every projection.
\end{proof}

For a fixed smooth projective pair $(X,E)$ one can also ask for the assertion simultaneously for all finite projections on $X$ with reduced boundary $E$. Write $\mathcal C_E$ for the closed cone of curve classes generated by $[P]^{m-1}$ for integral ample divisors $P$ whose coefficients are positive on every component of $E$ and vanish elsewhere. Suppose at least one such divisor exists. Then the assertion for all those projections is equivalent to
\[
                (K_X+E)\cdot\xi\le0\qquad(\xi\in\mathcal C_E).
\]
Indeed a finite projection on $X$ supplies an ample divisor $P=\bar\pi^*H_\infty$ of this type. Conversely the sections used in the proof of Theorem~\ref{thm:some} construct a morphism for every such $P$. Here ampleness ensures that all fibers on $X$, including those over infinity, are finite. Scaling $P$ by a positive integer preserves the sign. In particular, if $E$ is irreducible and ample, this entire family has the single test $(K_X+E)\cdot E^{m-1}\le0$ depending only on the pair.

\begin{exa}
On $X=\PP^1\times\PP^1$ take for $E$ one fiber of the first projection and three fibers of the second. Write $H_1,H_2$ for the fiber classes. Then $K_X+E=-H_1+H_2$, and
\[
 (K_X+E)\cdot(aH_1+bH_2)=a-b .
\]
The boundary supports very ample divisors of bidegrees $(1,3)$ and $(4,3)$, using multiplicity one on the three fibers of the second projection. The construction above gives a finite projection for each divisor, with no further multiple needed. For the same open surface $\C\times(\PP^1\setminus\{0,1,\infty\})$ the universal assertion of Theorem~\ref{cor:all-holomorphic} holds for the first system of balls and fails for the second.
\end{exa}

\subsubsection{An obstruction for all projections}

\begin{thm}\label{thm:all}
Let $M$ be a connected complex manifold of dimension $m\ge2$ admitting a finite surjective holomorphic map $\sigma:M\to\C^m$. There is a finite holomorphic projection on $M$ for which the universal truncated second main theorem with error $o(T_{f,A})$ fails. The target may be taken to be $(\PP^1)^m$. In particular, the same complex manifold $\C^m$ admits a projection for which the universal theorem holds and one for which it fails.
\end{thm}

\begin{proof}[Proof of Theorem~\ref{thm:all}]
Write $k=\deg\sigma$. Fix an integer $d>2m$ and put
\[
 \Phi_d(z_1,\ldots,z_m)
     =(z_1,\ldots,z_{m-1},z_m^2+z_1^d),
 \qquad \tau=\Phi_d\circ\sigma.
\]
The map $\Phi_d$ is finite of degree two, since the last coordinate of a preimage satisfies a monic quadratic equation and the other coordinates are prescribed. Use the balls $\{\|\tau\|<r\}$ on $M$. Let $V=(\PP^1)^m$ and let $f:M\to V$ be $\tau$ followed by the inclusion of the affine chart. On $V$ write $H_i$ for the coordinate divisor $w_i=\infty$. Let $\Gamma_d$ be the graph $w_m=w_1^d$, with the intervening coordinates unrestricted, and put
\[
                    D=\Gamma_d+\sum_{i=1}^{m-1}H_i.
\]
The graph is smooth. At $w_1=w_m=\infty$ its equation in reciprocal coordinates is $v=u^d$, where $H_1$ has equation $u=0$. Their differentials are independent there. All other components are coordinate divisors in independent factors. Thus $D$ has simple normal crossings.

The graph has class $dH_1+H_m$. Since $K_V=-2\sum_i H_i$, this gives
\[
                  K_V+D=(d-1)H_1-\sum_{i=2}^{m}H_i
\]
in the Picard group. Each coordinate function $w_i$ on the Euclidean base $\C^m$, viewed as a map to $\PP^1$, has characteristic $2\log r+O(1)$ for $\cO(1)$. Indeed the spherical mean of $\log(1+|r\zeta_i|^2)$ differs from $2\log r$ by a bounded quantity, since $\log|\zeta_i|$ is integrable on the unit sphere. Under pullback to $M$ the characteristic is multiplied by $\deg\tau=2k$. This follows by change of variables outside the branch locus for the integrals defining the characteristic. With the product metrics and $A=\cO_V(1,\ldots,1)$ we obtain
\[
 \lim_{r\to\infty}\frac{T_{f,K_V(D)}(r)}{2\log r}=2k(d-m),
 \qquad
 \lim_{r\to\infty}\frac{T_{f,A}(r)}{2\log r}=2km.
\]

None of the $H_i$ meets the image of $f$. On the affine chart the pullback of $\Gamma_d$ by $\Phi_d$ has equation $z_m^2=0$, so its reduction is $L=\{z_m=0\}$. The reduced inverse image on $M$ is bounded above as a divisor by $\sigma^*L$. The projection formula gives $\sigma_*(\sigma^*L)=kL$, and $\Phi_d$ maps $L$ isomorphically onto the affine hypersurface $B_d=\{w_m=w_1^d\}$. Thus $\tau_*((f^*D)_{\rm red})\le k[B_d]$. Computing the counting integrals on the Euclidean base gives
\[
           \limsup_{r\to\infty}
           \frac{\overline N_f(r,D)}{2\log r}\le kd.
\]
Here the coefficient for $B_d$ is its projective degree $d$, by Theorem~\ref{thm:intrinsic-asym} on the standard compactification $\PP^m$. It follows that
\[
     \liminf_{r\to\infty}
     \frac{T_{f,K_V(D)}(r)-\overline N_f(r,D)}{T_{f,A}(r)}
                 \ge\frac{d-2m}{2m}>0 .
\]
The inequality therefore fails even after deleting a set of radii of finite linear measure. For $\sigma=\mathrm{id}_{\C^m}$ this gives the asserted failure on $\C^m$, whereas the identity projection satisfies the universal theorem by Theorem~\ref{cor:all-holomorphic}.
\end{proof}

\subsubsection{Two complete distance metrics on the same affine plane}
\label{sec:coh-metrics}
\begin{thm}\label{thm:coh-two-metrics}
For every integer $d\ge3$ there is a smooth compactification
$X$ of $M=\C^2$ with reduced simple normal crossing boundary $E$ and
two complete smooth Hermitian metrics on $M$ whose squared distance functions from the origin satisfy
\eqref{eq:coh-log-end} at infinity. Their boundary classes $p_0,p_1$
satisfy
\[
       (K_X+E)\cdot p_0=-2,\qquad
       (K_X+E)\cdot p_1=d(d-3).
\]
For $d\ge4$ the universal bounded-error second main inequality for
extendible equidimensional maps thus holds for the first metric and
fails for the second. The single map $M\hookrightarrow X$ with target
divisor $E$ already distinguishes the metrics.
\end{thm}
\begin{proof}[Proof of Theorem~\ref{thm:coh-two-metrics}]
Write $z=(x,y)$, $s=|x|^2+|y|^2$, and $Q=x^d+y^d$. Take a smooth
nondecreasing function $\chi(s)$ which is zero near $0$ and one for
$s\ge2$. Fix $\varepsilon>0$ small and put
\[
 G_0=s,\qquad
 G_1=s+\varepsilon^2\chi(s)|Q|^2,\qquad \rho=\sqrt{G_1}.
\]
The function $G_1$ is strictly plurisubharmonic. Indeed the perturbation
has bounded Levi form on the compact transition annulus, and outside
that annulus it is plurisubharmonic. Along every ray from the origin
$G_1$ has strictly positive radial derivative away from zero, by
homogeneity of $Q$. Give $M$ the Euclidean metric for $G_0$. For $G_1$
take the Hermitian length element
\[
                F(z;v)=|\nabla_{\mathrm{eucl}}\rho(z)|\,|v|.
\]
This is positive off the origin and extends there as the Euclidean norm,
since $\rho=|z|$ in a neighborhood of zero. The inequality
$|d\rho(v)|\le F(z;v)$ gives $d_F(0,z)\ge\rho(z)$. The descending
flow of $-\nabla_{\mathrm{eucl}}\rho/|\nabla_{\mathrm{eucl}}\rho|^2$ has unit
$F$-speed and lowers $\rho$ at rate one. It continues across each
compact annulus of positive levels and reaches zero after time $\rho(z)$.
This proves $d_F(0,z)=\rho(z)$. Its distance balls about the origin
are relatively compact, so $F$ is complete.

Consider the rational map from $\PP^2$ to $\PP^3$ induced by the affine
graph map $(x,y)\mapsto[1:x:y:\varepsilon Q(x,y)]$. Write $S$ for
the closure of this graph in $\PP^3$, with coordinates $[W:A:B:Z]$.
It is the degree $d$ surface
\[
                   W^{d-1}Z=\varepsilon(A^d+B^d).
\]
Take a resolution of the graph of the rational map and resolve its
boundary, giving morphisms $\pi_2:X\to\PP^2$ and $\pi_3:X\to S$.
We choose the resolution to be an isomorphism over $\C^2$ and over
$S\setminus\{[0:0:0:1]\}$ on the latter side. Indeed the projection
$[W:A:B:Z]\mapsto[W:A:B]$ already defines a morphism there, and $S$
is smooth there with smooth boundary along each of its disjoint lines
away from the indicated point. On $X$ let $E=X\setminus\C^2$ be
reduced. The pullback by either projection of its hyperplane at
infinity is an effective divisor with full support $E$, since the graph
over either affine chart is the original affine graph. Denote the
classes of these pullbacks by $p_0,p_1$, respectively.

For the Fubini--Study metric write $\|W\|^2$ for the squared norm of
the section at infinity on either projective space. On the first chart
$G_0=\|W\|^{-2}-1$, and on the graph near infinity
$G_1=\|W\|^{-2}-1$ for the second chart. Therefore
$\log G_j+\log\|W\|^2=\log(1-\|W\|^2)$ near the boundary on the
corresponding model. Its pullback is smooth across $E$, which proves
\eqref{eq:coh-log-end} with the positive multiplicities of the
corresponding pullback divisor.

A general line in $\PP^2$ misses the finitely many exceptional images of
the birational morphism $\pi_2$. Its strict transform $C_0$ has genus
zero, $C_0^2=1$ and $E\cdot C_0=1$. Adjunction gives
$(K_X+E)\cdot p_0=-2$. A general plane in $\PP^3$ avoids the singular
point of $S$ and cuts out a smooth plane curve $C_1$ of degree $d$.
It meets the $d$ distinct boundary lines transversely in $d$ points.
On $X$ we have $C_1^2=d$ and $E\cdot C_1=d$. Its genus is
$(d-1)(d-2)/2$, so adjunction gives
\[
   (K_X+E)\cdot p_1=2g(C_1)-2-C_1^2+E\cdot C_1=d(d-3).
\]
For the inclusion and target divisor $E$ all counting functions of
$E$ vanish on $M$, and its ramification divisor is empty. By
Theorem~\ref{thm:intrinsic-asym} the discrepancy for this map is
$-4\log r+O(1)$ in the Euclidean metric and
$2d(d-3)\log r+O(1)$ in the second metric. At $d=3$ the second
metric realizes the zero-intersection case. For $d\ge4$ its positive
discrepancy cannot be absorbed in $o(\log r)$ even along a sequence.
For any ample bundle $A$ on $X$ its characteristic for this inclusion
is asymptotic to $2(A\cdot C_1)\log r$, with $A\cdot C_1>0$.
The second metric therefore fails even the $o(T_{f,A})$ inequality.
The first metric satisfies that inequality for all full-rank holomorphic
maps by Theorem~\ref{cor:all-holomorphic} applied to the identity
projection of $\C^2$. Thus the answer for the full class of holomorphic
maps can change with the metric on a fixed complex manifold.
\end{proof}

\subsection{Distance radii controlled by a compactifiable projection}

The finite projection supplies an exhaustion \(u=\|\pi\|^2\).
We now compare its characteristic with the characteristic of an actual
Finsler distance. The comparison involves two factors: the change in
the Levi form along a common level and the change in the logarithmic
radius. Their product gives the power \(b(t)^m\) in
\eqref{eq:arb-transfer} below.

\begin{thm}\label{thm:arb-transfer}
Let $\pi:M\to\C^m$ be a compactifiable finite projection as in
Section~\ref{sec:coh-trans}, and write $u=\|\pi\|^2$.
Suppose a complete smooth complex Finsler metric on $M$ has squared
distance $G=d_F(o,\cdot)^2$ smooth and plurisubharmonic on $M$.
Assume that, outside a compact set,
\[
  \sqrt G=\varphi(\sqrt u),\qquad
  b(s)=\frac{s\varphi'(s)}{\varphi(s)}\longrightarrow a>0 ,
\]
where $\varphi$ is positive, smooth and strictly increasing on a tail,
with bounded derivative there. Let $f:M\to V$ be holomorphic of generic
rank $m$ into a smooth projective $m$-fold, and assume $f$ has no
meromorphic extension to the projective compactification associated to
$\pi$. For any reduced simple normal crossing divisor $D$ on $V$ and
any ample reference bundle $A$ with positive curvature,
\[
 T^F_{f,K_V(D)}(r)\le\overline N^F_f(r,D)+o(T^F_{f,A}(r))
\]
outside a set of finite linear measure in the distance variable $r$.
There is no sign restriction on the logarithmic canonical degree of the
source.
\end{thm}
\begin{proof}[Proof of Theorem~\ref{thm:arb-transfer}]
\emph{Comparison of the radial integrals.}
Use a superscript \(\pi\) for the characteristic \eqref{eq:char} based
on $u$. For a closed smooth $(1,1)$-form or an effective divisor current
$H$ on $M$ write
\[
 v_H(s)=s^{2-2m}\int_{\{u<s^2\}} H\wedge(dd^cu)^{m-1}.
\]
We claim that for any sufficiently large fixed regular $S$, and $s>S$,
\begin{equation}\label{eq:arb-transfer}
 \mathcal T_H^F(\varphi(s))
 =\mathcal T_H^F(\varphi(S))+
      2\int_S^s b(t)^m v_H(t)\,\frac{dt}{t}.
\end{equation}
Indeed the sublevels of $G$ at $\varphi(t)^2$ and of $u$ at $t^2$
agree for large $t$. Write $h(t^2)=\varphi(t)^2$. For $m\ge2$, by
Stokes' theorem on the common sublevel the integral with the factor
$(dd^cG)^{m-1}$ is the boundary integral with the factor
$d^cG\wedge(dd^cG)^{m-2}$. On the boundary $du$ restricts to zero,
so that the latter factor is
$h'(t^2)^{m-1}d^cu\wedge(dd^cu)^{m-2}$. A second application of
Stokes' theorem gives $h'(t^2)^{m-1}$ times the integral with
$(dd^cu)^{m-1}$. For a divisor, apply this argument on a resolution
of each of its components, with its multiplicity. Regular values on
these resolutions suffice for the radial integral by Sard's theorem.
For $m=1$ the two inner integrals are equal directly. Substituting
$h'(t^2)=\varphi(t)\varphi'(t)/t$ and $r=\varphi(t)$ gives
\eqref{eq:arb-transfer}.

\smallskip\noindent\emph{Transfer of the relative error.}
Put \(T=T^\pi_{f,A}\). Lemma~\ref{lem:coh-growth} gives
$T(s)/\log s\to\infty$, since a rational map on $M$ would extend
meromorphically. For $H=f^*c_1(A)$ we have $v_H\ge0$, and
\eqref{eq:arb-transfer} gives
\[
 T^F_{f,A}(\varphi(s))=a^m T(s)+o(T(s)).
\]
Indeed, given $\epsilon>0$, discard an initial bounded interval so
that $|b^m-a^m|<\epsilon$ on the remainder and integrate against the
positive measure $2v_H(t)\,dt/t$. The absolute value of the curvature
of $K_V(D)$ is bounded in the sense of forms by a constant multiple
of $c_1(A)$ on the compact target. Thus the same argument gives
\[
 T^F_{f,K_V(D)}(\varphi(s))=
       a^m T^\pi_{f,K_V(D)}(s)+o(T(s)).
\]
For $H=[(f^*D)_{\red}]$, its $\pi$-characteristic is nonnegative and
bounded by $C T(s)+O(1)$. This follows from the projection-ball first
main theorem for $D$, with its defining section scaled to have norm
at most one, and the curvature bound on the target. Splitting the
integral at the same fixed radius therefore gives
\[
 \overline N^F_f(\varphi(s),D)=
             a^m\overline N^\pi_f(s,D)+o(T(s)).
\]
In the proof of Theorem~\ref{cor:all-holomorphic}, the estimate for
nonrational $f$ follows from Yamanoi's theorem \cite[Theorem~4.1.3]{Yamanoi2004}
and the $O(\log s)$ growth of the algebraic branch divisor, regardless
of the sign of the source degree. Apply that estimate in $s$ and
substitute the preceding three formulas. The exceptional set in $s$
has finite linear measure, and its image under $\varphi$ has finite
linear measure because $\varphi'$ is bounded. This proves the claim.
\end{proof}

\begin{exa}\label{exa:arb-power}
On $\C^m$ fix $0<a\le1$ and set
\[
 \varphi(s)=\sqrt{(1+s^2)^a-1},\qquad
 F(z,v)=\varphi'(|z|)\,|v|.
\]
Near zero one has $\varphi(s)=s\,k(s^2)$ with $k$ smooth and positive,
so $F$ is smooth as a Hermitian length element there. Radial segments
have length $\varphi(|z|)$, and integration of
$|d(\varphi(|z|))|\le F$ gives the reverse distance bound for all paths.
Since $\varphi(s)\to\infty$, $F$ is complete. Its squared distance has
positive Levi form since for $h(v)=(1+v)^a-1$ both $h'(v)$ and
$h'(v)+vh''(v)=a(1+v)^{a-2}(1+av)$ are positive. Finally $\varphi'$
is bounded and $s\varphi'(s)/\varphi(s)\to a$. Thus the conclusion
holds on these actual balls in every dimension.
\end{exa}

\section{The second main theorem for a fixed distance metric}
\label{sec:fixed-universal}

We now fix the metric and the center. To test the second main
inequality we use a projective embedding of each target. A change of
the projective metric gives one test. The tangent planes of the
embedded variety and the reduced inverse image of a hyperplane give
the other.

Fix a connected complex $m$-fold $M$, $m\ge2$, a complete smooth
complex Finsler length metric $F$, a center $o$ and an initial radius
$r_0>0$. Write $G=d_F(o,\cdot)^2$. For a smooth closed $(1,1)$-form
or an effective divisor current $H$ let
\begin{equation}\label{eq:fixed-functional}
 \mathcal L_r(H)=2\int_{r_0}^r t^{1-2m}
      \int_{\{G<t^2\}}H\wedge(dd^cG)^{m-1}\,dt .
\end{equation}
For example, a continuous plurisubharmonic $G$ gives the mixed
products of Bedford and Taylor, using restriction to the divisor for
its counting function. Throughout the first theorem the radial
functional is positive on positive closed forms and on effective
divisor currents, and commutes with the hyperplane average in
Lemma~\ref{lem:fixed-means}. These hypotheses hold for the preceding
mixed products. Propositions~\ref{prop:fixed-surface-annulus}
and~\ref{prop:fixed-level-levi} give other cases. We require that
the characteristic of a full-rank map for a positive polarization
be positive on a tail so that relative errors are defined. The same
lower endpoint is used in every term. The signed interpretation of
\eqref{eq:fixed-functional} is treated separately below.

Fix also the meaning of nonextension. For a smooth compact complex
manifold $X$ containing $M$ as a dense open set, a meromorphic
extension to $X$ is a meromorphic map $\widehat f:X\dashrightarrow V$
whose restriction to $M$ agrees with $f$. One can prescribe $X$ and
require no extension to this $X$, or require no extension to any such
compactification. In the test below use the same choice on both
sides. If no particular compactification is specified we use the
second convention. All the constructions respect either choice.

Take $N=2m+1$. On $M$ consider tuples $s=(s_0,\ldots,s_N)$ of
holomorphic sections of one line bundle without a common zero. Some
sections may vanish identically. Require that the tuple have generic
projective differential rank $m$ and that its homogeneous polynomial
relations define a smooth $m$-dimensional projective variety $Z_s$,
using the ideal of all homogeneous polynomials vanishing identically
on $s$. Require also that the ratios $s_i/s_h$, for one $s_h$ not
identically zero, have no simultaneous meromorphic extension in the
chosen sense. This is independent of $h$. Indeed ratios of coordinates
of a meromorphic extension are meromorphic. Conversely simultaneously
meromorphic coordinates give a meromorphic map to projective space
by clearing local denominators, and its image lies in $Z_s$ by the
polynomial relations. We call such a tuple \emph{admissible}.
An admissible map in this section is a nonextendible holomorphic
map of generic rank $m$ to a smooth projective $m$-fold, with the
same convention for extension. We write $f_s=[s_0:\cdots:s_N]$ only to express
the relation to projective geometry.

Choose a unit column vector $\xi$ in $\C^{N+1}$ with the unitary
invariant probability measure on the sphere. Write $\xi^*$ for its
conjugate transpose, $I$ for the identity and $Q^{1/2}$ for the
positive Hermitian square root of a positive definite Hermitian
matrix $Q$. Define $C_s(r;Q)$ as the average of
$\mathcal L_r([\operatorname{div}(\xi^*Q^{1/2}s)])$, counting with
multiplicities, and put $C_s(r)=C_s(r;I)$. Tuples defining the same
projective coordinates in different local frames give the same
divisors. Compute the maximal minors of the matrix whose rows are
$s,\partial_1s,\ldots,\partial_ms$ in holomorphic coordinates and a
local frame. Their common vanishing divisor has, along each prime
divisor, coefficient equal to the minimum vanishing order of the
minors that are not identically zero. Divide the minors locally by an
equation of this divisor and denote the resulting projective tuple
by $j_s$. Lemma~\ref{lem:fixed-gauss}
shows that it has no base points. Write $C_j(r)=C_{j_s}(r;I)$,
using uniform coefficients in the space of its minors. Finally, if
the coordinate hyperplane $H_0=\{Z_0=0\}$ cuts out a reduced simple
normal crossing divisor on $Z_s$, put
\[
 n_s^{[1]}(r,H_0)=\mathcal L_r\bigl([(\operatorname{div}s_0)_{\red}]\bigr).
\]
This counts a source component once even if it maps into several
components of the hyperplane section.

\begin{thm}[Fixed metric and center]\label{thm:fixed-universal}
Under the positive functional hypotheses above, the following
statements are equivalent.
\begin{enumerate}
\item[\textup{(i)}] For every nonextendible holomorphic map $f:M\to V$
of generic rank $m$ into a smooth projective $m$-fold, every reduced
simple normal crossing divisor $D$ (including the empty divisor),
every smooth metric on $K_V(D)$ and every positively metrized ample
reference bundle $A$,
\[
 T_{f,K_V(D)}(r)\le\overline N_f(r,D)+o(T_{f,A}(r))
\]
outside a set of finite linear measure.
\item[\textup{(ii)}] Every admissible tuple satisfies both of the
following tests, with errors outside sets of finite linear measure:
\begin{align}
C_s(r;Q)-C_s(r)&=o(C_s(r)), \label{eq:fixed-invariant}\\
 C_j(r)&\le m C_s(r)+n_s^{[1]}(r,H_0)+o(C_s(r))
                  \label{eq:fixed-jet}
\end{align}
where \eqref{eq:fixed-invariant} is required for every positive
Hermitian matrix $Q$ with rational real and imaginary entries,
and \eqref{eq:fixed-jet} is required when $Z_s\cap H_0$ is a
reduced simple normal crossing hyperplane divisor.
\end{enumerate}
The exceptional sets may depend on the data tested. For a fixed
tuple one can use the same exceptional set for all the matrices in
\eqref{eq:fixed-invariant}. If the assertion is requested at every
center, the criterion is imposed at every center of the fixed metric.
\end{thm}

In the positive-current realizations below, the first test also has a
cohomological interpretation. Push the positive radial
functional forward by $f_s$ and normalize it by $C_s(r)$. It is then
a positive current of bidimension $(1,1)$ on $Z_s$ of mass one in the
hyperplane metric. By Lemma~\ref{lem:fixed-means}, the first test says
that, outside a finite-length set, this family tends to zero on all
forms $dd^c\phi$. Equivalently every weak cluster current on that
complement is $dd^c$-closed. Compactness of positive currents of
bounded mass on $Z_s$ proves the equivalence. In bidimension $(1,1)$ a current acts on smooth $(1,1)$-forms.
The real Bott--Chern group $H^{1,1}_{\rm BC}(Z_s,\mathbb R)$
consists of the $d$-closed real $(1,1)$-forms modulo the forms
$dd^c\phi$ for smooth real $\phi$. A $dd^c$-closed current thus
assigns the same value to all representatives of a Bott--Chern class. The second test measures the reduced
incidence of a specific hyperplane and also uses the tangent planes
of the projective image. Both tests are given by scalar divisor
integrals on $M$. The finite bound is on the number of sections in
one tuple. The family of tuples itself can be infinite.

\subsection{Hyperplane means and the choice of target metric}

For a real function $v$ of the radius write $\limsup_{\rm fl}v$ for
\[
 \inf_{|E|<\infty}\ \limsup_{\substack{r\to\infty\\r\notin E}}v(r),
\]
where the sets of radii are measurable and length is measured by $dr$.
The condition $\limsup_{\rm fl}v\le c$ is equivalent to
$v(r)\le c+o(1)$ off a single set of finite length. Indeed for every
$j$ take a finite-length set $E_j$ outside which the upper limit is
at most $c+1/j$. Choose $R_j\uparrow\infty$ so that
$|E_j\cap[R_j,\infty)|<2^{-j}$ and take the union of these tails.
Outside this union each of the upper bounds holds in the limit.
The same construction gives a common exceptional set for any countable
family of tests having their own finite-length exceptional sets.

Let $V$ be smooth projective, $A$ very ample, and
$\iota:V\hookrightarrow\PP^n$ an embedding given by sections of $A$.
Let $u:M\to V$ be holomorphic of generic full rank, and denote the
pulled-back system by $s$. In a local frame view $s$ as a column vector.
For a positive Hermitian matrix $Q$ and a unit column vector $\xi$
chosen with unitary invariant probability measure $d\sigma$, the
function $\xi^*Q^{1/2}s$ in this frame defines a global zero divisor
$Z_{\xi,Q}$. Sections vanishing identically may be discarded on a
null set. Write
\[
 C_s(r;Q)=\int \mathcal L_r([Z_{\xi,Q}])\,d\sigma(\xi),
 \qquad C_s(r)=C_s(r;I),
\]
using one initial radius throughout. The mean zero current of a random holomorphic section gives the
curvature of the associated projective metric, as in
\cite{ShiffmanZelditch1999}. We apply this identity to one linear
system, at fixed degree, and keep its normalization explicit.
In the following lemma the radial operator is positive on positive currents, and $C_s(r)>0$ for all
sufficiently large $r$. These assumptions are all that is needed for
the comparison estimates once the hyperplane means are defined.

\begin{lem}\label{lem:fixed-means}
Put $\omega=\iota^*\omega_{\rm FS}$. With the normalization
$dd^c\log|z|^2=[0]$, one has the exact identities
\[
 \begin{split}
 C_s(r)&=\mathcal L_r(u^*\omega),\\
 C_s(r;Q)-C_s(r)
   &=\mathcal L_r\bigl(dd^c(\phi_Q\circ u)\bigr),\qquad
 \phi_Q=\left.\log\frac{Z^*QZ}{Z^*Z}\right|_{\iota(V)} .
 \end{split}
\]
The following conditions are equivalent.
\begin{enumerate}
\item[\textup{(i)}] For every positive Hermitian $Q$ with rational real
and imaginary entries, $(C_s(r;Q)-C_s(r))/C_s(r)$ tends to zero
outside a finite-length set.
\item[\textup{(ii)}] There exists one finite-length set $E$ such that,
for every real $\phi\in C^\infty(V)$,
\[
 \frac{\mathcal L_r(dd^c(\phi\circ u))}{C_s(r)}
                  \longrightarrow0\qquad(r\to\infty,\ r\notin E).
\]
\end{enumerate}
The embedding and its degree are fixed throughout the tests in
\textup{(i)}.
\end{lem}
\begin{proof}[Proof of Lemma~\ref{lem:fixed-means}]
For each nonzero vector $v$, unitary invariance gives
\[
       \int\log|\xi^*v|^2\,d\sigma(\xi)=\log|v|^2+c_n
\]
with $c_n$ finite. On a relatively compact coordinate chart on which
the system is represented by a nonvanishing vector, the logarithm has
a common upper bound and its averaged absolute value is locally
bounded by this identity. Poincar\'e--Lelong and Fubini now give
$\int[Z_{\xi,Q}]\,d\sigma=dd^c\log(s^*Qs)$ locally as currents.
Taking the radial integrals gives the two identities. For smooth
ball weights this last interchange is integration of positive measures.
If the weights are mixed Bedford--Taylor powers of a continuous
plurisubharmonic squared distance $G$, the same interchange holds
at each power. Indeed, assuming it at one power, multiply the
coefficient measures by the locally bounded continuous function $G$
and apply $dd^c$ distributionally to pass to the next. Testing against
compactly supported smooth forms justifies this operation by Fubini,
since the averaged coefficient masses at the preceding power are
locally finite. The resulting current is positive with locally finite
mass. Tonelli then applies to the sublevels and the radial integration.

By the countable diagonal construction above, under \textup{(i)} one
may work outside the same $E$ for all its tests. For a real smooth
function $\psi$ on $V$ set
\[
 L_r(\psi)=\mathcal L_r(dd^c(\psi\circ u))/C_s(r).
\]
Fix a $C^2$ norm on $V$. A constant $K$ independent of $\psi$ satisfies
$-K\|\psi\|_{C^2}\omega\le dd^c\psi\le K\|\psi\|_{C^2}\omega$, by
compactness. Positivity and the first identity give
$|L_r(\psi)|\le K\|\psi\|_{C^2}$ uniformly in $r$. Consequently the
real functions on which $L_r$ tends to zero off $E$ form a closed
linear subspace in $C^2(V)$. This space contains the constants and,
by continuity in $Q$, every $\phi_Q$ for positive Hermitian $Q$.

For any Hermitian $H$ let $x_H=Z^*HZ/(Z^*Z)$ on $V$. The space just
described contains $\log(1+t x_H)$ for all real $t$ near zero, by
taking $Q=I+tH$. Its $k$th derivative in $t$ at zero belongs to the
same space, since the finite difference quotients converge in $C^2(V)$.
This derivative is $(-1)^{k-1}(k-1)!x_H^k$. Varying $H$ and
polarizing the powers shows that all polynomials in the real and
imaginary parts of the entries of $ZZ^*/(Z^*Z)$ belong to the space.
The projector map is a smooth embedding of $\PP^n$ into the real vector
space of Hermitian matrices. Its restriction embeds the compact smooth
manifold $V$. Any smooth function on $V$ extends to a smooth compactly
supported function of the matrix entries, by a tubular neighborhood
and a cutoff. On a box containing the image, such a function can be
approximated by real polynomials together with its derivatives of
order at most two. For example, convolve the extension on Euclidean
space with a Gaussian. The convolutions converge in $C^2$ on the box,
and each extends to an entire function of the complexified coordinates
whose Taylor polynomials converge there with their derivatives.
Restricting to $V$ gives the required $C^2$ density. This proves
\textup{(ii)}, and its converse follows by taking $\phi=\phi_Q$.
\end{proof}

\begin{rem}\label{rem:fixed-empty-test}
Suppose the second main assertion tests all smooth metrics on the
target logarithmic canonical line bundle and permits the empty reduced
divisor. Then the conditions of Lemma~\ref{lem:fixed-means} are
necessary for each mapping in that assertion. In fact fix a smooth
curvature form $\theta$ on $K_V$. Since $|\theta|\le c\omega$ in the
sense of forms, the ratio $\mathcal L_r(u^*\theta)/C_s(r)$ lies in
$[-c,c]$. In the empty-divisor inequality use each of the curvatures
$\theta+k\,dd^c\phi_Q$ and $\theta-k\,dd^c\phi_Q$, with $k$ a positive
integer. It gives $\limsup_{\rm fl}|L_r(\phi_Q)|\le c/k$. Letting
$k\to\infty$ yields condition \textup{(i)}. Thus cohomological
invariance of normalized curvature averages has to be tested when the
radial weights are fixed.
\end{rem}

\subsection{The tangent planes and a prescribed hyperplane section}

We need to realize a prescribed section as a coordinate after projection.
The secant variety controls the projective dimension required for an
embedding \cite{Harris1992}. Here the center of projection must also lie
in the hyperplane of the prescribed section.

\begin{lem}\label{lem:fixed-projection}
Let $V$ be a smooth projective $m$-fold, $L$ very ample, and
$B\in |L|$ a divisor. There is an embedding
$i:V\hookrightarrow\PP^{2m+1}$ such that
$i^*\cO(1)=L$ and $B=i^*\{Z_0=0\}$ as divisors.
\end{lem}
\begin{proof}[Proof of Lemma~\ref{lem:fixed-projection}]
Use the complete linear system of $L$ to embed $V$ into $\PP^d$
and let $H$ be the hyperplane corresponding to the given section.
If $d\le2m+1$, a linear inclusion followed by a projective linear
change of coordinates suffices. Otherwise let $S$ be the closure
of the union of secant lines of $V$. It is irreducible and has
dimension at most $2m+1$, by varying two points and then one point
on their line. It contains the embedded tangent lines since $V$
is smooth. As $V\not\subset H$, the intersection $S\cap H$ has
dimension at most $2m$. A general linear subspace of $H$ of dimension
$d-2m-2$ misses $S\cap H$. Indeed the sum of the two dimensions is
at most $d-2$, whereas $\dim H=d-1$. Projection from this subspace
separates both points and tangent directions on $V$, so it is a
closed embedding of $V$ into $\PP^{2m+1}$. It uses a base point free
subsystem of $L$. Since the center lies in $H$, the section defining
$B$ belongs to the subsystem and can be taken as its first coordinate.
\end{proof}

For the second test, consider the projective Gauss map which sends a
smooth point of the embedded target to its projective tangent plane
\cite{Tevelev2005}. The next lemma identifies the line bundle measured
by the Pl\"ucker coordinates of this map. The Grassmannian
$\operatorname{Gr}(m+1,N+1)$ parametrizes the $(m+1)$-dimensional
vector subspaces of $\C^{N+1}$. The Pl\"ucker embedding sends the
span of $v_0,\ldots,v_m$ to $[v_0\wedge\cdots\wedge v_m]$.
We write $\cO_{\rm Pl}(1)$ and $\omega_{\rm Pl}$ for the hyperplane
bundle and Fubini--Study form induced by this embedding.

\begin{lem}\label{lem:fixed-gauss}
Put $N=2m+1$. Let $s=(s_0,\ldots,s_N)$ be a tuple without common
zeros of sections of a holomorphic line bundle on $M$. Suppose its
map $f_s$ has generic rank $m$ and its projective image closure $Z$
is a smooth $m$-fold. Here and below projective image closure means
Zariski closure. In local coordinates and a frame of the line bundle,
form the maximal minors of the matrix with rows
\[
          s,\quad \partial_1s,\quad\ldots,\quad \partial_m s .
\]
After removing their common divisor these minors have no common zero
and give the projective map $j_s=\gamma_Z\circ f_s$, where $\gamma_Z$
is the Pl\"ucker map of embedded tangent planes. Let $C_s$ and $C_j$
be the means of the full counting functions of hyperplane sections
of these two maps under the corresponding Fubini--Study hyperplane
probabilities. If $B=Z\cap H$ is a hyperplane divisor, the smooth
metric induced by the two projective metrics on $K_Z(B)$ satisfies
\[
                 T_{f_s,K_Z(B)}(r)=C_j(r)-mC_s(r).
\]
\end{lem}
\begin{proof}[Proof of Lemma~\ref{lem:fixed-gauss}]
Near a point of $Z$ take local coordinates $u_1,\ldots,u_m$ and a
holomorphic nonvanishing homogeneous lift $v(u)$ of the embedding.
The wedge $v\wedge\partial_{u_1}v\wedge\cdots\wedge\partial_{u_m}v$
never vanishes. Locally $s=h(v\circ f_s)$ for a holomorphic unit $h$.
Wedging its rows and applying the chain rule gives this same wedge
evaluated at $f_s$, times $h^{m+1}\det(\partial u(f_s)/\partial z)$.
Thus removal of the common Jacobian factor gives the asserted map
also at the critical points. Changes of local frames or coordinates
only multiply the wedge by a unit.

Let $S_Z$ be the rank $m+1$ bundle of these affine tangent spaces
inside the trivial bundle with fiber $\C^{N+1}$. The line spanned
by $v$ and the tangent directions modulo this line give the exact
sequence
\[
 0\longrightarrow \cO_Z(-1)\longrightarrow S_Z
   \longrightarrow T_Z\otimes\cO_Z(-1)\longrightarrow0 .
\]
Hence $\gamma_Z^*\cO_{\mathrm{Pl}}(1)=\det S_Z^*
=K_Z\otimes\cO_Z(m+1)$, and $K_Z(B)$ is the tensor product of
this line bundle and $\cO_Z(-m)$. The Fubini--Study Crofton identity
gives $C_j=\mathcal T_{j_s^*\omega_{\mathrm{Pl}}}$ and
$C_s=\mathcal T_{f_s^*\omega_{\mathrm{FS}}}$. This includes a
constant $j_s$, for which the first characteristic is zero. Additivity
in the curvature currents proves the formula with the common initial
radius and without an additive constant.
\end{proof}

\begin{lem}\label{lem:fixed-cut}
Suppose that for the admissible maps the normalized characteristic
of $dd^c(v\circ f)$ is $o(1)$ outside a set of finite linear measure
for every smooth real function $v$ on the target, with normalization
by an ample characteristic. Suppose also that the scalar test
\[
 C_j(r)-mC_s(r)\le n_s^{[1]}(r,\{Z_0=0\})+o(C_s(r))
\]
holds off such a set for every admissible tuple whose first
hyperplane section on $Z$ is reduced with simple normal crossings.
Here $n_s^{[1]}$ denotes the integrated reduced count. Then the
truncated inequality holds for every admissible map, every reduced
simple normal crossing divisor $D$ (including $D=0$), and every
smooth metric on $K_V(D)$.
\end{lem}
\begin{proof}[Proof of Lemma~\ref{lem:fixed-cut}]
Fix $f:M\to V$, an ample $A$ with positive curvature, and $D$.
Write $T=T_{f,A}$. Positive smooth forms associated to any other
positive ample metric on the compact target are bounded above and
below by constant multiples of $c_1(A)$. Thus the ample normalization
changes only by bounded positive factors. Choose $k$ so large that
$L=A^k$ and $L(-D)$ are very ample. Give $L(-D)$ the Fubini--Study
metric of its complete linear system, and put $T_E=T_{f,L(-D)}$.
In particular $0\le T_E\le C T$. Let $E_t$ be its hyperplane sections
with Fubini--Study probability $d\nu(t)$. For almost every $t$,
$B_t=D+E_t$ is reduced with simple normal crossings. In fact a
general section contains no component of $D$ and meets every smooth
stratum transversely by Bertini's theorem. The exceptional parameter
set is contained in a proper algebraic subset.

For each such $t$, Lemma~\ref{lem:fixed-projection} gives an embedding
into the prescribed ambient space with $B_t$ as first hyperplane.
Composing with $f$ preserves admissibility, since the embedding is
an isomorphism onto its closed image. Apply the scalar test and
Lemma~\ref{lem:fixed-gauss}. Both metrics are smooth Hermitian metrics on the same line bundle
$K_V(B_t)=K_V(D)\otimes L(-D)$. Their curvature forms therefore differ
by $dd^c$ of a smooth function on $V$, obtained from the logarithm
of the metric ratio \cite{Huybrechts2005}. By hypothesis that change contributes $o(T)$, outside a set
of finite linear measure which may depend on $t$. The characteristic
$C_s$ for this embedding is at most a constant depending on $t$ times
$T$. Consequently for each good $t$,
\[
 T_{f,K_V(D)}+T_E
 \le\overline N_f(D)+N_f(E_t)+o(T)
\]
outside a set of finite linear measure. Here the reduced divisor of
the union has multiplicity at most the sum of the reduced divisor
over $D$ and the full divisor over $E_t$, also where they meet.

If the required conclusion were false, there would be an
$\epsilon>0$ and a measurable set $S$ of infinite linear measure on
which $(T_{f,K_V(D)}-\overline N_f(D))/T>\epsilon$.
Indeed, if every positive threshold has a bad set of finite length,
discard a tail of length at most $2^{-n}$ of the bad set for
threshold $1/n$ and take the union of these tails. The positive
part of the normalized error then tends to zero on its complement.
For each good $t$ put
\[
        h_t(r)=\left(\frac{T_E(r)}{T(r)}
                +\frac{\epsilon}{2}-\frac{N_f(r,E_t)}{T(r)}
                \right)_+ .
\]
At all sufficiently large $r\in S$ outside the exceptional set for
this $t$, the preceding inequality gives $h_t(r)=0$.
Also $0\le h_t\le C+\epsilon/2$. Thus its mean over
$S\cap[r_1,R]$ tends to zero as $R\to\infty$, where $r_1$ is any
fixed sufficiently large radius with $T(r_1)>0$. By bounded
convergence the integral of these means in $t$ tends to zero.
On the other hand the Crofton identity gives
$\int N_f(r,E_t)\,d\nu(t)=T_E(r)$ at every radius. The scalar
counts are measurable by incidence integration. Since the
positive part dominates its argument, the $t$-mean of $h_t(r)$
is at least $\epsilon/2$. Fubini's theorem gives a contradiction.
\end{proof}

\begin{proof}[Proof of Theorem~\ref{thm:fixed-universal}]
\emph{Necessity of the two tests.}
Assume \textup{(i)}. Apply it to $f_s$ with the empty divisor and vary
the metric on $K_{Z_s}$. Remark~\ref{rem:fixed-empty-test} proves
\eqref{eq:fixed-invariant}. For the second test use the divisor
$Z_s\cap H_0$ and the metric on its logarithmic canonical line
bundle from Lemma~\ref{lem:fixed-gauss}. Its characteristic is exactly
$C_j-mC_s$, its reduced count is $n_s^{[1]}(r,H_0)$, and the reference
characteristic is $C_s$. This proves \eqref{eq:fixed-jet}.

\smallskip\noindent\emph{Sufficiency.}
Assume \textup{(ii)}. Given an admissible map into a
smooth projective target, embed that target by a very ample system
in $\PP^{2m+1}$ using Lemma~\ref{lem:fixed-projection}. The tuple
on the source is admissible. By Lemma~\ref{lem:fixed-means} the
characteristic of the pullback of every $dd^c$-exact smooth
$(1,1)$-form with global smooth potential is negligible relative to
the ample characteristic. Positivity and comparison of positive
forms on the compact target allow any positive ample normalization.
The second test now gives the remaining hypothesis of
Lemma~\ref{lem:fixed-cut}, which proves \textup{(i)}.
\end{proof}

\subsection{What the distance supplies in dimensions two and higher}

\begin{prop}\label{prop:fixed-surface-annulus}
On a complex surface the positive radial integrals in the preceding
tests admit a first-order definition for every smooth complete complex
Finsler metric $F$, including metrics with a cut locus. Put
$G=d_F(o,\cdot)^2$. For a smooth closed $(1,1)$-form $H$ the formula is
\begin{equation}\label{eq:fixed-surface-annulus}
 \mathcal L_r(H)=\int_{\{r_0^2<G<r^2\}}
             H\wedge d\log G\wedge d^c\log G .
\end{equation}
For a prime divisor use the integral of
$d\log(G\circ\nu)\wedge d^c\log(G\circ\nu)$ on the corresponding
annulus of any resolution $\nu$ of the divisor. Both expressions
agree with \eqref{eq:char} for smooth $G$ and, for continuous
plurisubharmonic actual distances, with its mixed-current definition.
They are positive on positive forms and effective divisors and satisfy
the hyperplane mean identity in Lemma~\ref{lem:fixed-means}.
\end{prop}
\begin{proof}[Proof of Proposition~\ref{prop:fixed-surface-annulus}]
For smooth $G$ and a regular value $c>0$, Stokes gives
\[
 \int_{\{G<c\}} H\wedge dd^cG=\int_{\{G=c\}}H\wedge d^cG .
\]
In dimension two, putting $c=t^2$ changes $2t^{-3}\,dt$ into
$c^{-2}\,dc$. Integration of the boundary integral over $c$ gives
\eqref{eq:fixed-surface-annulus}. The same calculation on the
resolution of a divisor gives the stated formula there. The
integrand in \eqref{eq:fixed-surface-annulus} makes sense almost
everywhere since distance is locally Lipschitz in coordinates and
the lower radius is positive. The restricted function on the
resolution is locally Lipschitz as well. The definition is independent
of the resolution, since modifications are isomorphisms away from
proper analytic subsets of measure zero.

For a continuous plurisubharmonic actual distance square the same
identity follows by the weak chain rule, which we detail in this
dimension. For a smooth nonnegative function $w$ supported in a compact
interval of positive $c$, set $W(a)=\int_a^\infty w(c)\,dc$ and
choose $U$ with $U'=W$, subtracting the constant value of $U$ above
the interval. Then $U(G)$ has compact support and
\[
 dd^c U(G)=W(G)dd^cG-w(G)dG\wedge d^cG .
\]
This holds distributionally. Indeed on a chart regularize $G$ by
convolution. The regularizations converge locally uniformly and their
first derivatives converge strongly in $L^2_{\rm loc}$ since $G$
is locally Lipschitz. Their positive Hessians have locally bounded
mass by plurisubharmonicity and converge weakly. Multiplication by
the uniformly converging $W(G)$ factors gives the formula in the
limit. Pair with $H$ and integrate by parts. The same argument on a
resolved divisor uses the locally Lipschitz plurisubharmonic
function $G\circ\nu$. Now approximate
$w(c)=c^{-2}{\bf1}_{(r_0^2,r^2)}(c)$ in bounded fashion, with support
away from zero. On a level of positive Lebesgue measure the derivative
of a Lipschitz function is zero almost everywhere on that level.
This gives the limiting formula also when a restricted level has
positive area.

For the hyperplane mean identity write $\gamma=d\log G\wedge d^c\log G$
on the annulus and zero elsewhere, defining its coefficients arbitrarily
on the Lebesgue-null set of nondifferentiability. On regular coordinate
charts its coefficients are bounded on the compact annulus. The
averaged zero-divisor current is the smooth projective pullback
curvature. Equality of these positive currents gives equality of their
coefficient measures, so it continues to hold against bounded Borel
coefficient forms such as $\gamma$. In particular, for almost every
test hyperplane, the divisor gives zero area to the nondifferentiability
set, by testing with a positive smooth background form there. On its
regular locus away from this set the chain rule restricts $\gamma$ to
the differential of the restricted logarithm, as in the divisor
definition. The singular points of the reduced divisor have area zero,
and multiplicities are included. This proves the identity and the
asserted positivity. The normalization is positive on a tail for each
generically full-rank map on a noncompact surface. Indeed the weak
gradient of the distance is nonzero on a set of positive measure in
some annulus beyond $r_0$. Otherwise it would vanish almost everywhere
on the open set $d_F>r_0$, so the distance would be locally constant
there. This is impossible along a path crossing two larger distance
levels. On the full-rank locus, whose complement has measure zero,
the pullback of a positive polarization pairs strictly positively
with the weight wherever that gradient is nonzero.
\end{proof}

At a regular point $x$ of $\{G=c\}$ its complex tangent space is
$\ker\partial G_x\subset T_x^{1,0}M$. Levi pseudoconvexity for the
sublevel side means that $dd^cG$ is semipositive on this space. A
strongly positive $(k,k)$-form is a sum of products of $k$ forms
$i\lambda\wedge\bar\lambda$, with nonnegative coefficients, where
the $\lambda$ are complex linear covectors. For $k=0$ this means
a nonnegative scalar.

\begin{prop}\label{prop:fixed-level-levi}
Let $m\ge2$ and let $G$ be a smooth proper squared distance. Suppose
at each regular point of $G$ on the annuli in question the restriction
of $(dd^cG)^{m-2}$ to the complex tangent space of the level is
strongly positive or zero. This holds in particular if the regular
distance spheres are Levi pseudoconvex. Then the original
operator \eqref{eq:char} is nonnegative on smooth positive closed
$(1,1)$-forms and on effective divisors. Its hyperplane means satisfy
Lemma~\ref{lem:fixed-means}, even if $G$ itself has a negative Levi
direction. In dimension two the level condition is automatic.
\end{prop}
\begin{proof}[Proof of Proposition~\ref{prop:fixed-level-levi}]
For a regular level, apply Stokes to $H\wedge d^cG\wedge(dd^cG)^{m-2}$.
Integrate in the level and use $c=t^2$ as above. This gives
\[
 \mathcal L_r(H)=\int_{\{r_0^2<G<r^2\}}H\wedge G^{-m}
           dG\wedge d^cG\wedge(dd^cG)^{m-2}.
\]
At a critical point the last integrand is zero. At a regular point
take a unitary coframe with $\partial G$ proportional to its first
element. Wedging with $dG\wedge d^cG$ discards every coefficient of
$(dd^cG)^{m-2}$ having a first index. The remaining form is the
indicated power of the Levi form on the complex tangent space, so
the resulting $(m-1,m-1)$ weight is strongly positive. On a resolved
divisor the same Stokes calculation gives its pullback, which is
positive as well. Regular values on the manifold and on each
divisor resolution suffice by Sard's theorem and slicing. Thus the
annular formula pairs either type of data with a bounded positive
Borel weight on each compact annulus. Averaging the hyperplane
currents against that weight gives the required mean identity.
\end{proof}

\begin{exa}\label{exa:fixed-negative}
In every complex dimension $m\ge3$ the integral \eqref{eq:char} of
an effective divisor can be negative on genuine distance balls of a
complete smooth Hermitian metric. Write the coordinates on $\C^m$ as
$(z,y,w)\in\C^2\times\C\times\C^{m-3}$, and put $s=|z|^2$.
Take $g:[0,\infty)\to[0,\infty)$ smooth, equal to $(1/s-1)^2$ near
$s=1$, equal to $s$ for large $s$, and bounded below by some $c_0>0$
outside the chosen neighborhood of $1$. Such a function is obtained by
smooth interpolation between positive functions away from $1$.
Decrease $c_0$ if needed. Let $\chi$ be a smooth cutoff on $\C$ equal
to one near $0$, with compact support and $0\le\chi\le1$. For a large
real number $b$ put
\[
 G=s+|y|^2+|w|^2+\chi(y-b)(g(s)-s).
\]
This is proper and equals the Euclidean square near the origin. On the
support of the perturbation its derivative in $\operatorname{Re}y$ is
positive, since $2\operatorname{Re}y$ dominates the fixed bound
$\|g-s\|_\infty\|\nabla\chi\|_\infty$ when $b$ is large. Thus $G$ has
no critical point off zero and vanishes only there. As in the proof of
Theorem~\ref{thm:arb-affine-infinite}, the Hermitian length element
$|\nabla\sqrt G|\,|v|$ is smooth and complete and has squared distance
$G$ from the origin. Indeed all paths have length bounded below by
the change in $\sqrt G$, and descending gradient curves realize that
bound through each compact annulus of positive levels.

On the hyperplane $P=\{y=b\}$ the squared distance restricts to
$b^2+g(s)+|w|^2$. For $0<v<c_0$ the sublevel $g(s)<v$ is the shell
$a<s<d$, where $a=(1+\sqrt v)^{-1}$ and $d=(1-\sqrt v)^{-1}$.
In $\C^2$ its signed mass is
\[
 \int_{\{g<v\}}(dd^cg)^2
   =c\,\big[(s g'(s))^2\big]_{s=a}^{s=d}
   =-16c\,v^{3/2},\qquad c>0 .
\]
The first equality follows by Stokes on the two boundary spheres.
On $s=\mathrm{const}$ the tangential boundary form is
$(g'(s))^2 d^cs\wedge dd^cs$ and its sphere integral is
$c(sg'(s))^2$ by dilation. For $m>3$, the only term surviving in
$(dd^c(g+|w|^2))^{m-1}$ is a positive binomial coefficient times
$(dd^cg)^2\wedge(dd^c|w|^2)^{m-3}$. The inner mass on $P$ at radius
$t=\sqrt{b^2+v}$ is therefore a positive constant times
\[
             -\int_{|w|^2<v}(v-|w|^2)^{3/2}\,d\operatorname{vol}(w)<0 .
\]
For $m=3$ this means $-v^{3/2}$. The hyperplane is missed for $t\le b$.
Hence for any initial radius below $b$, its weighted counting integral
is strictly negative for $b<r<\sqrt{b^2+c_0}$.

This sign obstruction can occur at arbitrarily large radii for a single
metric and a single reduced divisor. To see this use the same formula
for $G$ with $\chi(y-b)$ replaced by $\sum_{j\ge1}\chi(y-b_j)$, where
$b_j=b_1+jL$ and the cutoff supports are disjoint for the chosen $L$.
The resulting function differs from the Euclidean square by a bounded
amount, and the same gradient argument applies. Fix $0<v_*<c_0/3$.
Near each $b_j$ take finitely many distinct parallel hyperplanes
$y=b_{jk}\ge b_j$, all with $0\le b_{jk}^2-b_j^2<v_*/4$ and in the
region where the cutoff equals one. On the entire interval
$v_*\le r^2-b_j^2\le2v_*$, each new hyperplane contributes at most
$-\eta_j<0$ to \eqref{eq:char}, with $\eta_j$ independent of its index
$k$. Indeed its radial integral already includes the interval
$v_*/4\le t^2-b_{jk}^2\le v_*/2$, with a strictly negative inner mass,
and all subsequent contributions up to $r$ are nonpositive. The
contributions from the preceding groups are bounded on this compact
interval. Choose sufficiently many hyperplanes in the new group to
make the integral of their union with all preceding groups less than
$-j$ throughout the interval. Later groups are still missed there.
The union of the parallel hyperplanes is locally finite and defines
one reduced divisor. The lengths of the disjoint bad intervals are
asymptotic to $v_*/(2b_j)$, and their sum diverges. Thus discarding
a set of finite length cannot restore eventual nonnegativity of this
divisor integral.
By the Weierstrass product theorem there is an entire function $h(y)$
with simple zeros exactly at the $b_{jk}$. It has an essential
singularity at infinity, since it has infinitely many distinct zeros.
The generically full-rank map $(z,y,w)\mapsto(z,h(y),w)$ into
$(\PP^1)^m$ therefore has infinitely many preimages of a general
point by the great Picard theorem and admits no meromorphic extension
to any compactification. The reduced inverse image of the single
smooth coordinate divisor in which the $h$-coordinate is zero is
precisely the divisor with negative counts constructed above.
\end{exa}

\subsection{A criterion allowing signed radial integrals}

Even when the squared distance is not plurisubharmonic, the following
signed extension of \eqref{eq:char} is available for smooth complex
Finsler metrics with proper length distance, in particular for smooth
complete complex Finsler norms. We retain the actual balls,
the same initial radius, and the same power of $dd^cG$. Positivity of
the normalizing characteristic now forms part of the assertion.

The local property needed here is semiconcavity of
$G=d_F(o,\cdot)^2$, including at $o$. In local real coordinates this means that $C|x|^2-G(x)$
is convex on a sufficiently small ball for some constant $C$.
We use the equivalent upper bound on second differences
\cite{CannarsaSinestrari2004}.
Choose a coordinate ball and a smaller ball around the
point under consideration. Take paths from $o$ to points $x$ in the
smaller ball whose lengths tend to $d_F(o,x)$ and exceed it by at most
one. Parametrize each with constant $F$-speed on $[0,1]$. Their speeds
are uniformly bounded there.
Their final subarcs on $[1-\delta,1]$ stay in the coordinate ball for
one fixed $\delta>0$, by the local comparison with Euclidean distance.
For the endpoints $x\pm h$, vary such a final subarc in coordinates by
$\pm(t-1+\delta)h/\delta$ and keep the earlier path. On a compact
coordinate set and bounded velocity set $F^2(x,v)$ has Lipschitz first
derivatives. In fact its second derivatives in the base variables,
in mixed variables, and in the velocity variables are respectively
$O(|v|^2)$, $O(|v|)$ and $O(1)$ away from $v=0$ by homogeneity.
Its first derivatives extend continuously at zero, and these bounds
give the Lipschitz estimate there as well. The sum of the two varied
energies is consequently bounded above by twice the original energy plus
$C|h|^2$. The original energies tend to $G(x)$ and the varied energies
bound $G(x\pm h)$ from above. Passing to the limit proves semiconcavity. For the relation between
squared distance and semiconcavity in smooth Finsler geometry see
also Ohta \cite{OhtaSmooth}. The constant
path is allowed when $x=o$.

Thus locally $G=P-Q$ with $P=C|z|^2$ smooth plurisubharmonic and $Q$
continuous real convex, hence plurisubharmonic. For a positive closed
current $H$ the signed products $H\wedge(dd^cG)^k$ are given by expanding
the mixed Bedford--Taylor powers of $P,Q$. Equivalently start with
$S_0=H$ and put $S_{i+1}=dd^c(G S_i)$; at every step the expansion
gives a difference of positive closed currents of locally finite mass.
This recurrence shows that the products agree between decompositions
and charts. For a smooth closed form one first takes a local difference
of positive closed forms. These signed measures in top degree define
$\mathcal L_r$ by \eqref{eq:char}. Crofton's identity applies term by
term to the positive mixed products. At each step multiplication by a
continuous local potential followed by $dd^c$ commutes with averaging,
as in Lemma~\ref{lem:fixed-means}. A finite cover and partition of unity
on a fixed compact sublevel give absolute integrability of the mixed
terms for almost all hyperplanes and justify the signed means.
In complex dimension two these integrals agree with the positive
annular formula \eqref{eq:fixed-surface-annulus} for every such $F$.
Indeed local convolution of $P-Q$ gives weak convergence of its
signed Hessian measures with uniformly bounded variation on compact
sets. This is exactly the convergence used with $W(G)$ in the weak
chain rule of Proposition~\ref{prop:fixed-surface-annulus}. On the
resolution of a divisor the pulled-back potentials are again
continuous plurisubharmonic and their difference is locally Lipschitz,
so the same argument applies there.
All assertions below refer to these signed quantities.
For a positive curvature form $\omega_A$ on an ample reference
bundle $A$, the normalizing characteristic is
$T_{f,A}(r)=\mathcal L_r(f^*\omega_A)$. Because $\mathcal L_r$ is
signed, eventual positivity of this denominator off a set of finite
length is required explicitly. On the remaining radii the relative
upper estimate means
\[
 \frac{\max\{T_{f,K_V(D)}(r)-\overline N_f(r,D),0\}}{T_{f,A}(r)}
 \longrightarrow 0 .
\]

Write $N=2m+1$. Use all admissible tuples in Lemma~\ref{lem:fixed-gauss},
without requiring any particular hyperplane section in the individual
tests. For a pair of tuples $(s,t)$ require the Zariski closure $X$
of their joint image in $\PP^N\times\PP^N$ to be smooth of dimension
$m$ and both projections to be embeddings onto their images. In
particular either projection has an inverse on its image. Write $H_s,H_t$
for the respective first-coordinate hyperplane sections on $X$ and
require both first coordinates to be nonzero sections. Retain the pair
if $H_t-H_s$ is an effective reduced simple normal crossing divisor,
possibly empty. For this pair put
\[
 n^{[1]}_{t-s}(r)=\mathcal L_r\!\left(
       [(\operatorname{div}t_0-\operatorname{div}s_0)_{\red}]\right).
\]
These divisors of sections are taken on $M$, using their respective
line bundles, and their difference is effective.

\begin{thm}\label{thm:fixed-signed}
For the signed radial integrals the following two assertions are
equivalent.

\textup{(i)} For every admissible map to every smooth projective $m$-fold
and every positively metrized ample reference bundle $A$, $T_{f,A}$ is
eventually positive off a set of finite length. For every reduced
simple normal crossing divisor, including the empty divisor, and every
smooth metric on $K_V(D)$, the truncated inequality holds with
error $o(T_{f,A})$ off a set of finite length.

\textup{(ii)} The following three tests hold, with exceptional sets of
finite length allowed separately for each test.
\begin{enumerate}
\item For every admissible tuple $s$, $C_s$ is eventually positive.
\item For every such $s$ and every smooth real function $\psi$ on
$\PP^N$, one has
$\mathcal L_r(dd^c(\psi\circ f_s))/C_s(r)\to0$.
\item For every admissible pair $(s,t)$ as above, with $j_s$ the
projective map of the divided minors,
\[
 C_{j_s}+C_t-(m+2)C_s\le n^{[1]}_{t-s}+o(C_s).
\]
\end{enumerate}
No positivity is imposed on the signed counts themselves.
\end{thm}
\begin{proof}[Proof of Theorem~\ref{thm:fixed-signed}]
\emph{Necessity.}
For a pair write $L_s,L_t$ for the two hyperplane bundles on $X$,
equipped with their projective metrics, and set $D=H_t-H_s$.
Then $\cO_X(D)=L_t\otimes L_s^{-1}$. The Gauss bundle computation in
Lemma~\ref{lem:fixed-gauss} gives
\[
 K_X(D)=\gamma_s^*\cO_{\rm Pl}(1)\otimes L_t\otimes L_s^{-(m+2)} .
\]
With its tensor product metric, the characteristic is exactly the left
side of the third test, by signed Crofton and linearity. Its reduced
count is precisely $n^{[1]}_{t-s}$. Thus (i) gives the third test, and
its scale requirement gives the first.

To prove the second test, fix $s$, write $X=f_s(M)^{\rm Zar}$ for its
Zariski closure, $L=\cO_X(1)$, and choose a curvature $\theta$ of
$K_X$. For a sufficiently large integer $k$, the curvature
$k\omega_{\rm FS}+\theta$ gives a positive metric on the ample
bundle $L^k\otimes K_X$ on $X$. The scale requirement in (i) implies
$\mathcal L_r(f_s^*\theta)>-k C_s$ eventually off a finite-length
set. Apply (i) to the empty divisor with each of the metrics of
curvature $\theta\pm n\,dd^c\psi|_X$, for positive integers $n$,
using $L$ as reference. Off the corresponding finite-length sets this
gives
\[
  n\,|\mathcal L_r(dd^c(\psi\circ f_s))|/C_s\le k+o(1).
\]
Let $n$ increase and apply the diagonal choice of exceptional tails.

\smallskip\noindent\emph{Sufficiency.}
Assume the three tests. A smooth function on a smooth embedded $X$ extends to a
smooth function on its projective ambient space by a tubular
neighborhood and a cutoff. Given any positively metrized ample $A$ on
the target, embed it by a sufficiently large power $A^k$ and
Lemma~\ref{lem:fixed-projection}. Call the resulting tuple $a$. The
first two tests imply
\[
                  kT_{f,A}=C_a+o(C_a)>0
\]
eventually outside a finite-length set. This proves the scale
requirement for every positive ample metric. Two such characteristics
are comparable above and below off finite-length sets. In fact, for
positively metrized $A,B$, choose $l$ so that both $A^l\otimes B^{-1}$
and $B^l\otimes A^{-1}$ with the induced metrics have positive curvature.
The scale requirement already proved gives
$T_{f,B}<lT_{f,A}$ and $T_{f,A}<lT_{f,B}$. This argument uses
positivity of the two reference characteristics even though the radial
operator itself is signed.

Fix now the target $V$, the divisor $D$, and the reference $A$ in (i).
Choose $L=A^k$ so that $L$ and $L(D)$ are very ample. If $u$ is a
nonzero section of $L$ and $s_D$ the section of $D$, apply
Lemma~\ref{lem:fixed-projection} twice, with $u$ and $s_Du$ as
first coordinates. The joint image of the two embeddings is a copy of
$V$ and the difference of its distinguished hyperplane sections is $D$.
The pair pulled back by $f$ is admissible. Apply the third test.
Changing the induced metric on $K_V(D)$ contributes $o(C_s)$ by the
second test on the first embedding. The comparison just proved gives
$o(C_s)=o(T_{f,A})$ off a finite-length set. This proves (i).
\end{proof}

\begin{rem}
If the convention also requires nonnegative reduced counts for all
the maps and divisors under consideration, add $n_{t-s}^{[1]}(r)\ge0$
in the third test on the radii where this is required. The two-system
construction in the proof realizes each such count exactly. The same
observation applies to nonnegativity of increments when monotonicity
of the counting functions is required. If the convention requires
$T_{f,A}\to\infty$ outside a finite-length set, replace positivity in
the scale test by divergence to $+\infty$. The comparison in the
proof transfers this condition to every positive reference metric.
\end{rem}

\subsection{An infinite-sheeted map on affine space}

\begin{thm}\label{thm:arb-affine-infinite}
For every $m\ge2$ and integer $d\ge3$ there exist a complete smooth
Hermitian metric on $\mathbb C^m$ with a smooth plurisubharmonic squared
distance $G$ from the origin, a generically full-rank holomorphic map
$f:\mathbb C^m\to V=(\mathbb P^1)^m$ and a reduced simple normal crossing
divisor $D$ such that, for $A=\mathcal O_V(1,\ldots,1)$,
\[
 \lim_{r\to\infty}
 \frac{T_{f,K_V(D)}(r)-\overline N_f(r,D)}{T_{f,A}(r)}
                      \ =\ \frac{d-2}{2}.
\]
Outside a compact set, $\log G$ is plurisubharmonic and
$(dd^c\log G)^m=0$. The divisor $D$ is very ample. The map $f$ admits no meromorphic
extension to any compact complex manifold containing $\mathbb C^m$
as a dense open set.
\end{thm}

\begin{proof}[Proof of Theorem~\ref{thm:arb-affine-infinite}]
Write the source coordinates as $(x,z',y)$, where
$z'=(z_2,\ldots,z_{m-1})$ is absent for $m=2$. Set
\[
 \tau(x,z',y)=(x,z',w),\qquad w=y^2+\varepsilon e^{dx},\qquad
 f(x,z',y)=(e^x,z',w)
\]
in the affine chart of $V$, with $\varepsilon>0$ to be chosen small.
The map $\tau$ is a proper holomorphic map of degree two. Its last
coordinate is monic quadratic in $y$ and the other coordinates are
unchanged. Put $G_*=\|\tau\|^2$.

\smallskip\noindent\emph{Construction of the distance.}
We first realize \(G_*\) near infinity as a squared distance. Its critical points have $z'=0$ and either $w=0$ or $y=0$.
In the first case $x=0$ and $y^2=-\varepsilon$. In the second case
$\overline x+d\varepsilon^2e^{2d\operatorname{Re}x}=0$.
The latter equation has one real solution, tending to zero with
$\varepsilon$. Thus all critical points lie in any prescribed ball
about zero for sufficiently small $\varepsilon$.

Write $s=|x|^2+|z'|^2+|y|^2$ and
$G_0=|x|^2+|z'|^2+|y|^4$. For
$\lambda>0$ let $h(s)=2\lambda^{-1}\log(1+\lambda s)$. This is a strictly
plurisubharmonic radial function, since $h'>0$ and $h'+sh''>0$. Choose
$\lambda$ so large that $h(1)<\min_{s=1}G_0$. Then choose $0<a<1$
so small that $h(a)>a\ge\max_{s=a}G_0$, using $h'(0)=2$. On the
annulus $a\le s\le1$ the outward radial derivative of $G_0$ is strictly
positive. For sufficiently small $\varepsilon$ the two strict boundary
inequalities and this derivative estimate persist for $G_*$, by $C^1$
convergence on the fixed annulus. All its critical points then lie in
$s<a$.

On this annulus take a smooth regularized maximum of the two
plurisubharmonic functions $h(s)$ and $G_*$, with smoothing
width smaller than the strict gaps at the two spheres. Explicitly,
one may use $(u+v+\chi(u-v))/2$, where $\chi$ is a smooth even
convex regularization of the absolute value, equal to it outside the
chosen width and satisfying $|\chi'|\le1$. This maximum is convex and
nondecreasing in its arguments, and its radial derivative is a convex
combination of their positive radial derivatives. Set $G=h(s)$
inside the inner sphere and $G=G_*$ outside the outer sphere.
The three pieces glue smoothly. The exterior contains no critical
point and $G$ is proper and positive there, since it is positive on
$s=1$ and any smaller interior minimum would be critical. Thus $G$ is
plurisubharmonic, vanishes only at zero and has no critical points
off zero. Outside a compact set $\log G$ is the pullback by $\tau$ of
$\log\|\cdot\|^2$ on the punctured base. There it is plurisubharmonic
with vanishing top Monge--Amp\`ere power.

For $\rho=\sqrt G$ define the Hermitian length element
$F(p,v)=|\nabla_{\mathrm{eucl}}\rho(p)|\,|v|$. Near the origin the conformal factor is
$h'(s)/\sqrt{h(s)/s}$, smooth and positive also at $s=0$. Every path from zero to $p$ has length
at least $\rho(p)$. The field $-\nabla\rho/|\nabla\rho|^2$ lowers
$\rho$ at unit speed and has unit speed in this metric. Its integral
curve through $p$ traverses each compact annulus of positive levels
and then follows a radial segment to zero. Thus its length is
$\rho(p)$. The distance balls have compact closures by properness,
which also proves completeness.

\smallskip\noindent\emph{The reduced inverse image.}
Write the coordinates on the affine target as \((u,z',w)\) and let \(H_j\)
be the divisor at infinity in its $j$th factor. Take
\[
      \Gamma=\{w=\varepsilon u^d\},\qquad
      D=\overline\Gamma+\sum_{j=1}^{m-1}H_j .
\]
The closure is the graph of a morphism of projective lines times the
remaining factors. At $u=w=\infty$ it has equation $v=t^d/\varepsilon$
in reciprocal coordinates, and hence is transverse to $H_1=\{t=0\}$.
The remaining coordinate divisors meet independently. Its class is
$dH_1+H_m$, so that $D$ is very ample and
\[
               K_V+D=(d-1)H_1-\sum_{j=2}^m H_j .
\]
The map hits none of the coordinate divisors at infinity and
$f^*\overline\Gamma=2[y=0]$. The restriction of $\tau$ to $\{y=0\}$
is an isomorphism onto $B=\{w=\varepsilon e^{dx}\}$ in its Euclidean
base.

\smallskip\noindent\emph{The characteristic and the counting function.}
For the moment use \(G_*\) to define the characteristic on the source.
All the coordinate maps of $f$ factor through $\tau$, so their
characteristics equal twice the corresponding Euclidean ones by the
projection formula. The reduced counting function is the Euclidean
counting function of $B$, with coefficient one. With the normalization
$dd^c\log|z|^2=[0]$, put
\[
 c_m=2\int_{\|\zeta\|=1}(\operatorname{Re}\zeta_1)_+\,d\sigma(\zeta)>0
\]
for probability surface measure $d\sigma$. By the Euclidean Jensen
formula, the characteristic of $e^x$ on the base is $c_mr+O(1)$.
Indeed its potential $\log(1+e^{2\operatorname{Re}x})$ differs by a
bounded quantity from $2(\operatorname{Re}x)_+$. The other coordinate
characteristics are $O(\log r)$. On the Euclidean sphere of radius $r$
one has
\[
 \log|w-\varepsilon e^{dx}|^2
       \le 2d(\operatorname{Re}x)_++O(\log r).
\]
For the lower bound, average first over rotations in the $w$ coordinate,
which preserve Euclidean surface measure. The resulting integrand is
$2\log\max\{|w|,\varepsilon e^{d\operatorname{Re}x}\}$ by circle
Jensen. On $\operatorname{Re}x\ge0$ it is at least
$2d\operatorname{Re}x+2\log\varepsilon$. On the complementary region
it is at least $-2\log^-|\zeta_m|$, where $w=r\zeta_m$ and $r\ge1$.
Here $\log^-t=\max(0,-\log t)$. This function is integrable on the unit sphere. Jensen's formula
for the entire defining function now gives $N_B(r)=dc_mr+O(\log r)$.
Thus the source ramification contributes in the leading order. The
Jacobian divisor of $\tau$ is $[y=0]$ and its pushforward is $[B]$.

For $t$ sufficiently large the sublevels of $G$ and $G_*$ coincide.
For each coordinate curvature pullback and for $[y=0]$, replacing
$(dd^cG)^{m-1}$ by $(dd^cG_*)^{m-1}$ in the inner integral changes it
by a fixed finite quantity supported on a compact set. Its contribution
with weight $2t^{1-2m}\,dt$ is bounded for $m\ge2$. Using the product metrics we conclude
\[
 \begin{split}
 T_{f,K_V(D)}(r)&=2(d-1)c_mr+O(\log r),\\
 \overline N_f(r,D)&=dc_mr+O(\log r),\\
 T_{f,A}(r)&=2c_mr+O(\log r).
 \end{split}
\]
These estimates prove the asserted limit along all large radii.
The limit is independent of the smooth metrics on the target line
bundles. A change of metric adds $dd^c(v\circ f)$ for a bounded smooth
function $v$ on $V$. On exterior annuli the boundary measures of
Theorem~\ref{thm:intrinsic-radial} are positive and their total mass is
constant, since $\log G$ is plurisubharmonic there and
$(dd^c\log G)^m=0$. Applying \eqref{eq:source-correction} to
$v\circ f$ gives an $O(1)$ change of characteristic.

\smallskip\noindent\emph{Nonextension.}
Every target point of the affine chart with \(u\ne0\) and
$w\ne\varepsilon u^d$ has infinitely many inverse images. The coordinate
$x$ runs over all logarithms of $u$, and there are two choices for $y$.
The differential has full rank at all these points. A dominant meromorphic
map from a compact complex manifold of dimension $m$ to $V$ has a
compact graph whose projection to $V$ has finite fibers on a dense
open set, by properness and the fiber dimension theorem. Such an
extension would have to contain all the inverse images just displayed,
which is impossible.
\end{proof}

\begin{cor}\label{cor:arb-finsler}
In Theorem~\ref{thm:arb-affine-infinite} the metric may also be taken
strongly convex complex Finsler and non-Hermitian at every point
outside a compact set, with the same distance function from the origin.
\end{cor}
\begin{proof}[Proof of Corollary~\ref{cor:arb-finsler}]
The preceding construction gives \(F_0(p,v)=\lambda(p)|v|\). Set
\(\rho=\sqrt G\). For the following perturbation identify \(T_p\C^m\)
with \(\C^m\).
For \(p\ne0\), let \(P_p\) denote orthogonal projection onto the
Hermitian orthogonal complement of the complex line spanned by the
Euclidean gradient of \(\rho\). The projection depends smoothly on \(p\). Take a smooth
function $0\le\chi\le1$ equal to zero near the origin and to one
outside a compact ball. For nonzero $v$ set
\[
 F_\eta(p,v)^2=\lambda(p)^2
       \left(|v|^2+\eta\chi(p)\frac{|P_pv|^4}{|v|^2}\right),
 \qquad \eta>0 .
\]
Near zero use $F_\eta=F_0$, and put $F_\eta(p,0)=0$. The square is
smooth on the slit tangent bundle and has complex homogeneity of
degree two. For $|v|=1$ the real fiber Hessian of the perturbing term
inside the parentheses is uniformly bounded. Indeed the orthogonal
projections in question are all unitarily conjugate and the unit
sphere is compact. By homogeneity the same bound holds for all
nonzero $v$. For sufficiently small $\eta$ the real fiber Hessian is
therefore positive definite, which gives a strongly convex complex
Finsler norm. At a point where $\chi=1$, take orthogonal unit vectors
$v_0$ in the kernel and $v_1$ in the range of $P_p$. Substitution of
$v_0,v_1,v_0+v_1,v_0-v_1$ shows that the squared norm violates the
parallelogram identity.

We have $F_\eta\ge F_0$, and equality holds on the descending gradient
curves used in the proof of the theorem, since their velocities belong
to the kernel of $P_p$. These curves still realize distance $\rho$.
Thus the balls centered at the origin, their squared distance, and all
the characteristics in the theorem are unchanged. Completeness follows
from $F_0\le F_\eta\le\sqrt{1+\eta}\,F_0$.
\end{proof}

\begin{rem}
Here $(dd^c\log G)^m=0$ outside a compact set. By
Corollary~\ref{cor:radial-divisor} one obtains
the uncorrected first main identity between almost every pair of large
radii, for this same distance and map. Fixing a large initial radius
still gives the positive limiting discrepancy in the second main inequality.

For the metric in Theorem~\ref{thm:arb-affine-infinite}, the finite
projection $\tau$ used at infinity cannot be compactifiable. Otherwise
its affine branch cycle would be algebraic, as in the proof of
Theorem~\ref{cor:all-holomorphic}. Its support is the graph
$w=\varepsilon e^{dx}$ times the other affine factors. This graph is
Zariski dense. Indeed a polynomial vanishing on it would give an
identity $\sum_{k=0}^{l} p_k(x,z')e^{kdx}=0$. Fixing generic $z'$,
dividing by the largest exponential with a nonzero coefficient,
and letting $x$ tend to $+\infty$ on the real axis would force its
nonzero polynomial coefficient to tend to zero. Thus a finite
analytic projection and a compactifiable finite projection impose
different conditions on the source ramification.
\end{rem}

\subsection{Two obstructions on a fixed metric}

\begin{cor}\label{cor:fixed-maximal}
Suppose $G$ is smooth and plurisubharmonic, and $dd^cG$ has rank
at least $m-1$ on a nonempty open set. Suppose also that outside a
compact set all positive levels there are regular, $\log G$ is
plurisubharmonic and $(dd^c\log G)^m=0$. Then for this fixed distance
the universal assertion of Theorem~\ref{thm:fixed-universal} holds
if and only if \eqref{eq:fixed-jet} holds for all its test tuples.
\end{cor}
\begin{proof}[Proof of Corollary~\ref{cor:fixed-maximal}]
Put $H=f^*c_1(A)$ and $\beta=dd^c\log G$. For large $t$, Stokes'
theorem and restriction to $G=t^2$ give
\[
 t^{2-2m}\int_{B(t)}H\wedge(dd^cG)^{m-1}
   =\int_{S(t)}H\wedge d^c\log G\wedge\beta^{m-2}.
\]
The difference of the right sides on two such spheres is the integral
of $H\wedge\beta^{m-1}\ge0$ between them. The left side is strictly
positive at some large radius because the full-rank locus of $f$
meets the open set in the hypothesis. Hence $T_{f,A}(r)\ge
c\log r-O(1)$ for some $c>0$. The measures in the boundary mean
of \eqref{eq:source-correction} are positive on these levels, and
their total mass is constant by $(dd^c\log G)^m=0$. Applying the
same formula to $v\circ f$ for a smooth bounded target function gives
$\mathcal L_r(dd^c(v\circ f))=O(1)$. Thus \eqref{eq:fixed-invariant}
holds and Theorem~\ref{thm:fixed-universal} proves both implications.
\end{proof}

\begin{prop}\label{prop:fixed-unbounded-gap}
Fix the metric of Theorem~\ref{thm:arb-affine-infinite} on $\C^m$,
$m\ge2$, constructed with one exponent $d_0\ge3$. Characteristic
changes induced by bounded smooth target potentials are $o(T_{f,A})$
for every generically full-rank holomorphic $f$ to a smooth projective
$m$-fold and every positive ample reference $A$. Nevertheless, for
each integer $k\ge3$ this same metric admits a map and divisor with
limiting normalized discrepancy $(k-2)/2$. The assertion holds also
for the fixed non-Hermitian metric of Corollary~\ref{cor:arb-finsler}
with this squared distance.
\end{prop}
\begin{proof}[Proof of Proposition~\ref{prop:fixed-unbounded-gap}]
Keep $\tau=(x,z',w)$, $w=y^2+\varepsilon e^{d_0x}$, the center, and
the function $G$ in Theorem~\ref{thm:arb-affine-infinite} fixed.
Outside a compact set $G=\|\tau\|^2$, with regular distance levels
and maximal plurisubharmonic logarithm. Its Levi form is positive
definite at every unbranched exterior point. The proof of
Corollary~\ref{cor:fixed-maximal} gives the first assertion.

Now set $u=\exp(d_0x/k)$, take $f_k=(u,z',w)$, and in $(\PP^1)^m$
let $D_k$ be the projective graph $w=\varepsilon u^k$ together with
the infinity divisors of the first $m-1$ coordinates. This is reduced
with simple normal crossings by the same reciprocal-coordinate
calculation as in that theorem. The reduced inverse image is $[y=0]$
for every $k$, and its $\tau$-image is always
$\{w=\varepsilon e^{d_0x}\}$. The general fiber of $f_k$ is infinite,
by the distinct logarithms of $u$, and consists of regular points.
It therefore admits no meromorphic extension to any compactification.
Using the constant $c_m$ of that theorem and the product reference
$A=\cO(1,\ldots,1)$, the Euclidean Jensen calculation gives
\[
 \begin{split}
 T_{f_k,K_V(D_k)}(r)&=2(k-1)(d_0/k)c_mr+O(\log r),\\
 \overline N_{f_k}(r,D_k)&=d_0c_mr+O(\log r),\\
 T_{f_k,A}(r)&=2(d_0/k)c_mr+O(\log r).
 \end{split}
\]
Indeed the only change in a coordinate characteristic on the base
is the factor $d_0/k$ in the coefficient of $r$ for $u$. The
coordinate projections $z',w$ still have logarithmic growth there.
Taking the ratio proves the assertion. All these expressions
use only $G$.
\end{proof}

\begin{prop}\label{prop:fixed-bounded-obstruction}
Let $h_1,\ldots,h_m$ be bounded holomorphic functions on $M$ such that
$dh_1\wedge\cdots\wedge dh_m\not\equiv0$.
Then every fixed distance-ball characteristic in the stated setting
with positive ample normalization fails the universal truncated
inequality. In fact, for each integer $l\ge1$ a single fixed map
can realize normalized discrepancy $l$ at every radius where the
normalization is positive. The map cannot extend meromorphically to
any compact complex manifold containing $M$ as a dense domain.
\end{prop}
\begin{proof}[Proof of Proposition~\ref{prop:fixed-bounded-obstruction}]
After scaling the functions put $f=(h_1,\ldots,h_m):M\to(\PP^1)^m$
with $|h_j|<1$. It has generic rank $m$. A meromorphic extension
to a compactification would give a dominant meromorphic map there.
Its compact graph projects onto the target, whereas the image of the
graph is contained in the closed unit polydisk, by density of the
graph over $M$. This proves nonextendibility.
In every projective factor choose $l+2$ distinct points outside the
closed unit disk and take the sum $D$ of their coordinate divisors.
These divisors meet with simple normal crossings and all are omitted.
With $A=\cO(1,\ldots,1)$ one has $K_V(D)=A^l$. Using its product
metric gives $T_{f,K_V(D)}=lT_{f,A}$ and
$\overline N_f(D)=0$. The result follows for each fixed metric.
\end{proof}

\textbf{AI Declarations }
This manuscript was  substantially assisted by AI tools. The author used Chat GPT 6.2Astra, 6.2 Sol (Open AI) and Gemini 4 Neon (Google) to explore hypotheses for the second main theorem
on prescribed balls, the author used Open {AI}'s ChatGPT codex  as an auxiliary tool for linguistic and stylistic editing, exploratory algebra, symbolic consistency checks, development ,literature discovery and give some examples. Chat GPT also used to produce the initial draft, with the assistance of Gemini 4 Neon, we revised the original manuscript. The final examples as presented in this manuscript were provided collaboratively by ChatGPT and Gemini.

\end{document}